\documentclass[10pt,letterpaper]{amsart}
\usepackage[margin=1in]{geometry}
\usepackage{amsmath,amssymb,amsthm,mathtools,amscd,comment,braket,bm}
\usepackage{mathrsfs}
\usepackage[T1]{fontenc}
\usepackage{lmodern}
\usepackage{microtype}
\microtypesetup{expansion=false}
\usepackage{enumitem}
\usepackage[dvipsnames]{xcolor}
\definecolor{tiffanyblue}{rgb}{0.04, 0.73, 0.71}
\definecolor{darkscarlet}{rgb}{0.34, 0.01, 0.1}
\definecolor{falured}{rgb}{0.5, 0.09, 0.09}
\usepackage[pagebackref,colorlinks=true,linkcolor=darkscarlet,citecolor=tiffanyblue, 
  urlcolor=blue!65!black]{hyperref}
\hypersetup{pdftitle={Eisenstein-Kronecker classes and p-adic Rankin-Selberg L-functions},
  pdfauthor={Dongwen Liu},
  pdfsubject={Automorphic forms, Eisenstein--Kronecker classes and p-adic interpolation},
  pdfencoding=auto}
\setlist[enumerate]{label=\textup{(\roman*)},leftmargin=2.2em}
\newtheorem{theorem}{Theorem}[section]
\newtheorem{proposition}[theorem]{Proposition}
\newtheorem{lemma}[theorem]{Lemma}
\newtheorem{corollary}[theorem]{Corollary}
\newtheorem{theoremA}{Theorem}

\theoremstyle{definition}
\newtheorem{definition}[theorem]{Definition}

\theoremstyle{remark}
\newtheorem{remark}[theorem]{Remark}
\newtheorem*{remark*}{Remark}
\newtheorem{example}[theorem]{Example}

\numberwithin{equation}{section}
\allowdisplaybreaks[2]

\newcommand{\od}{\mathrm{d}}
\newcommand{\A}{\mathbb A}
\newcommand{\Q}{\mathbb Q}
\newcommand{\R}{\mathbb R}
\newcommand{\C}{\mathbb C}
\newcommand{\Z}{\mathbb Z}
\newcommand{\cO}{\mathcal O}

\newcommand{\cR}{\mathcal R}
\newcommand{\iotaP}{\imath_p}
\newcommand{\Eur}{{\wh E_\infty}}
\newcommand{\wtype}{{\bm k}}
\newcommand{\Emb}{{\mathcal E}}
\newcommand{\Eul}{\mathscr E}
\newcommand{\LSval}{\mathrm L}
\newcommand{\whitcoch}{{\bm c}}
\newcommand{\Sfun}{{\boldsymbol{\varphi}}}
\newcommand{\gaussp}{{\mathfrak g}}

\DeclareMathOperator{\GL}{GL}
\DeclareMathOperator{\As}{As}
\DeclareMathOperator{\Nm}{N}
\DeclareMathOperator{\ord}{ord}
\DeclareMathOperator{\vol}{vol}
\DeclareMathOperator{\Hom}{Hom}
\DeclareMathOperator{\Res}{Res}
\DeclareMathOperator{\TSym}{TSym}
\DeclareMathOperator{\Sym}{Sym}

\newcommand{\Cp}{\mathbb C_p}
\newcommand{\Qp}{\mathbb Q_p}
\newcommand{\Zp}{\mathbb Z_p}
\newcommand{\Gm}{\bm G_m}

\newcommand{\cP}{\mathcal P}
\newcommand{\cV}{\mathcal V}

\newcommand{\cB}{\mathcal B}
\newcommand{\coeffemb}{{\iota_T}}
\newcommand{\cL}{\mathcal L}
\newcommand{\cH}{\mathcal H}

\newcommand{\cS}{\mathcal S}
\newcommand{\cX}{\mathcal X}
\newcommand{\cY}{\mathcal Y}
\DeclareMathOperator{\Lie}{Lie}
\DeclareMathOperator{\pr}{pr}
\DeclareMathOperator{\Tr}{Tr}
\DeclareMathOperator{\PGL}{PGL}
\DeclareMathOperator{\EK}{EK}
\DeclareMathOperator{\mom}{mom}
\DeclareMathOperator{\Spec}{Spec}
\DeclareMathOperator{\diag}{diag}
\DeclareMathOperator{\Ind}{Ind}
\DeclareMathOperator{\Gal}{Gal}
\DeclareMathOperator{\id}{id}

\DeclareMathOperator{\Aut}{Aut}
\DeclareMathOperator{\supp}{supp}
\DeclareMathOperator{\rank}{rank}

\DeclareMathOperator{\ev}{ev}
\DeclareMathOperator{\Mat}{Mat}

\newcommand{\bfone}{\bm 1}
\newcommand{\wh}{\widehat}
\newcommand{\wt}{\widetilde}
\newcommand{\QQbar}{\overline{\mathbb Q}}

\title[Eisenstein-Kronecker classes and $p$-adic Rankin-Selberg L-functions]{Eisenstein-Kronecker classes and $p$-adic Rankin-Selberg L-functions}

   \author[Dongwen Liu]{Dongwen Liu}
    
    \address{School of Mathematical Sciences, Zhejiang University, 866 Yuhangtang Rd, Hangzhou, Zhejiang, 310058\\P. R. China}
    
    \email{maliu@zju.edu.cn}


    
\date{\today}
\begin{document}

\begin{abstract}
Let $L$ be a number field containing a CM field and let
$\Sigma,\Sigma'$ be cohomological automorphic representations
of $\GL_n(\A_L)$, $n\ge2$, with ordinary refinements at a prime $p$. Suppose that $\Sigma$ is tamely
isobaric and generic at infinity and $\Sigma'$ is cuspidal.
For a fixed CM type and tame conductor bound, we construct a $p$-adic distribution of finite order interpolating the balanced Rankin--Selberg L-values. This is achieved by realizing mirabolic Eisenstein cohomology classes of varying weights as moments of a single Eisenstein--Kronecker class attached to a CM abelian variety, as studied by Kings and Sprang. When the CM type is ordinary, we obtain a unique bounded $p$-adic measure, and we normalize it using twisted Yager modules to descend to the completion of the rationality field. Finally, we give an application to Fourier--Jacobi periods of unitary groups.  
\end{abstract}
\maketitle
\tableofcontents

\section{Introduction and main results}\label{sec:intro}

Let $L$ be a number field of degree $2d$ containing a CM field,
and let $K$ be its maximal CM subfield. Write $\A=L_\infty\times\A_f$
for the ad\`ele ring of $L$, where $L_\infty=L\otimes_\Q\R$ and $\A_f$ is the finite part.
For $n\ge2$ and a $p$-ordinary cohomological automorphic representation $\Pi=\Sigma\boxtimes\Sigma'$
of $\GL_n(\A)\times\GL_n(\A)$ with $p$ a prime number, we study the $p$-adic interpolation of critical values at
$s=0$ of the completed Rankin--Selberg functions
\[
\LSval(s,\Pi\times\chi)=\LSval(s,\Sigma\times\Sigma'\times\chi)
\]
as $\chi$ varies over algebraic Hecke characters of $L$.
We assume that $\Sigma$ is tamely isobaric and generic at infinity
and that $\Sigma'$ is cuspidal.

Fix ordinary refinements of $\Pi$ at $p$, a CM type $\Phi$ and a conductor
bound away from $p$. Theorem~\ref{thm:main} interpolates all balanced
twists by a distribution of finite order on the ray class group
\eqref{eq:ray}. The mirabolic Eisenstein series in the equal-rank Rankin--Selberg integrals depends
on $\omega_\Pi\chi^n$, where $\omega_\Pi$ is the product of the central
characters of $\Sigma$ and $\Sigma'$. Its coefficient system thus varies
with the infinity type. We realize the cohomology classes of these Eisenstein series as
moments of a single equivariant Eisenstein--Kronecker class attached to a CM abelian variety. When $\Phi$ is ordinary, we obtain a bounded measure uniquely determined by interpolation.

The Hodge--Tate periods in \eqref{eq:target} make every nonzero
interpolation value transcendental over $\Qp$.
For ordinary $\Phi$, the Galois group over the $p$-adic completion
of the rationality field $\Q(\Pi)$ acts on the measure by a scalar
and a translation. If this measure is nonzero, no nonzero scalar
multiple descends to a finite extension of $\Qp$. In Theorem~\ref{thm:coefficients}
we obtain descent to the completion of $\Q(\Pi)$ by rescaling
and convolving with a unit for ordinary $\Phi$, and by normalizing
the moments individually otherwise.

For CM fields we apply the interpolation formula to Fourier--Jacobi periods of unitary groups in Section~\ref{sec:fj}. The $p$-adic
arithmetic Gan--Gross--Prasad conjecture for Bessel periods \cite{DZ24} suggests further arithmetic applications in the Fourier--Jacobi case.

\medskip
\emph{Earlier work.}
For two elliptic newforms of weights $k_1>k_2$, Shimura \cite{Sh76}
related the critical values at $k_2\le j<k_1$ to powers of $\pi$
and the Petersson norm of the higher-weight form. When that form
is ordinary, Panchishkin \cite{Pan82} and Hida \cite{Hi85}
independently constructed $p$-adic Rankin--Selberg functions.
Hida \cite{Hi88} allowed both forms to vary in ordinary families.
For Hilbert modular forms see \cite{Sh78,Pan89,Hi91,Hi96}.

For primitive $p$-adic $\LSval$-functions of two Hida families
see Chen and Hsieh \cite{CH20}, for finite-slope interpolation
\cite{Loe18}, \cite[Appendix~B]{AI21} and \cite[\S7.3]{GPRJ25},
and for universal deformation families \cite{Loe23,HL}.
For Beilinson--Flach classes see \cite{LLZ14,BDR15,LZ16,KLZ17,BLLV19,KLZ20}.

Let $M/F$ be a CM quadratic extension.
Write $\pi_M,\pi'_M$ for the base changes of cuspidal
representations $\pi,\pi'$ of $\GL_2(\A_F)$ and $\theta_\chi$
for the automorphic induction of a Hecke character $\chi$ of $M$.
The tensor identity for induction gives
\[
 \begin{aligned}
 \LSval(s,\pi\times\theta_\chi)
    &=\LSval(s,\pi_M\times\chi),\\
 \LSval(s,\pi\times\pi'\times\theta_\chi)
    &=\LSval(s,\pi_M\times \pi'_M\times\chi).
 \end{aligned}
\]
For the first identity with $F=\Q$ see Perrin-Riou \cite{PR88} and
Bertolini, Darmon and Prasanna \cite{BDP13}. In work on Iwasawa main
conjectures, Skinner and Urban \cite[\S12.3]{SU14} and Wan
\cite[\S7E]{Wan20} treat theta series of lower and higher weight
than the other form, respectively. For Hida families over totally real
fields see Disegni \cite{Dis23}.
The second identity gives an equal-rank convolution over $M$.
For $M$ imaginary quadratic, Alonso, Castella and Rivero
\cite[\S7]{ACR25} studied its anticyclotomic Iwasawa theory via
Hsieh's triple product $p$-adic $\LSval$-function
\cite[Theorem~A]{Hsi21} with a CM Hida family.

Over totally imaginary fields, Hida \cite{Hi94} studied complex
critical values for $n=2$. For general $n$, Greni\'e
\cite[Theorem~2]{Gre03} formulated a period relation with undetermined Gauss sum and archimedean factors. In joint work with Jin, Li and Sun \cite[Theorems~1.2 and~1.3]{JLLS},
we proved rationality of the relevant Eisenstein cohomology spaces
and determined both factors. We use the Galois equivariance of this formula
in Section~\ref{sec:rationality}. Raghuram \cite[Theorem~5.16]{Rag25}
proved a rationality theorem for normalized ratios of consecutive
critical values for $\GL_n\times\GL_{n'}$, including $n=n'$.

Kings and Sprang \cite{KS} studied critical Hecke $\LSval$-values
via equivariant Eisenstein--Kronecker classes. Their $p$-adic Fourier
theory \cite{KSII} gave interpolation at unramified primes for arbitrary
CM types. We apply their finite Fourier transform to complementary
subgroups of the $p$-power torsion of a CM abelian variety and its dual.
The two variables of the Poincar\'e bundle yield the two symmetric
powers in \eqref{eq:coeff} by differentiation. Our integral trace
estimate (Proposition~\ref{jet:bound}) also applies at ramified primes.

Beuzart-Plessis and Dimitrakopoulou have announced a construction
of $p$-adic $\LSval$-functions for $\mathrm U(n)\times\mathrm U(n)$
using Fourier--Jacobi periods and Mumford's construction of theta
series. They work with a unitary group $\mathrm U(n)$ compact at infinity, over
$\Q$ and an imaginary quadratic field in which $p$ splits.

\subsection{Balanced characters}\label{intro:balanced}
For a number field $F$ put $\Emb_F=\Hom(F,\QQbar)$ and write
$\bar\iota$ for the complex conjugate of $\iota\in\Emb_F$.
For $\iota\in\Emb_L$ we also write $\iota$ for its $\R$-linear extension to $L_\infty$.
A CM type of $K$ selects one embedding from each conjugate pair in $\Emb_K$.
We call its inverse image in $\Emb_L$ a CM type of $L$.
Write $F_\lambda$ for the irreducible algebraic
representation of
$\GL_n(L_\C)=\prod_{\iota\in \Emb_L}\GL_n(\C)$ of highest weight
$\lambda=(\lambda^\iota)_{\iota\in \Emb_L}$ relative to the upper
triangular Borel, where $L_\C=L\otimes_\Q\C$ and $\lambda^\iota=(\lambda_1^\iota\ge\cdots\ge\lambda_n^\iota)\in\Z^n$.
Write $|\lambda^\iota|=\sum_i\lambda_i^\iota$.
Suppose $\Sigma$ and $\Sigma'$ are cohomological of weights
$\mu$ and $\nu$, respectively. Thus their archimedean components have nonzero
relative Lie algebra cohomology with respect to
$\wt K_\infty=Z_{\GL_n}(L_\infty)\prod_{v\mid\infty}\mathrm U(n)$ and coefficients in $F_\mu^\vee$ and $F_{\nu}^\vee$. 
By tame isobaricity \cite[Definition~6.1]{JLLS} we mean that
\[
\Sigma=\Sigma_1\boxplus\cdots\boxplus\Sigma_k,\qquad
 \Sigma_i\ \text{cuspidal on }\GL_{n_i}(\A),
 \quad \sum_i n_i=n ,
\]
where the real exponents $t_i$ for which
$\Sigma_i\otimes|\det|_\A^{-t_i}$ is unitary satisfy
$t_1\ge\cdots\ge t_k$, and 
$\Sigma_i$ is isomorphic to neither $\Sigma_j$ nor
$\Sigma_j\otimes|\det|_{\A}$ for $i\ne j$ with $n_i=n_j$.

For an algebraic Hecke character
$\chi:L^\times\backslash\A^\times\to\C^\times$ of infinity
type $\wtype=(k_\iota)_{\iota\in \Emb_L}$ write
\[
 \chi_\infty(z)=\prod_{\iota\in \Emb_L}\iota(z)^{k_\iota},
 \qquad \eta=\omega_\Pi\chi^n,\qquad
 \eta_\iota=|\mu^\iota|+|\nu^\iota|+nk_\iota .
\]
Fix a CM type $\Phi$ of $L$. For each $v\mid\infty$ we identify $L_v$ with
$\C$ via the unique $\phi\in\Phi$ inducing $v$. We require
\begin{equation}\label{eq:inftype}
\eta_\phi=n+a_\phi,\qquad
 \eta_{\bar\phi}=-b_{\bar\phi},\qquad
 a_\phi,b_{\bar\phi}\ge0\quad(\phi\in\Phi).
\end{equation}
By purity, $w_\eta=\eta_\phi+\eta_{\bar\phi}=n+a_\phi-b_{\bar\phi}$
is independent of $\phi\in\Phi$. 
Put 
\begin{equation}\label{abd}
a=\sum_{\phi\in\Phi} a_\phi,\qquad b=\sum_{\phi\in\Phi} b_{\bar\phi}\qquad \text{and}\qquad D=nd.
\end{equation} Let
$V_\iota$ denote the standard representation of the $\iota$-factor of $\GL_n(L_\C)$.
Set $F_\chi=\bigotimes_{\iota\in \Emb_L}\det^{k_\iota}$ and
\begin{equation}\label{eq:coeff}
 F_\eta^\vee=\bigotimes_{\phi\in\Phi}
 \left(\det V_\phi\otimes\Sym^{a_\phi}V_\phi
 \otimes\Sym^{b_{\bar\phi}}(V_{\bar\phi}^\vee)\right).
\end{equation}
We say that $\chi$ is
balanced if
\begin{equation}\label{eq:bal}
 (F_\mu\otimes F_{\nu}\otimes F_\eta\otimes F_\chi)^{\GL_n(L_\C)}
 \ne0,
\end{equation}
in which case the invariant space is one-dimensional and $s=0$ is critical for
$\LSval(s,\Pi\times\chi)$ by \cite[Lemma 2.7]{JLS} and \cite[\S1]{JLLS}. 

Let $K^+$ be the maximal totally real subfield of $K$.
As in \cite[\S5.2]{JLLS}, order $\Emb_{K^+}$ and each fiber of
$\Phi\to\Emb_{K^+}$. This orders $\Phi$ lexicographically.
Replacing each $\phi$ by $(\bar\phi,\phi)$ gives our order on $\Emb_L$.

\subsection{The ray class group}\label{intro:ray}
Let $\Cp$ be the completion of an algebraic closure $\overline{\Qp}$ of $\Qp$.
Fix $\iotaP:\QQbar\hookrightarrow\overline{\Qp}$ and a nonzero integral
ideal $\mathfrak f$ of $L$ prime to $p$. Put $L_p=L\otimes_\Q\Qp=\prod_{v\mid p}L_v$.
For $x\in\A$ we write $x=(x_\infty,x_f)$, $x_f=(x^p,x_p)$ and
$x_p=(x_v)_{v\mid p}$, with $x^p$ the finite part away from $p$.
We use the same subscripts and superscripts for matrices and characters.
For $\iota\in\Emb_L$ let $v(\iota)$ be the place induced by
$\iota_p=\iotaP\circ\iota: L\hookrightarrow \overline{\Q_p}$. We also write $\iota_p$ for its extension to
$L_{v(\iota)}$ and its composite with the projection $L_p\to L_{v(\iota)}$. Put
\begin{equation}\label{eq:ray}
 \cR_r=L^\times\backslash\A_f^\times/U(\mathfrak f p^r),
 \qquad \cR=\varprojlim_{r\ge1}\cR_r ,
\end{equation}
where $\wh{\cO}_L=\cO_L\otimes_\Z\wh\Z$ and
$U(\mathfrak a)=\{u\in\wh{\cO}_L^\times:u-1\in\mathfrak a\wh{\cO}_L\}$
for each nonzero integral ideal $\mathfrak a$ of $L$.
For any algebraic Hecke character $\chi$ of type $\wtype$ define
its $p$-adic avatar by
\[
\wh\chi: \A_f^\times \to \Cp^\times,\qquad x\mapsto\iotaP\chi_f(x)\prod_\iota\iota_p(x_p)^{k_\iota}.
\]
If $\chi$ has conductor dividing $\mathfrak f p^\infty$, then
$\wh\chi$ descends to a locally analytic character of $\cR$.
Let $\cX_\Phi$ consist of such $\chi$ satisfying \eqref{eq:inftype}
and \eqref{eq:bal}, and let $\cB_\Phi$ be the finite set of their infinity types. Assume $\cB_\Phi\ne\varnothing$. 
For each $\wtype\in\cB_\Phi$ choose $\chi_\wtype\in\cX_\Phi$ of this
type and put $\eta_\wtype=\omega_\Pi\chi_\wtype^n$. The characters of
this type in $\cX_\Phi$ are precisely $\chi_\wtype\rho$ for finite
characters $\rho$ of $\cR$. We identify complex and $p$-adic finite
characters via $\iotaP$.

For $v\mid p$ let $\Emb_{L,v}=\{\iota:v(\iota)=v\}$. Fix a set $S$ of places over $p$ such that
\[
 \{v:\Emb_{L,v}\subset\Phi\}\ \subset\ S\
 \subset\ \{v:\Emb_{L,v}\cap\Phi\ne\varnothing\}.
\]

\begin{definition}\label{def:ord}
We say that $\Phi$ is ordinary at $p$ if $\Emb_{L,v}$ is contained
in either $\Phi$ or $\bar\Phi$ for every $v\mid p$, in which case $S =
\{v(\phi):\phi\in\Phi\}$.
\end{definition}

If $\Emb_{L,v}$ meets both $\Phi$ and $\bar\Phi$, then the local factor in \eqref{eq:localfactor} depends on whether $v$ belongs to $S$.

\subsection{Refinements and modifying factors}
Let $v_p$ be the valuation on $\Cp$ normalized by $v_p(p)=1$. Let $\bar B_n = T_n \bar N_n$ be the lower triangular Borel subgroup of $\GL_n$. With the convention of \cite[Definition~2.4, Lemma~8.4]{LiuSun}, a refinement of $\Pi$ at $v\mid p$
gives $\QQbar$-valued smooth characters $\kappa_{v,i}$ and $\kappa'_{v,i}$ of
$L_v^\times$ and $\GL_n(L_v)$-equivariant surjections
\begin{equation} \label{ind}
 \Ind_{\bar B_n(L_v)}^{\GL_n(L_v)}(\kappa_{v,1}\otimes\cdots\otimes\kappa_{v,n})\twoheadrightarrow\Sigma_v,
 \qquad
 \Ind_{\bar B_n(L_v)}^{\GL_n(L_v)}(\kappa'_{v,1}\otimes\cdots\otimes\kappa'_{v,n})\twoheadrightarrow\Sigma'_v,
 \end{equation}
 where the inductions are normalized. 
We call this refinement ordinary if
\begin{equation}\label{eq:ord}
 v_p(\iotaP\kappa_{v,i}(p))=-\sum_{\iota\in \Emb_{L,v}}
     \left(\mu_i^\iota+\frac{n+1-2i}{2}\right),\qquad
 v_p(\iotaP\kappa'_{v,i}(p))=-\sum_{\iota\in \Emb_{L,v}}
     \left(\nu_i^{\iota}+\frac{n+1-2i}{2}\right).
\end{equation}
Assume that $\Pi$ has an ordinary refinement at every $v\mid p$ as above. 

Fix the additive character $\psi=\otimes_v\psi_v$ of $L\backslash\A$ given by
\begin{equation}\label{eq:psi}
 L\backslash\A \xrightarrow{\Tr_{L/\Q}}\Q\backslash\A_\Q \longrightarrow \Q\backslash\A_\Q/\wh\Z \simeq \Z\backslash\R \xrightarrow{\ \psi_\R \ } \C^\times,
\end{equation}
where $\psi_\R(x)=e^{2\pi {\rm i} x}$, $\mathrm i=\sqrt{-1}$.
At a finite place $v$ let $\cO_v$, $\mathfrak D_v$ and $q_v$ denote
the ring of integers of $L_v$, its different and its residue cardinality.
Put $c_v=q_v^{-\ord_v(\mathfrak D_v)/2}$ and $\epsilon_v=\bfone_S(v)$.
We normalize the Haar measure $\od x_v$ on $L_v$ by $\vol(\cO_v)=1$, and for Tate's $\gamma$-factors
\cite{Tate79} we use the self-dual measure $c_v\,\od x_v$ for $\psi_v$
and the Fourier transform preceding \eqref{loc:evaluation}.

For $v\mid p$ put $I(v)=\{(i,j):1\le i,j\le n,\ i+j\le n+\epsilon_v\}$ and
\begin{equation}\label{eq:localfactor}
 \Eul_{v,S}(s,\chi_v)=
 \eta_v(-1)\prod_{j=1}^n\kappa'_{v,j}(-1)^{n-j}
 \frac{c_v^{-\#I(v)}
 \displaystyle\prod_{(i,j)\in I(v)}
\gamma(s,\kappa_{v,i}\kappa'_{v,j}\chi_v,\psi_v)^{-1}}
      {\LSval(s,\Pi_v\times\chi_v)},
\end{equation}
which is holomorphic at $s=0$ by Proposition~\ref{loc:formula}.
The factors $\Eul_{v,S}(0,\chi_v)$ give the $p$-adic modification
in \eqref{eq:target}, compatible with the conjecture of Coates
and Perrin-Riou \cite{CPR89, Co89a, Co89b} when $\Phi$ is ordinary. 

\subsection{The interpolation formula}\label{intro:interpolation}
Write $\Omega(\Pi)$ for the Whittaker period in \eqref{eq:varpi}
and $Z_{\infty,\wtype}$ for the normalized archimedean modular symbol
in \eqref{eq:arch}. The Hodge--Tate period product $P_p(\eta)$ in
\eqref{eq:pperiods} and the complex period product $P_\infty(\eta)$ in
\eqref{heat:period} depend only on the infinity type of $\eta$. Let
$D_\wtype\in\{\pm1\}$ be the sign in \eqref{eq:d0}.
Corollary~\ref{loc:archratio} gives an explicit formula for
$D_\wtype Z_{\infty,\wtype}$. With $a,b$ as in \eqref{abd}, put
\[
 C_{\infty,\wtype}=(-1)^{a+b+d-1+\binom d2}
 P_\infty(\eta)\prod_{\phi\in\Phi}\Gamma(\eta_\phi).
\]
With $\Gamma_\C(s)=2(2\pi)^{-s}\Gamma(s)$
we have $\LSval(0,\eta_\infty)=\prod_{\phi\in\Phi}\Gamma_\C(\eta_\phi)$.
In particular
\[
 \frac{C_{\infty,\wtype}}{\LSval(0,\eta_\infty)}=
 \frac{(-1)^{a+b+d-1+\binom d2}}{2^d}
 \prod_{\phi\in\Phi}
 \left(\frac{2\pi}{\Omega_\phi}\right)^{\eta_\phi}
 \left(\frac{2\pi\mathrm i}{\Omega^\vee_{\bar\phi}}\right)^{-\eta_{\bar\phi}},
\]
where $\Omega_\phi$ and $\Omega^\vee_{\bar\phi}$ are the
periods in \eqref{eq:periods}, with the restriction to $K$ understood.
For $\chi=\chi_\wtype\rho\in\cX_\Phi$ put
\begin{equation}\label{eq:target}
 \mathscr V(\chi)= P_p(\eta)\,\iotaP\left(
 \frac{C_{\infty,\wtype} D_\wtype Z_{\infty,\wtype}}
 {\Omega(\Pi)\LSval(0,\eta_\infty)}
 \LSval(0,\Pi\times\chi)\prod_{v\mid p}\Eul_{v,S}(0,\chi_v)
 \right).
\end{equation}

Put $e=\dim_{\Qp}\Lie \cR$. A distribution on $\cR$ is a continuous
linear functional on the space of locally analytic functions $\cR\to\Cp$.
It has order at most $u\ge0$ if, in coordinates $x\in\Zp^e$ on each
coset of an open subgroup isomorphic to $\Zp^e$, its values on
$\binom{x}{\bm m}=\prod_{i=1}^e\binom{x_i}{m_i}$, extended by zero,
are $O((1+|\bm m|)^u)$ in $p$-adic absolute value, where
$\bm m\in\Z_{\ge0}^e$ and $|\bm m|=\sum_i m_i$. It is
defined over a complete field $E\subset\Cp$
if it maps $E$-valued locally analytic functions into $E$.
A bounded measure is a distribution extending continuously to
$C(\cR,\Cp)$ with the supremum norm. 
We write $\cO_E[[\cR]][1/p]$ for the convolution algebra of bounded measures defined over $E$.

For every complete field $E\subset \C_p$, denote by $G_E$ the subgroup of
$\Gal(\overline{\Qp}/\Qp)$ fixing $E$ pointwise by continuity.
For $\sigma\in G_{\Qp}$ put $(\sigma\iota)_p=\sigma\circ\iota_p$,
$({}^{\sigma}\wtype)_\iota=k_{\sigma^{-1}\iota}$ and
$\wh{{}^{\sigma}\chi}=\sigma\circ\wh\chi$.
For non-ordinary $\Phi$, let $E_{\cB}$ be the fixed field in
$\overline{\Qp}$ of the setwise stabilizer of $\cB_\Phi$.
Then $G_{E_{\cB}}$ preserves $\cX_\Phi$ since conjugation preserves
conductors. For $\chi\in\cX_\Phi$ let $E_\chi=E_{\cB}(\wh\chi)$
be the finite extension of $E_{\cB}$ generated by the values of $\wh\chi$.
Let $E_{\mathscr V}$ be the closed field generated over $E_{\cB}$ by
\[
 \sum_{\sigma\in G_{E_{\cB}}/G_{E_\chi}}
      \sigma(y)\mathscr V({}^{\sigma}\chi)
 \qquad(\chi\in\cX_\Phi,\ y\in E_\chi),
\]
which are integrals of the functions $x\mapsto\Tr_{E_\chi/E_{\cB}}(y\wh\chi(x))$.

\begin{theoremA}\label{thm:main}
Under the above assumptions, the expression inside $\iotaP$
in \eqref{eq:target} is algebraic. There exists a distribution
$\mathscr D$ of finite order on $\cR$ such that
\[
 \int_{\cR}\wh\chi\,\od\mathscr D=\mathscr V(\chi),
             \qquad \chi\in\cX_\Phi.
\]
\begin{enumerate}
\item If $\Phi$ is ordinary at $p$, there is a unique bounded measure
$\mathscr D$ satisfying this formula. It is defined over the
completion of the unramified $\Zp$-extension of a finite extension
$E/\Qp$ specified in Section~\ref{sec:field}. If $\mathscr D\ne0$,
no nonzero scalar multiple is defined over a finite extension of $\Qp$.

\item If $\Phi$ is non-ordinary, then $\mathscr D$ can be taken
over $E_{\mathscr V}$, which is the smallest complete subfield
of $\Cp$ containing $E_{\cB}$ with this property.
\end{enumerate}
\end{theoremA}

For non-ordinary $\Phi$, put $\delta_{\max}=\max_{\wtype\in\cB_\Phi}\delta_\wtype$,
where $\delta_\wtype=h_S-g_S+d_\wtype$ is the exponent of
Proposition~\ref{jet:bound}, defined by \eqref{jet:hg} and \eqref{jet:m}.
Theorem~\ref{field:intrinsic} gives the order bound
$\#\cB_\Phi-1+\delta_{\max}$ over $E_{\mathscr V}$.
It also gives a criterion for descent
to any complete subfield of $\Cp$ containing $\Qp$.

Let $\Q(\Pi)$ be the fixed field of the stabilizer of the isomorphism
class of $(\Sigma_f,\Sigma'_f)$ in $\Aut(\C)$, and $\Q(\Pi,\chi)$
its extension generated by the values of $\chi_f$. Both are number fields.
For the place $\mathfrak p$ induced by $\iotaP$ put $E_\Pi=\Q(\Pi)_{\mathfrak p}$.
We seek a normalization over $E_\Pi$ independent of the Rankin--Selberg L-values.

For the Katz measure \cite{Kat78}, Hida \cite[\S4]{Hi16} observes
that a branch can have coefficients in $W(\overline{\mathbb F}_p)$
while its principal ideal descends to the Iwasawa algebra
over the integers of a finite extension of $\Qp$.
Yager \cite{Yag82} relates Frobenius on coefficients to translation
in the unramified direction. See also Loeffler and Zerbes
\cite[Proposition~4.9 and \S6.4.3]{LZ14} for regulators and elliptic units.

For a finite extension $E_0/\Qp$ write $\breve E_0=\wh{E_0^{\rm nr}}$
for the completion of its maximal unramified extension, and
let $\varphi_{E_0}$ be arithmetic Frobenius over $E_0$.
For a profinite group $U$ we write $[u]$ for the Dirac
measure at $u\in U$. The augmentation of a measure $Z$ is its
value $Z(\bfone)$ at the trivial character. For $U$ procyclic
and $A_0\in\cO_{E_0}[[U]]^\times$, put
\[
 \mathscr S_{E_0}(U,A_0)=
 \{Z\in\cO_{\breve E_0}[[U]]:\ \varphi_{E_0}(Z)=A_0 Z\},
\]
where Frobenius acts on the coefficients. For a topological
generator $\tau$ of $U$, the $\cO_{E_0}[[U]]$-module
$\mathscr S_{E_0}(U,[\tau])$ is the \emph{Yager module} of
the unramified extension with Galois group $U$ in which
arithmetic Frobenius maps to $\tau$
\cite[\S3.2]{LZ14}. Lemma~\ref{field:yagerlemma} proves
that $\mathscr S_{E_0}(U,A_0)$ is free of rank one and
that every generator is a unit in $\cO_{\breve E_0}[[U]]$.

For $v\mid p$ let $P_v$ be the finite id\`ele equal to $p$ at $v$ and to $1$
elsewhere. Put $P=\prod_{v\mid p}P_v$ and $P_S=\prod_{v\in S}P_v$.
Write $G_\Pi=G_{E_\Pi}$. Let $\deg:G_{\Qp}\to\wh\Z$ be the quotient map by the inertia subgroup 
sending arithmetic Frobenius to $1$. 

Suppose for the moment that $\Phi$ is ordinary and let
$\mathscr D$ be the measure of Theorem~\ref{thm:main}. Put
\[
 T_\Phi=\text{the class of }P^{-\binom n2}P_S^{-n}\text{ in }\cR,
 \qquad H_T=\overline{\langle T_\Phi\rangle},\qquad
 w_\Pi=\wh\omega_\Pi(P_S^{-1})\in\cO_{E_\Pi}^\times .
\]
For the finite character $\lambda:\Zp^\times\to E_\Pi^\times$
of \eqref{field:lambda} define $C_{\Pi,\Phi}$ by
\[
 C_{\Pi,\Phi}\in p^\Z\gaussp(\lambda)\iotaP(\delta_\Phi^n),\qquad
 -1<v_p(C_{\Pi,\Phi})\le0,
\]
with $\gaussp(\lambda)$ and $\delta_\Phi$ as in \eqref{gauss} and
\eqref{deltaPhi}. 
By Proposition~\ref{field:globalequivariance},
for $\sigma\in G_\Pi$ acting on the coefficients we have
\[
 \sigma(C_{\Pi,\Phi}^{-1}\mathscr D)
 =w_\Pi^{\deg\sigma}[T_\Phi^{\deg\sigma}]*
        (C_{\Pi,\Phi}^{-1}\mathscr D).
\]
Let $f_\Pi$ be the inertia degree of $E_\Pi/\Q_p$. We call
\[
 \mathscr S_{\Pi,\Phi}=
 \mathscr S_{E_\Pi}\bigl(H_T,w_\Pi^{f_\Pi}[T_\Phi^{f_\Pi}]\bigr)
\]
the \textit{twisted Yager module} for $(w_\Pi,T_\Phi)$ over $E_\Pi$.
Convolution with the inverse of a generator makes
$C_{\Pi,\Phi}^{-1}\mathscr D$ invariant under $G_\Pi$
(Theorem~\ref{field:rationality}). For non-ordinary $\Phi$,
we normalize the moments individually.

\begin{theoremA}\label{thm:coefficients}
There are factors $\beta_\Phi(\chi)\in\Cp^\times$ with
$0\le v_p(\beta_\Phi(\chi))<1$ and a distribution
$\mathscr L_{\Pi,\Phi}$ of finite order
defined over $E_\Pi$ such that
\begin{equation}\label{eq:rationalintro}
 \int_{\cR}\wh\chi\,\od\mathscr L_{\Pi,\Phi}
   =\beta_\Phi(\chi)\mathscr V(\chi)
   \in\Q(\Pi,\chi)_{\mathfrak p},
 \qquad\chi\in\cX_\Phi.
\end{equation}
\begin{enumerate}
\item For ordinary $\Phi$ let $\mathscr D$ be the bounded measure
of Theorem~\ref{thm:main}. For any generator $\cY$ of
$\mathscr S_{\Pi,\Phi}$ over $\cO_{E_\Pi}[[H_T]]$ one may take
\[
 \beta_\Phi(\chi)=\bigl(C_{\Pi,\Phi}\cY(\wh\chi)\bigr)^{-1},
 \qquad
 \mathscr L_{\Pi,\Phi}=C_{\Pi,\Phi}^{-1}\cY^{-1}*\mathscr D
 \in\cO_{E_\Pi}[[\cR]][1/p].
\]
The principal ideal $(\mathscr L_{\Pi,\Phi})$
is independent of the generator $\cY$, and one can choose
$\cY=y_\Pi\cY_\Phi$ with
\[
 y_\Pi\in\cO_{\breve E_\Pi}^\times,\qquad
 \varphi_{E_\Pi}(y_\Pi)=w_\Pi^{f_\Pi}y_\Pi,\qquad
 \cY_\Phi\in\mathscr S_{\Qp}(H_T,[T_\Phi]),\qquad
 \cY_\Phi(\bfone)=1,
\]
where $\cY_\Phi$ generates $\mathscr S_{\Qp}(H_T,[T_\Phi])$
over $\Zp[[H_T]]$. 
\item For non-ordinary $\Phi$, one may take $\beta_\Phi(\chi)$ as in \eqref{field:starcorrection}, which depends on
the representatives of the Deligne periods chosen in Section~\ref{sec:reflex}.
\end{enumerate}
\end{theoremA}

For ordinary $\Phi$ and $\cY=y_\Pi\cY_\Phi$, $\beta_\Phi(\chi)$
depends only on $\wh\chi|_{H_T}$, hence is
unchanged by finite cyclotomic twists
(Corollary~\ref{field:quotientrationality}).

For ordinary $\Phi$, one nonzero specialization \eqref{eq:seed}
implies nonvanishing of the complex values for all but finitely many
finite twists along each $\Zp$-quotient of $\cR$ (Proposition~\ref{prop:twists}).
Over CM fields we apply this to the central values in Y.~Liu's work on
Fourier--Jacobi cycles of unitary groups \cite{Liu21}. The theorem of Boisseau,
Lu and Xue \cite{BLX} then gives nonvanishing of Fourier--Jacobi periods
in anticyclotomic families (Corollary~\ref{cor:fj}).

\subsection{Outline of the proof}
In Section~\ref{sec:periods} we choose the test functions away from $p$
in the Rankin--Selberg integral. In Section~\ref{sec:local} we translate
the two Whittaker functions at $p$ towards opposite Borels.
Sections~\ref{sec:levels}--\ref{sec:jets}
recover the same Schwartz functions from derivatives of an
Eisenstein--Kronecker class by finite Fourier inversion.

Over $\C$, integration along the archimedean centre
lowers the degree from $nd-1$ to $d(n-1)$ and gives the Eisenstein cochain (Proposition~\ref{heat:push}). In \cite{JLLS} we used this cochain to prove period relations in one balanced range and treated the other by the functional equation. 
In contrast, both the finite Schwartz function and its Fourier transform
vanish at zero in this paper, which permits unfolding in both balanced ranges
without division by a finite Hecke $\LSval$-value
(Proposition~\ref{prop:comparison}).

At $p$ we retain degree $nd-1$. For ordinary $\Phi$ the opposite Borels
and Proposition~\ref{jet:ord} give the divisibility
\eqref{eq:divided} on coefficients, hence the congruence
\eqref{eq:congr} on cap products. This finite level argument
uses the idea of opposite Borels from our joint work with Sun \cite{LiuSun} on modular symbols of relative completed cohomology.
Section~\ref{sec:dist} removes the auxiliary factors in the
measure algebra for ordinary $\Phi$ and on finite quotients in
general. In the latter case we separate the infinity types by
differential operators on locally analytic functions.

Section~\ref{sec:field} computes the Galois action from the
torsion data. In Section~\ref{sec:rationality} the comparison
with periods of the reflex motive, following Blasius \cite{Bl86} and Kufner
\cite{Kuf}, and the period relation of \cite{JLLS} yield
Theorem~\ref{thm:coefficients}.

\subsection{Acknowledgement} We thank Binyong Sun for his long-standing collaboration and unwavering support. We thank Andrew Graham, Liang Xiao and Wei Zhang for their interest in this problem and helpful conversations. We also thank Rapha\"el Beuzart-Plessis and Xenia Dimitrakopoulou for giving talks on their joint work at Zhejiang University. 

The author was supported in part by National Key R \& D Program of China No. 2022YFA1005300 and National Natural Science Foundation of China No. 12526208.

\subsection{AI disclosure}
The author formulated the main interpolation and rationality theorems and developed the proof strategies. ChatGPT (OpenAI) was used to check arguments, locate references, and revise substantial parts of the manuscript. The author has independently verified the mathematical arguments and takes full responsibility for the content of this article.

\section{Whittaker periods and test functions}\label{sec:periods}

In this section, we normalize the local Rankin--Selberg integrals and fix the Whittaker
period. At the finite places away from $p$ we choose test data valid
for all characters satisfying the tame conductor bound.

\subsection{Measures and integrals}\label{periods:measures}

Let $N_n$ denote the upper triangular maximal unipotent subgroup of $\GL_n$ and put
\[
 \psi_{N_n}=\bigotimes_v\psi_{N_n,v},\qquad
 \psi_{N_n}(u)=\psi\left(\sum_{i=1}^{n-1}u_{i,i+1}\right),
 \qquad u\in N_n(\A).
\]
Write $|\cdot|_v$ for the normalized absolute value on $L_v$
and $|\cdot|_f$ for the finite id\'elic norm.
At finite places give $\cO_v$, $\cO_v^\times$ and $\GL_n(\cO_v)$
volume one for Haar measures $\od x_v$, $\od^\times x_v$ and $\od g_v$,
respectively, and use the quotient measure on $\PGL_n(L_v)$. Take the Haar measures on $L_v$ for $v\mid\infty$ such that the product measure on $\A$ is self-dual for $\psi$.
The product measure on the strictly upper entries of $N_n$
thus gives $N_n(L)\backslash N_n(\A)$ volume one.
Fix a Haar measure $\prod_{v\mid\infty}\od g_v$ on $\PGL_n(L_\infty)$ and use
its pushforward to $\GL_n(L_\infty)/\wt K_\infty$. We use quotient measures on all quotients by $N_n$.

At each place $v$ let $I_v(\Sigma) = \Sigma_{1,v}\times\cdots\times \Sigma_{k,v}$ be the normalized smooth induction
from the upper triangular parabolic subgroup of type $(n_1,\ldots,n_k)$, which is isomorphic to the standard module with Langlands quotient $\Sigma_v$ by \cite[Theorem 4.1]{JLS26}. Put $I_v(\Pi)=I_v(\Sigma)\boxtimes\Sigma'_v$, which is isomorphic to its Whittaker model with respect to $\psi_{N_n,v}\boxtimes\psi_{N_n,v}^{-1}$. Denote this Whittaker model by $I_v^{\rm whi}(\Pi)$ as in \cite[\S6.2]{JLLS}.

Let $P_n\subset\GL_n$ be the standard upper parabolic of type
$(n-1,1)$. We use the degenerate principal series
\begin{equation} \label{degen}
I_{\eta,s,v}= {}^{\rm u}\Ind^{\GL_n(L_v)}_{P_n(L_v)}(1\otimes \eta_v^{-1}|\cdot|_v^{-ns}),\qquad s\in \C,
\end{equation}
where ${}^{\rm u}\Ind$ denotes unnormalized smooth induction.
For $W\otimes W'\in I_v^{\rm whi}(\Pi)$ and $f_s\in I_{\eta,s,v}$
we put, whenever the integral converges,
\[
 Z_v^{\rm pr}(s,W,W',f_s)=
 \int_{N_n(L_v)\backslash\PGL_n(L_v)}
 W(g)W'(g)f_s(g)\chi_v(\det g)|\det g|_v^s\,\od g.
\]
For a flat section $f_s$ the integral converges absolutely for
$\Re(s)$ sufficiently large and extends meromorphically to $\C$.

At $v\nmid\infty$, for a Schwartz--Bruhat function
$\varphi\in\cS(L_v^{1\times n})$ put
\begin{equation}\label{eq:aff}
 Z_v(s,W,W',\varphi;\chi_v)=
 \int_{N_n(L_v)\backslash\GL_n(L_v)}
 W(g)W'(g)\varphi(e_ng)\chi_v(\det g)|\det g|_v^s\,\od g,
\end{equation}
where $e_n=(0,\ldots,0,1)\in L_v^{1\times n}$.
Integration over the centre in
\eqref{eq:aff} gives, for $\Re(s)$ sufficiently large,
\begin{equation}\label{eq:mellin}
 \begin{split}
 f_{\varphi,s}(g)&=\int_{L_v^\times}\varphi(te_ng)
                         \eta_v(t)|t|_v^{ns}\,\od^\times t,\\
 Z_v(s,W,W',\varphi;\chi_v)&=Z_v^{\rm pr}(s,W,W',f_{\varphi,s}).
 \end{split}
\end{equation}

At $v\mid\infty$, extend each $f_0\in I_{\eta,0,v}$ to
a flat section $f_s\in I_{\eta,s,v}$ by fixing its restriction to $\mathrm U(n)$. Following \cite{JLLS}, put
\begin{equation}\label{eq:normalized}
 Z_v^\circ(W,W',f_0)=\left.
 \frac{\LSval(ns,\eta_v)}{\LSval(s,\Pi_v\times\chi_v)}
 Z_v^{\rm pr}(s,W,W',f_s)\right|_{s=0},
\end{equation}
which is well-defined and not identically zero by \cite[\S1.4.2, Proposition~3.2 and Theorem~1.6]{JLS}.

\subsection{The coefficient system}\label{periods:coeff}
Following \cite{LLS}, for a highest weight $\lambda=(\lambda^\iota)_{\iota\in\Emb_L}$ we realize $F_\lambda$ as the algebraic induction 
${}^{\rm alg}\Ind^{\GL_n(L_\C)}_{\bar B_n(L_\C)}\lambda$, where by abuse of notation we also write $\lambda$ for the algebraic character corresponding to it.
We normalize the highest weight vector $v_\lambda\in F_\lambda$ by $v_\lambda(1)=1$. For every $g\in \GL_n(L_\C)$, we have the element $\ev_g\in F_\lambda^\vee$ sending $f\in F_\lambda$ to $f(g)$. 
We use the same notation for the $\QQbar$-structures given by similar
realizations and \eqref{eq:coeff}, and for their scalar extensions.

We normalize the generator of the space in \eqref{eq:bal} as follows. 
 Write $w_m\in\GL_m(\Z)$ for the
antidiagonal permutation matrix, and $e_m=(0,\ldots,0,1)\in \Z^{1\times m}$. Following
\cite[(1.7)]{LLSS}, set $z_0$ equal to the empty matrix,
$z_1=1$, $\hat z_m=\diag(z_{m-1},1)$ and inductively
\begin{equation}\label{loc:recursion}
 z_{m+1}=\begin{pmatrix}w_m\hat z_m^{-\rm t} &0 \\ 0 & 1\end{pmatrix} 
 \begin{pmatrix}
 z_m^{\rm t} w_m z_m & e_m^{\rm t}\\
 0 &1
 \end{pmatrix}\in {\rm SL}_{m+1}(\Z),
\end{equation}
where $g^{-\rm t}$ denotes the inverse transpose. 

For a commutative ring $R$ we realize the standard representation $V$
of $\GL_n$ and its dual by $V(R)=R^{n\times1}$ and $V^\vee(R)=R^{1\times n}$.
We also use the right actions $v\mapsto g^{-1}v$ and $\ell\mapsto\ell g$,
respectively, for $g\in\GL_n(R)$.
Let $\cB=\bar B_n\backslash\GL_n$ be the flag variety. It follows from
\cite[Lemma~1.1]{LLSS} and the involution 
\begin{equation}\label{inv}
g\mapsto \breve g=w_n g^{-\rm t}w_n
\end{equation}
of $\GL_n$, which stabilizes $\bar B_n$, that the diagonal right actions of $\GL_n$ on 
\[
\cB\times \cB\times V  \qquad \text{and} \qquad  \cB\times \cB\times V^\vee
\]
have unique Zariski open orbits represented by 
\begin{equation}\label{loc:twoorbits}
 (w_n z_n^{-\rm t},w_n \hat z_n^{-\rm t},e_n^{\rm t}) \qquad \text{and} \qquad (z_n, \hat z_n,e_n)
\end{equation}
respectively. Let $L_{\overline\Q}= L\otimes_\Q\overline{\Q}$. Define $\bm{z} = (\bm{z}_\iota)_{\iota\in \Emb_L}, \,
\bm{z}'=(\bm{z}'_\iota)_{\iota\in \Emb_L}\in \GL_n(L_{\overline\Q})$ by
\[
(\bm{z}_\phi,\bm{z}'_\phi) = (w_n z_n^{-\rm t},w_n \hat z_n^{-\rm t}),\qquad (\bm{z}_{\bar \phi}, \bm{z}'_{\bar \phi}) =
(z_n, \hat z_n),\qquad \phi\in\Phi.
\]

For a vector space $\cV$ and $v\in \cV$, write $v^m$ for the image of $v^{\otimes m}\in \cV^{\otimes m}$ in $\Sym^m\cV$. For a finite-dimensional $\QQbar$-space $\cV$ and $m\ge0$, pair
$\Sym^m(\cV^\vee)$ with $\Sym^m\cV$ by $\langle P,v^m\rangle=P(v)$.

Let $\{e_{\phi,i}\}_{1\le i\le n}$ be the standard basis of $V_\phi$, and write
\[
\det\nolimits_\phi=e_{\phi,1}\wedge\cdots\wedge e_{\phi,n}\in\det V_\phi.
\] 
For $t=(t_\phi,t_{\bar\phi})_{\phi\in\Phi}
\in\prod_{\phi\in\Phi}(V_\phi\oplus V_{\bar\phi}^\vee)$ put
\[
 Q_\wtype(t) =
 \bigotimes_{\phi\in\Phi}
  \bigl(\det\nolimits_{\phi}\otimes t_\phi^{a_\phi}
                        \otimes t_{\bar\phi}^{b_{\bar\phi}}\bigr)\in F_\eta^\vee.
\]
Then we have the following by \cite[Proposition 1.4]{JLS}.

\begin{lemma}\label{lem:gen}
There is a unique $
 \cP_\wtype\in \Hom_{\GL_n(L_{\QQbar})}\left(F_\mu^\vee\otimes F_{\nu}^\vee\otimes
        F_\eta^\vee\otimes F_\chi^\vee,\QQbar\right)
$
such that 
\[
 \cP_\wtype\bigl(\ev_{\bm{z}}\otimes \ev_{\bm{z}'}\otimes
 Q_\wtype((e_n^{\rm t},e_n)_{\phi\in\Phi})\otimes 1\bigr)=1.
\]
\end{lemma}


Let $v_n = (1,1,\ldots, 1)\in \Z^{1\times n}$. We also have another pair of representatives
\begin{equation}\label{loc:twoorbits2}
(1, w_n, v_n^{\rm t})\qquad \text{and} \qquad (1,w_n, v_n)
\end{equation}
for the unique open $\GL_n$-orbits in $\cB\times \cB\times V$ and $\cB\times \cB\times V^\vee$, respectively.
Define
\begin{equation}\label{eq:d0}
 D_\wtype=\cP_\wtype\bigl(\ev_1\otimes \ev_{w_n}\otimes
 Q_\wtype((v_n^{\rm t},v_n)_{\phi\in\Phi})\otimes 1\bigr)\in\QQbar^\times.
\end{equation}

The following technical lemma compares two representatives 
$(z_n,\hat z_n,e_n)$ in \eqref{loc:twoorbits} and $(1,w_n,v_n)$ in \eqref{loc:twoorbits2} of the unique open $\GL_n$-orbit in $\cB\times\cB\times V^\vee$. We omit its proof, which is by an inductive and tedious matrix computation. 

\begin{lemma}\label{loc:rep}
There exist $\beta_n,\beta'_n \in \bar B_n(\Z)$ and $\gamma_n\in\GL_n(\Z)$ such that
\[
 (z_n, \hat z_n, e_n) =(\beta_n, \beta'_n w_n, v_n)\gamma_n,
\]
and $\beta_n, \beta_n'$ have diagonal entries
\[
 (\beta_n)_{ii}=(-1)^{\min(i-1,n-i)},\qquad
 (\beta'_n)_{ii}=(-1)^{\min(i,n-i)},\quad i=1,2,\ldots,n.
\]
\end{lemma}

\subsection{The archimedean cochain}
Following \cite[\S5]{JLLS}, we specify a generator 
\[
\whitcoch_{\eta_v}\in H^{n-1}(\mathfrak{g}_v,\widetilde K_v; F_{\eta, v}^\vee\otimes I_{\eta, 0, v})
\]
at the complex place $v$ induced by $\phi\in\Phi$, where $(\phi,\bar\phi)$ gives
$\mathfrak g_v=\mathfrak{gl}_n(L_v)\otimes_\R\C
\simeq\mathfrak{gl}_n(\C)\times \mathfrak{gl}_n(\C)$ is given by the pair $(\phi,\bar\phi)$, $\wt K_v=L_v^\times\mathrm U(n)$ and $F_{\eta,v}^\vee$ is the tensor factor indexed by $\phi$ in \eqref{eq:coeff}.

Thus $\eta_v(z)=z^{\eta_\phi}\bar z^{\eta_{\bar\phi}}= z^{n+a_\phi}\bar z^{-b_{\bar\phi}}$.
We realize $I_{\eta,s,v}$ in \eqref{degen}
as the space of smooth functions $f$ on $L_v^{1\times n}\setminus \{0\}$ satisfying
\[
 f(ty)=\eta_v(t)^{-1}|t|_v^{-ns}f(y),
 \qquad t\in L_v^\times,\quad  y\in L_v^{1\times n}\setminus\{0\}.
\]
Indeed, for such $f$ the function $g_v\mapsto f(e_n g_v)$ on $\GL_n(L_v)$ is an element of 
$I_{\eta,s,v}$ and vice versa. Put $Q_v=\|y\|^2=yy^*$, where $*$ denotes conjugate transpose, and $\mathfrak{p}_v= \mathfrak{g}_v/\wt{\mathfrak{k}}_v$, where $\wt{\mathfrak{k}}_v$ is the complexified Lie algebra of $\wt K_v$. Define
a subspace
\[
 \tau_{\eta_v}=
 \left\{\frac{P(\bar y)}{Q_v^{\eta_\phi}}:
           P\text{ homogeneous of degree }\eta_\phi-\eta_{\bar\phi}\right\}
 \subset I_{\eta,0,v}.
\]
By \cite[Lemma~5.1]{JLLS}, $\whitcoch_{\eta_v}$ is represented by
the composite of the $\mathrm U(n)$-equivariant maps
\[
 \bigwedge\nolimits^{n-1}\mathfrak p_v\longrightarrow\det V_\phi\otimes\Sym^n(V_\phi^\vee)
 \longrightarrow F_{\eta,v}^\vee\otimes \tau_{\eta_v}\subset F_{\eta,v}^\vee\otimes I_{\eta,0,v}.
\]
We identify $\mathfrak{p}_v$ with $\mathfrak{gl}_n(\C)/\C I_n$ via
$
 \mathfrak{g}_v\ni (X_\phi,X_{\bar\phi})\mapsto X_\phi +X_{\bar\phi}^{\rm t}\bmod\C I_n.
$
For $X_1,\ldots,X_{n-1}\in\mathfrak{p}_v$ define
\begin{equation}\label{heat:numerator}
 N_v(y)(X_1\wedge\dots\wedge X_{n-1})=
 \det\nolimits_\phi\otimes \det[y^*,X_1y^*,\ldots,X_{n-1}y^*]
 \cdot(y^*)^{a_\phi}\otimes\bar y^{b_{\bar\phi}},
\end{equation}
which is independent of the representatives
of the $X_i$ in $\mathfrak{gl}_n(\C)$. 
For $s\in\C$ define the $\mathrm U(n)$-equivariant map
\begin{equation}\label{heat:angularsign}
 \whitcoch_{\eta_v,s} = (-1)^{\binom n2} \frac{N_v}{Q_v^{\eta_\phi+ns}}: \bigwedge\nolimits^{n-1}\mathfrak{p}_v \longrightarrow F_{\eta,v}^\vee \otimes I_{\eta, s,v}.
\end{equation}
We write $\whitcoch_{\eta_v,s}(y)$ for the map
$X\mapsto\whitcoch_{\eta_v,s}(X)(y)$ with values in $F_{\eta,v}^\vee$.
The cochain $\whitcoch_{\eta_v,0}$ represents the class
$\whitcoch_{\eta_v}$ of \cite[\S5]{JLLS}.

\subsection{Archimedean period relation and Whittaker periods} Put
\[
b_n=d\binom n2, \qquad c_n=d(n-1)
\]
and fix an orientation
$\bm o_n$ on $\GL_n(L_\infty)/\wt K_\infty$.
We shall normalize a generator of the one-dimensional relative Lie algebra cohomology
\begin{equation}\label{arcoh}
 \cH(\Pi_\infty)=
H^{2b_n}\left(\mathfrak{gl}_n(L_\C)^2,\wt K_\infty^2;
 (F_\mu^\vee\boxtimes F_{\nu}^\vee)
       \otimes I_\infty^{\rm whi}(\Pi)\right),
\end{equation}
 where $I_\infty^{\rm whi}(\Pi) = \widehat\otimes_{v\mid\infty} I^{\rm whi}_v(\Pi)$ is the
completed tensor product.

Let $\whitcoch_{\eta_\infty}=\bigotimes_{v\mid\infty}\whitcoch_{\eta_v}$
be the degree $c_n$ class with coefficients in
$F_\eta^\vee\otimes\bigotimes_{v\mid\infty}I_{\eta,0,v}$.
It is represented by the exterior product of the cochains
$\whitcoch_{\eta_v,0}$ in \eqref{heat:angularsign}, in the fixed order on $\Phi$.
For every generator $\beta\in\cH(\Pi_\infty)$ we have the archimedean modular
symbol 
\[
 \mathcal P_{\Pi_\infty,\chi_\infty}
(\beta\otimes\whitcoch_{\eta_\infty}\otimes1\otimes\bm o_n)\in \C^\times
\]
given by \cite[(7.9)]{JLLS}, where $1$ denotes the degree zero cohomology class in $F_\chi^\vee\otimes(\chi_\infty\circ\det)$. We sketch its definition. By taking the cup product, restricting and applying the invariant linear functional $\cP_\wtype\otimes \bigotimes_{v\mid\infty}Z_v^\circ$, we obtain a top form on $\GL_n(L_\infty)/\wt K_\infty$. Its coefficient relative to the volume form determined by $\bm o_n$ and
the measure in Section~\ref{periods:measures} gives the modular symbol.

Let $\pi_n$ be the irreducible tempered representation of $\GL_n(L_\infty)\times \GL_n(L_\infty)$ with the same infinitesimal character as that of the trivial
representation. As in \eqref{arcoh}, we have the bottom cohomology group $\cH(\pi_n)$. Put $\chi_\infty^\circ=\prod_{\phi\in\Phi}\phi$
and $\eta_\infty^\circ=(\chi_\infty^\circ)^n$, and normalize the generator $\whitcoch_{0,0}\in\cH(\pi_n)$ by
\[
 \mathcal P_{\pi_n,\chi_\infty^\circ}
(\whitcoch_{0,0}\otimes\whitcoch_{\eta^\circ_\infty}\otimes1
       \otimes\bm o_n)=1.
\]
Let
$\jmath_{\mu,\nu}: \pi_n \hookrightarrow (F_\mu^\vee\boxtimes  F_\nu^\vee)\otimes \Pi_\infty$ be the Jantzen-Zuckerman translation used in \cite{JLS}, which induces a linear isomorphism $\jmath_{\mu,\nu}: \cH(\pi_n)\xrightarrow{\sim} \cH(\Pi_\infty)$. Let
$\whitcoch_{\mu,\nu}= \jmath_{\mu,\nu}(\whitcoch_{0,0})\in \cH(\Pi_\infty)$ and 
\begin{equation}\label{eq:arch}
 Z_{\infty,\wtype}=
 \mathcal P_{\Pi_\infty,\chi_\infty}
  (\whitcoch_{\mu,\nu}\otimes\whitcoch_{\eta_\infty}\otimes1\otimes\bm o_n).
\end{equation}

We have the following archimedean period relation by \cite[Theorem 1.6]{JLS}.

\begin{theorem}\label{thm:archsign}
Let $\xi_{ij}^\iota=\mu_i^\iota+\nu_j^\iota+k_\iota$. We have
\[
 Z_{\infty,\wtype}=\prod_{\phi\in\Phi}\bigg(
 (-1)^{{\binom n2}(k_\phi-1)+(n+1)|\nu^{\phi}|}
 \prod_{i>j,\, i+j\le n}
 (-1)^{\xi_{ij}^{\bar\phi}+\xi_{n+1-i,n+1-j}^{\phi}-1}\cdot \prod_{i+j\le n}\mathrm i^{\,1-\xi_{ij}^\phi-\xi_{ij}^{\bar\phi}}\bigg).
\]
\end{theorem}

\begin{corollary}\label{loc:archratio}
The number $D_\wtype$ belongs to $\{1,-1\}$. Let $s_\nu=\sum_{\iota\in\Emb_L}\sum_i(n-i)\nu_i^\iota$. Then we have
\[
 D_\wtype Z_{\infty,\wtype}=
 (-1)^{s_\nu}\,
 \prod_{\phi\in\Phi,\, i+j\le n}
 \mathrm i^{\,1-\xi_{ij}^\phi-\xi_{ij}^{\bar\phi}} .
\]
\end{corollary}

\begin{proof} Recall the involution $g\mapsto \breve g$ on $\GL_n$ in \eqref{inv}. 
Then by Lemma \ref{loc:rep}, the representatives in \eqref{loc:twoorbits} are
\[
 (\breve \beta_n w_n \gamma_n^{-\rm t}, \breve\beta_n' \gamma_n^{-\rm t}, (w_n \gamma_n^{\rm -t})^{-1} v_n^{\rm t}),\qquad (\beta_n \gamma_n,\beta_n' w_n \gamma_n, v_n \gamma_n).
\]
For $\iota\in\Emb_L$ we view $\mu^\iota$ and $\nu^\iota$ as characters
of $\bar B_n(\C)$ via the diagonal projection, as in Section~\ref{periods:coeff}.
The $\GL_n(L_\C)$-invariance of $\cP_\wtype$ and the
$\bar B_n(L_\C)$-equivariance of $\ev_1$ give
\[
 D_\wtype=\prod_{\phi\in\Phi}
 \frac{\det(\gamma_n)^{k_{\bar\phi}}
             \det( w_n\gamma_n^{-\rm t})^{k_\phi-1}}
 {\mu^{\bar\phi}(\beta_n)\nu^{\bar\phi}(\beta_n')
  \mu^\phi(\breve\beta_n)\nu^{\phi}(\breve\beta_n')},
\]
where the shift by $-1$ comes from $\det V_\phi$ in \eqref{eq:coeff}.

By Lemma \ref{loc:rep} and Theorem \ref{thm:archsign}, a direct calculation proves the corollary. 
\end{proof}

Following \cite[\S6.2]{JLLS}, put
$I^{\rm whi}(\Pi)=\widehat\bigotimes'_v I^{\rm whi}_v(\Pi)$ and
$I_f^{\rm whi}(\Pi)=\bigotimes_{v\nmid\infty}'I_v^{\rm whi}(\Pi)$.
Let $I^{\rm aut}(\Pi)$ be the space of automorphic forms realized by
Eisenstein series for $\Sigma$ and cusp forms for $\Sigma'$.
The inverse of the Whittaker isomorphism
$I^{\rm aut}(\Pi)\xrightarrow{\sim}I^{\rm whi}(\Pi)$ induces
\[
\imath_{\rm can}: I^{\rm whi}_f(\Pi)\otimes \cH(\Pi_\infty) \xrightarrow{\ \sim \ }\cH(\Pi) = H^{2b_n}\left(\mathfrak{gl}_n(L_\C)^2,\wt K_\infty^2;
 (F_\mu^\vee\boxtimes F_{\nu}^\vee)
       \otimes I^{\rm aut}(\Pi)\right).
\]

For $\sigma\in\Aut(\C)$, the automorphic representation $ {}^\sigma\Pi$ as in \cite{Cl90, JLLS} has finite part ${}^\sigma(\Pi_f)$
and weights $ {}^\sigma\mu,{}^\sigma\nu$,
where $({}^\sigma\mu)^\iota=\mu^{\sigma^{-1}\circ\iota}$ and similarly for $\nu$. For $v\mid\ell$ finite with $\ell$ a prime, let
$t_{\sigma,\ell}\in\Z_\ell^\times$ be defined by $\sigma(\zeta)=\zeta^{t_{\sigma,\ell}}$
for all roots of unity $\zeta$ of
$\ell$-power order and put $\bm t_{\sigma,\ell}=\diag(t_{\sigma,\ell}^{1-n},\ldots,t_{\sigma,\ell}^{-1},1)$.
The $\sigma$-semilinear map
$I_v^{\rm whi}(\Pi)\to I_v^{\rm whi}({}^{\sigma}\Pi)$ is given by
\begin{equation}\label{whitact}
 {}^{\sigma}\mathcal W_v(g,g')
 =\sigma\bigl(\mathcal W_v(\bm t_{\sigma,\ell} g, \bm t_{\sigma,\ell} g')\bigr).
\end{equation}

For a sufficiently small neat compact open subgroup $K_f\subset\GL_n(\A_f)$
with neat image in $\PGL_n(\A_f)$, put
\[
 X(K_f)=\GL_n(L)\backslash \GL_n(\A)/(\wt K_\infty K_f).
\]
Write $X$ for the tower of $X(K_f)$, taking direct limits
on Betti cohomology.  Following \cite[\S7]{JLLS}, choose a family of Whittaker periods $\{\Omega({}^\sigma\Pi)\in\C^\times\}_{\sigma\in\Aut(\C)}$ such that the
$\GL_n(\A_f)\times\GL_n(\A_f)$-equivariant embeddings
\begin{equation}\label{eq:varpi}
\begin{split}
 \varpi_\Pi:I_f^{\rm whi}(\Pi)&\longrightarrow
 H^{b_n}(X,F_\mu^\vee)\otimes H_c^{b_n}(X,F_{\nu}^\vee),\\
 W &\longmapsto
 \Omega(\Pi)^{-1}\imath_\Pi\,\imath_{\rm can}
     (W\otimes\whitcoch_{\mu,\nu})
\end{split}
\end{equation}
satisfy $\sigma\varpi_\Pi(W)
=\varpi_{{}^{\sigma}\Pi}({}^{\sigma} W)$ for every $\sigma\in\Aut(\C)$, where $\imath_\Pi: \cH(\Pi)\hookrightarrow H^{b_n}(X,F_\mu^\vee)\otimes H_c^{b_n}(X,F_{\nu}^\vee)$ is the natural embedding. 

\subsection{Test functions away from $p$}
We extend the integral in \eqref{eq:aff} to $I_v^{\rm whi}(\Pi)\otimes \cS(L_v^{1\times n})$ by linearity. For finite $v\nmid p$ write $U_v(\mathfrak f)$ for the
$v$-component of $U(\mathfrak f)$.

\begin{lemma}\label{lem:tame}
There is a $\QQbar$-valued 
$T_v\in I_v^{\rm whi}(\Pi)\otimes\cS(L_v^{1\times n})$ such that
\[
 Z_v(s,T_v;\xi)=\LSval(s,\Pi_v\times\xi)
\]
for all smooth characters $\xi$ of $L_v^\times$ satisfying $\xi|_{U_v(\mathfrak f)}=1$. For almost all finite places $v$ we may take $T_v =W_v^\circ\otimes W_v'^\circ \otimes \bfone_{\cO_v^{1\times n}}$
for the normalized spherical vectors $W_v^\circ\otimes W_v'^\circ\in I_v^{\rm whi}(\Pi)$.
\end{lemma}

\begin{proof}
Fix a uniformizer $\varpi_v$ of $\cO_v$.
For $\xi_0\in\cX_v=\widehat{\cO_v^\times/U_v(\mathfrak f)}$ let
$\tilde\xi_0$ be its extension to $L_v^\times$ with $\tilde\xi_0(\varpi_v)=1$.
Since $I_v(\Sigma)$ is the standard module of $\Sigma_v$ by
\cite[Theorem~4.1]{JLS26}, it follows from \cite[Theorem~(2.7)(ii)]{JPSS}
that the integrals \eqref{eq:aff} for $\tilde\xi_0$ generate the fractional ideal
\[
 \LSval(s,\Pi_v\times\tilde\xi_0)\C[q_v^s,q_v^{-s}].
\]
Since the finite-dimensional subspaces of $I_v^{\rm whi}(\Pi)$ fixed by compact open subgroups of $\GL_n(L_v)\times \GL_n(L_v)$ are stable under the action of $\Aut(\C/\QQbar)$ given by \eqref{whitact}, $\QQbar$-valued Whittaker functions span $I_v^{\rm whi}(\Pi)$. It follows that 
$\LSval(s,\Pi_v\times\tilde\xi_0)\in \QQbar(q_v^{-s})$ and there is a $\QQbar$-valued  $T_{\xi_0}\in I_v^{\rm whi}(\Pi)\otimes \cS(L_v^{1\times n})$ such that $Z_v(s,T_{\xi_0};\xi)=\LSval(s,\Pi_v\times \xi)$ for every smooth character $\xi$ of $L_v^\times$ such that $\xi|_{\cO_v^\times}=\xi_0$.

Denote by $R^\Delta$ the diagonal action of $\GL_n(L_v)$ on $I_v^{\rm whi}(\Pi)\otimes\cS(L_v^{1\times n})$. For $h(u)=\diag(u,1,\ldots,1)$
with $u\in\cO_v^\times$ we put
\[
 T_v=\sum_{\xi_0\in\cX_v}\int_{\cO_v^\times}
       \xi_0(u)R^\Delta(h(u))T_{\xi_0}\,\od^\times u.
\]
Since $Z_v(s,R^\Delta(h(u))T;\xi)=\xi(u)^{-1}Z_v(s,T;\xi)$,
character orthogonality gives the first assertion.
The assertion for unramified data is well-known. 
\end{proof}

Write
$\A_f^p=\prod'_{v\nmid p\infty}L_v$ and
$\bigotimes'_{v\nmid p\infty}T_v=\sum_i W_i^p\otimes\Sfun_i^p$
with algebraic-valued $W_i^p\in\bigotimes'_{v\nmid p\infty}I_v^{\rm whi}(\Pi)$
and $\Sfun_i^p\in\cS((\A_f^p)^{1\times n})$. Let $c$ be a finite id\`ele equal
to $1$ at the places over $p$, the places dividing $\mathfrak f$
and any further fixed finite set of places containing the
ramified data. We require $c$ to be integral at the other places and
$|c|_f<1$.
For $y\in(\A_f^p)^{1\times n}$ set $T_c\varphi(y)=\varphi(cy)$ and
\begin{equation}\label{eq:smooth}
 \Sfun_{i,c}^p=(1-T_c)(1-|c|_f^n T_c)\Sfun_i^p .
\end{equation}
Then $\Sfun_{i,c}^p(0) = \widehat{\Sfun_{i,c}^p}(0)=0$, where $\widehat{\Sfun_{i,c}^p}(0)$ is the integral of $\Sfun_{i,c}^p$ over $(\A_f^p)^{1\times n}$. Put
\begin{equation}\label{eq:Jc}
 J_c=(1-A_c[c]^{-n})(1-|c|_f^n A_c[c]^{-n}),\qquad
 A_c=\iotaP(\omega_{\Pi,f}(c)^{-1}),
\end{equation}
where $[c]$ is the Dirac measure at the class of $c$ in $\cR$.

\section{The local integrals at the places above \texorpdfstring{$p$}{p}}\label{sec:local}

In this section, we translate the two Whittaker functions towards
opposite Borels at each $v\mid p$. We compute the resulting integral as a function of the
level $r$ and obtain the local factor \eqref{eq:localfactor}.

Fix a uniformizer $\varpi_v$ of $L_v$.
Put $d_v=[L_v:\Qp]$ and $K_v=\GL_n(\cO_v)$.
We use the measures of Section~\ref{periods:measures}.
In particular, $\cO_v$ has volume one and the self-dual
additive measure for $\psi_v$ is $c_v\,\od x_v$.

\subsection{Whittaker functions}

Put $\kappa_v=\bigotimes_{i=1}^n\kappa_{v,i}$ and similarly for $\kappa'_v$.
Write $I(\kappa_v)$ and $I(\kappa'_v)$ for the normalized inductions in \eqref{ind}. 
For $f\in I(\kappa_v)$ put 
$W_f(g)= \ell_{\kappa_v}(g\cdot f)$, where 
$\ell_{\kappa_v}\in \Hom_{N_n(L_v)}(I(\kappa_v),\psi_{N_n,v})$ is the Whittaker functional normalized by 
\begin{equation}\label{loc:jacquet}
 \ell_{\kappa_v}(f)=\int_{N_n(L_v)} f(u)\psi_{N_n,v}(u)^{-1}\,\od u
 \qquad\text{if } f|_{N_n(L_v)}\in \cS(N_n(L_v)).
\end{equation}
Similarly, define $W'_{f'}$ for $f'\in I(\kappa'_v)$ using $\psi_{N_n,v}^{-1}$.

\begin{lemma}\label{loc:generic}
The quotient $\Sigma_v$ of $I(\kappa_v)$ satisfying \eqref{eq:ord} is generic, and hence 
$\Pi_v\simeq I_v(\Pi)\simeq I_v^{\rm whi}(\Pi)$.
\end{lemma}

\begin{proof}
Taking contragredients in \eqref{ind} and conjugating by $w_n$ gives
\[
 \Sigma_v^\vee\hookrightarrow
 \Ind^{\GL_n(L_v)}_{B_n(L_v)}(\xi_1\otimes\cdots\otimes\xi_n),
\]
where $B_n=T_nN_n$ is the upper triangular Borel subgroup and
$\xi_i=\kappa_{v,n+1-i}^{-1}$.
By \eqref{eq:ord}, $\xi_j\ne\xi_i|\cdot|_v$ for $i<j$, so $\xi_i$ does not
precede $\xi_j$ in the sense of \cite[\S4.1]{Zelevinsky}.
Thus the unique irreducible subrepresentation $\Sigma_v^\vee$ of this
induced representation is generic by \cite[Theorem~6.1(a) and \S9.10]{Zelevinsky},
and so is $\Sigma_v$.
\end{proof}


\begin{lemma}\label{loc:polynomial}
Let the $\kappa_{v,i}$ vary by unramified twists with
$X_i=\kappa_{v,i}(\varpi_v)$. For fixed $\QQbar$-valued $f|_{K_v}$
and fixed $g\in\GL_n(L_v)$ we have
$
W_f(g)\in \QQbar[X_1^{\pm1},\ldots, X_n^{\pm1}].
$
The same holds for $W'_{f'}$.
\end{lemma}

\begin{proof}
The Laurent polynomiality follows from
\cite[Theorem~1 and (4.22)]{Delorme}.
For algebraic $X_i$, the uniqueness of the Whittaker functional
with normalization \eqref{loc:jacquet} implies that $W_f(g)$
is fixed by $\Aut(\C/\QQbar)$.
Hence the coefficients are algebraic by Zariski density.
The same argument applies to $W'_{f'}$.
\end{proof}

\subsection{The opposite Borels}

For $r\ge1$ put $K_v(p^r)=1+p^r\Mat_n(\cO_v)$. We choose $r_0\ge1$
so that $\kappa_{v,i},\kappa'_{v,i}$ are trivial on $1+p^{r_0}\cO_v$
for all $v\mid p$ and all $i$. Since $\kappa_v$ and $\kappa'_v$ are
trivial on $\bar B_n(L_v)\cap K_v(p^{r_0})$, there are unique
$f_v\in I(\kappa_v)$ and $f_v'\in I(\kappa'_v)$ supported on
$\bar B_n(L_v)K_v(p^{r_0})$ and equal to $1$ on $K_v(p^{r_0})$. We put
\begin{equation}\label{loc:vectors}
 W_v=W_{f_v},\qquad W'_v=W'_{f_v'},\qquad
 F_{r,v}=t^{r-r_0}\cdot f_v,\qquad F_{r,v}'=w_nt^{r-r_0}\cdot f_v',
\end{equation}
where $r\ge r_0$ and $t=\diag(p^{n-1},p^{n-2},\ldots,1)$.
By Lemma~\ref{loc:polynomial}, $W_v$ and $W'_v$ are $\QQbar$-valued.

Write 
\[
K_{r,v}=\{u\in K_v\mid u_{ii}\in 1+p^r\cO_v,\quad
 u_{ij}\in p^{r_0+(r-r_0)|i-j|}\cO_v\ \ (i\ne j)\}.
\]
Define a character $\lambda_v$ of $L_v^\times$ by
\begin{equation}\label{loc:lambda}
 \lambda_v(x)=
 |x|_v^{-\binom{n+1}{3}}
 \prod_{i=1}^n(\kappa_{v,i}\kappa'_{v,i})(x)^{n-i}.
\end{equation}

\begin{lemma}\label{loc:volume}
Both $F_{r,v}$ and $F_{r,v}'$ are right $K_{r,v}$-invariant, and
\[
 \supp(F_{r,v})\cap w_n\supp(F_{r,v}')=T_n(L_v)K_{r,v}.
\]
For $\bm d=\diag(d_1,\ldots,d_n)\in T_n(L_v)$ and $u\in K_{r,v}$, one has
\begin{equation}\label{loc:torus}
 F_{r,v}(\bm d u)F_{r,v}'(w_n\bm d u)=\lambda_v(p)^{r-r_0}\prod_{i=1}^n (\kappa_{v,i}\kappa'_{v,n+1-i})(d_i).
\end{equation}
\end{lemma}

\begin{proof}
Right invariance follows from $w_nK_{r,v}w_n=K_{r,v}$ and
$t^{r_0-r}K_{r,v}t^{r-r_0}\subset K_v(p^{r_0})$.
We have the Iwahori decomposition $K_{r,v} =K_{r,v}^- K_{r,v}^0 K_{r,v}^+ = K_{r,v}^+ K_{r,v}^0 K_{r,v}^-$, where $K_{r,v}^+$, $K_{r,v}^0$ and $K_{r,v}^-$ are the intersections of $K_{r,v}$ with $N_n(L_v)$, $T_n(L_v)$ and $\bar N_n(L_v)$ respectively. It follows that 
$\supp(F_{r,v})=\bar B_n(L_v) K_{r,v}^+$ and $w_n^{-1}\supp(F'_{r,v})=B_n(L_v) K_{r,v}^-$. This proves the assertion about the intersection. 
Equation~\eqref{loc:torus} follows from
$\delta_{\bar B_n}(\bm d)\delta_{\bar B_n}(w_n\bm d w_n)=1$,
where $\delta_{\bar B_n}$ is the modular character of $\bar B_n$.
\end{proof}

\subsection{Evaluation of the integral}

Suppose that $\chi_v|_{1+p^r\cO_v}=1$. Define the Schwartz--Bruhat function
\begin{equation}    \label{loc:schwartz}
 \Sfun_{r,v}(y)=\begin{cases} \bfone_{-v_n+p^r\cO_v^{1\times n}}(y), & v\not\in S, \\
p^{-d_v rn}\psi_v(y\, v_n^{\rm t})
       \bfone_{(p^{-r}\mathfrak D_v^{-1})^{1\times n}}(y),& v\in S,
       \end{cases}\qquad y\in L_v^{1\times n}. 
\end{equation}
It is right $K_{r,v}$-invariant since $K_{r,v}\subset K_v(p^r)$
and $\psi_v$ is trivial on $\mathfrak D_v^{-1}$.
Put
\begin{equation}\label{loc:zeta}
 \mathcal Z_{r,v}(s)=\int_{N_n(L_v)\backslash {\GL_n(L_v)}} W_{F_{r,v}}(g) W'_{F_{r,v}'}(g)
    \Sfun_{r,v}(e_n g)\chi_v(\det g)|\det g|_v^s\,\od g .
\end{equation}
For a smooth character $\omega$ of $L_v^\times$ and $\varphi\in\cS(L_v)$
we use Tate's functional equation
\[
 Z(1-s,\omega^{-1},\wh\varphi)=\gamma(s,\omega,\psi_v)Z(s,\omega,\varphi),
 \qquad
 \wh\varphi(x)=\int_{L_v}\varphi(y)\psi_v(xy) c_v\od y ,
\]
where $Z(s,\omega,\varphi)=\int_{{L_v}^\times}\varphi(x)\omega(x)|x|_v^s\,\od^\times x$.

\begin{proposition}\label{loc:formula}
As an identity of meromorphic functions of $s$ one has
\begin{equation}\label{loc:evaluation}
 \frac{\mathcal Z_{r,v}(s)}{\vol(K_{r,v})\lambda_v(p)^{r-r_0}}
 =\eta_v(-1)\prod_{j=1}^n\kappa'_{v,j}(-1)^{n-j}
 \,c_v^{-\#I(v)}
 \prod_{(i,j)\in I(v)}\gamma(s,\kappa_{v,i}\kappa_{v,j}'\chi_v,\psi_v)^{-1}.
\end{equation}
In particular,
\begin{equation}\label{loc:normalized}
 \frac{\mathcal Z_{r,v}(s)}{\LSval(s,\Pi_v\times\chi_v)}
 =\vol(K_{r,v})\lambda_v(p)^{r-r_0}\,\Eul_{v,S}(s,\chi_v).
\end{equation}
If $\kappa_{v,i}$, $\kappa'_{v,j}$ and $\chi_v$ are $\QQbar$-valued, then
the quotient in \eqref{loc:normalized} lies in $\QQbar[q_v^s,q_v^{-s}]$.
\end{proposition}

\begin{proof}
For a character $\omega$ of $L_v^\times$ we define
$\operatorname{ex}(\omega)$ by $|\omega|=|\cdot|_v^{\operatorname{ex}(\omega)}$
and put $\omega_{ij}=\kappa_{v,i}\kappa'_{v,j}\chi_v$.
By meromorphic continuation in $s$ and in the unramified twists of
$\kappa_{v,i}$ and $\kappa'_{v,j}$, it suffices to prove
\eqref{loc:evaluation} when the strip
\[
 \Re(s)+\operatorname{ex}(\omega_{ij})<1\quad (i+j\le n),\qquad
 \Re(s)+\operatorname{ex}(\omega_{ij})>0\quad (i+j>n)
\]
is nonempty. For $s$ in this strip we put
\[
 \Lambda(s)=\int_{\GL_n(L_v)}
   F_{r,v}(z_n g) F_{r,v}'(\hat z_n g)
   \Sfun_{r,v}(e_n g)\chi_v(\det g)|\det g|_v^s\,\od g.
\]
Then \cite[Proposition 1.4 and Theorem 1.6(a)]{LLSS}
gives absolute convergence of $\Lambda(s)$ and
\begin{equation}\label{loc:LLSS}
 \Lambda(s)=
 c_v^{\binom n2}\prod_{\substack{i>j,\, i+j\le n}}\omega_{ij}(-1)
 \prod_{i+j\le n}\gamma(s,\omega_{ij},\psi_v)
 \,\mathcal Z_{r,v}(s).
\end{equation}
Applying Lemma~\ref{loc:rep} and a change of variable $h=\gamma_n g$ gives
\begin{align*}
 \Lambda(s)&=C\int_{\GL_n(L_v)} F_{r,v}(h)F_{r,v}'(w_n h)\Sfun_{r,v}(v_n h)
                   \chi_v(\det h)|\det h|_v^s\,\od h,\\
 C&=\prod_{i=1}^n(\kappa_{v,i}\chi_v)(-1)^{\min(i-1,n-i)}
      \prod_{j=1}^n\kappa'_{v,j}(-1)^{\min(j,n-j)} .
\end{align*}
By a direct computation,
\begin{equation}\label{loc:sign}
 C\prod_{i>j, \, i+j\le n}\omega_{ij}(-1)
   =\prod_{j=1}^n\kappa'_{v,j}(-1)^{n-j}.
\end{equation}

By Lemma~\ref{loc:volume} the integral reduces to a sum over
$\bm d K_{r,v}$ for $\bm d\in T_n(L_v)/(T_n(L_v)\cap K_{r,v})$. Put
$u_r=\vol^\times(1+p^r\cO_v)=p^{-d_v r}/(1-q_v^{-1})$ and
\[
 \vartheta_0=\bfone_{-1+p^r\cO_v},\qquad
 \vartheta_1(x)=p^{-d_v r}\psi_v(x)\bfone_{p^{-r}\mathfrak D_v^{-1}}(x).
\]
Recall that $\epsilon_v= \bfone_S(v)$. For $\bm d=\diag(d_1,\ldots,d_n)$,
$\Sfun_{r,v}(v_n\bm d)=\prod_i\vartheta_{\epsilon_v}(d_i)$.
The function $\vartheta_{\epsilon_v}$ and the characters $\omega_{i,n+1-i}$
are $(1+p^r\cO_v)$-invariant. Thus by
$T_n(L_v)\cap K_{r,v}=(1+p^r\cO_v)^n$, $\vol(\bm d K_{r,v})=\vol(K_{r,v})$ and \eqref{loc:torus}, we find that
\begin{equation}\label{loc:tate}
 \Lambda(s)=C\vol(K_{r,v})\lambda_v(p)^{r-r_0}
 \prod_{i=1}^n\frac{Z(s,\omega_{i,n+1-i},\vartheta_{\epsilon_v})}{u_r}.
\end{equation}
For any of the characters $\omega=\omega_{i,n+1-i}$ we have
\[
 Z(s,\omega,\vartheta_0)=\omega(-1)u_r,\qquad
 \vartheta_1=c_v^{-1}\wh{\bfone}_{1+p^r\cO_v},\qquad
 \wh{\vartheta_1}=c_v^{-1}\vartheta_0 .
\]
Tate's functional equation therefore gives
\[
Z(s,\omega,\vartheta_1)=c_v^{-1}\gamma(s,\omega,\psi_v)^{-1}
                          \omega(-1)u_r.
\]
Now $\prod_i\omega_{i,n+1-i}=\eta_v$. Combining
\eqref{loc:LLSS}--\eqref{loc:tate} proves \eqref{loc:evaluation}.

The last assertion follows from Lemma~\ref{loc:polynomial} and the
argument in the proof of Lemma~\ref{lem:tame}.
\end{proof}

\section{CM abelian varieties and level structures}\label{sec:levels}

In this section, we fix algebraic and Betti coordinates on the CM abelian varieties
attached to our lattices and on their duals. We then realize the modified
Schwartz functions away from $p$ as functions of trace zero on torsion points.

\subsection{Algebraic and Betti coordinates}\label{levels:coordinates}

Let $\Psi$ be the CM type of $K$ inducing $\Phi$, and write $\Psi(x)=(\xi(x))_{\xi\in\Psi}$, $x\in K$. Choose a model $B$
of $\C^\Psi/\Psi(\cO_K)$ with its $\cO_K$-action over $\QQbar$
\cite[Remark~4.4]{KS}.
Uniformization gives $H_1(B(\C),\Z)=\cO_K$. The action
$[x]_{B^\vee}=[x]_B^\vee$ for $x\in\cO_K$ gives the CM type 
$\bar\Psi$ of $B^\vee$ \cite[Proposition~1.11]{KS}.

Write $\mathfrak D_K$ for the different of $K/\Q$.
Following \cite[(1.3.1) and \S4.2]{KS}, identify
\[
 \mathfrak D_K^{-1}\xrightarrow{\sim}
 \Hom_\Z(\cO_K,2\pi\mathrm i\Z)\xrightarrow{\sim}
 H_1(B^\vee(\C),\Z).
\]
The first map sends $u$ to $\lambda_u(x)=2\pi\mathrm i\Tr_{K/\Q}(xu)$.
Extend $\lambda_u$ by real linearity to $\C^\Psi$. The second map
sends it to the loop of holomorphic structures
\[
 \bar\partial+t(\od\lambda_u)^{0,1},
 \qquad 0\le t\le1,
\]
on the trivial smooth line over $B(\C)$ rigidified at zero.
Multiplication by $e^{-\lambda_u}$ identifies the initial line with the final one.

For $\xi\in\Psi$ choose algebraic invariant differentials
$\omega_{B,\xi},\omega^\vee_{B,\bar\xi}$ generating the $\xi$- and
$\bar\xi$-eigenlines on $B,B^\vee$, respectively.
Define the periods as in \cite[Definitions~4.3 and~4.5]{KS} by
\[
 \int_x\omega_{B,\xi}=\Omega_\xi\xi(x),\qquad
 \int_u\omega^\vee_{B,\bar\xi}
   =\Omega^\vee_{\bar\xi}\bar\xi(u),
 \qquad x\in\cO_K,\quad u\in\mathfrak D_K^{-1}.
\]

For a full $\cO_L$-lattice $\Lambda\subset L^{1\times n}$ form
the Serre construction \cite[(1.2.3) and Remark~1.10]{KS}
and the trace dual lattice
\begin{equation}\label{eq:serre}
 A=\Lambda\otimes_{\cO_K}B,\qquad
 \Lambda^*=\{u\in L^{n\times1}:\Tr_{L/\Q}(\Lambda u)\subset\Z\}.
\end{equation}
Since $\Lambda$ is finite projective over $\cO_K$, write
$\Lambda\simeq e\cO_K^m$ for $m\ge1$ and an idempotent
$e\in\Mat_m(\cO_K)$. Our dual action gives
\[
 A\simeq eB^m,\qquad A^\vee\simeq e^{\rm t}(B^\vee)^m.
\]
Thus
\[
 H_1(A^\vee(\C),\Z)\simeq e^{\rm t}(\mathfrak D_K^{-1})^m
 \simeq\Hom_{\cO_K}(\Lambda,\mathfrak D_K^{-1})
 \xleftarrow{\sim}\Lambda^*,
\]
where the last map is $u\mapsto(\ell\mapsto\Tr_{L/K}(\ell u))$
by transitivity of trace.

In the uniformization
\[
 A(\C)=\left(\bigoplus_{\phi\in\Phi}\C^{1\times n}\right)/\Phi(\Lambda),
 \qquad \Phi(\ell)=(\phi(\ell))_{\phi\in\Phi},
\]
let $\omega_{\phi,i}$ on $A$ and $\omega^\vee_{\bar\phi,i}$ on $A^\vee$
be the $i$-th coordinates of the differential forms induced by $\omega_{B,\phi|_K}$ and
$\omega^\vee_{B,\bar\phi|_K}$, respectively.
Under $L\otimes_{K,\xi}\QQbar\simeq\prod_{\phi|_K=\xi}\QQbar$
the trace pairing is the sum of coordinate pairings. Thus for
$\ell\in\Lambda$ and $u\in\Lambda^*$,
\begin{equation}\label{eq:periods}
 \int_\ell\omega_{\phi,i}=\Omega_{\phi|_K}\phi(\ell_i),
 \qquad
 \int_u\omega^\vee_{\bar\phi,i}
 =\Omega^\vee_{\bar\phi|_K}\bar\phi(u_i).
\end{equation}
The bases respect isogenies from lattice inclusions, and the
identities extend by $\Q$-linearity to rational homology.
Under the identification
\[
 \bigotimes_{\phi\in\Phi}\det V_\phi
 \xrightarrow{\ \sim\ }H^0(A,\Omega^D_{A/\QQbar})
\]
induced by $e_{\phi,i}\mapsto\omega_{\phi,i}$, the tensor
$\bigotimes_{\phi\in\Phi}\det\nolimits_\phi$ corresponds to
\[
 d_{\rm alg}:=\bigwedge_{\phi\in\Phi}
 (\omega_{\phi,1}\wedge\cdots\wedge\omega_{\phi,n}),
\]
with $\Phi$ ordered as in Section~\ref{intro:balanced}.

Take a finite extension $E/\Qp$ containing all $\iota_p(L)$ and the
image under $\iotaP$ of a field of definition for $B$, its $\cO_K$-action
and the chosen differentials on $B,B^\vee$. Enlarge $E$ so that $B$
has good reduction over its valuation ring $R=\cO_E$ \cite[Theorem~6(a)]{ST}.
The $\cO_K$-action extends over $R$ by the N\'eron mapping property
\cite[\S1.2, Proposition~8]{BLR}. The same idempotents give integral
models of $A,A^\vee$ functorially in $\Lambda$.

\subsection{Lattices and torsion points at finite level}\label{levels:lattices}

Fix the id\`ele $c$ as in \eqref{eq:smooth}. We choose a full lattice
$\wh\Lambda^p\subset(\A_f^p)^{1\times n}$ over $\prod_{v\nmid p\infty}\cO_v$
and an integer $M\ge1$ prime to $p$ so that the $\Sfun_{i,c}^p$ are constant
on cosets of $\wh\Lambda^p$ and supported on $M^{-1}\wh\Lambda^p$. Put
\begin{equation}\label{eq:pmark}
 \wh\Lambda=\wh\Lambda^p\times\prod_{v\mid p}\Lambda_v,\qquad
 \Lambda_v=
 \begin{cases}
 (\mathfrak D_v^{-1})^{1\times n},&v\in S,\\
 \cO_v^{1\times n},&v\mid p,\ v\notin S.
 \end{cases}
\end{equation}
For $g\in\GL_n(\A_f)$ put
\[
 \Lambda_g=L^{1\times n}\cap\wh\Lambda g^{-1},\qquad
 A_g=\Lambda_g\otimes_{\cO_K}B,\qquad C_g=A_g[M]\setminus\{0\}.
\]
By approximation $\wh\Lambda_g:=\Lambda_g\otimes_\Z\wh\Z=\wh\Lambda g^{-1}$.
Since $p\nmid M$, the Betti coordinates give
\[
 A_g[M](\QQbar)\simeq M^{-1}\Lambda_g/\Lambda_g
 \xrightarrow[\tau\mapsto\tau g^p]{\sim}
 M^{-1}\wh\Lambda^p/\wh\Lambda^p.
\]
For $\tau\in C_g(\QQbar)$ we may therefore put
\begin{equation}\label{eq:fres}
 f_{i,g}(\tau)=\Sfun_{i,c}^p(-\tau g^p).
\end{equation}
Since $\Sfun_{i,c}^p(0)=0$, we have
\[
 \vol(\wh\Lambda^p)\sum_{\tau\in C_g(\QQbar)}f_{i,g}(\tau)
 =\int_{(\A_f^p)^{1\times n}}\Sfun_{i,c}^p(y)\,\od y=0
\]
by \eqref{eq:smooth}.

We choose a compact open subgroup $K^p\subset\GL_n(\A_f^p)$ preserving
$\wh\Lambda^p$, acting trivially on $M^{-1}\wh\Lambda^p/\wh\Lambda^p$
and satisfying $\det K^p\subset U(\mathfrak f)^p$. We also require
that $K^p\times K^p$ fix all $W_i^p$ and that both central characters
be trivial on scalars in $K^p$. Enlarging $r_0$ in Section~\ref{sec:local}
if necessary, we may assume that every $\chi_{\wtype,v}$ with
$\wtype\in\cB_\Phi$ and $v\mid p$ is trivial on $1+p^{r_0}\cO_v$. Put
\[
 K_{r,p}=\prod_{v\mid p}K_{r,v},\qquad
 K_r=K^p K_{r,p},\qquad r\geq r_0.
\]

For a compact open subgroup $U_f\subset\GL_n(\A_f)$ write
$\Gamma_g(U_f)=\GL_n(L)\cap gU_fg^{-1}$. We take $K^p$ small enough
that for $U_f\subset K_{r_0}$ these groups and their counterparts in
$\PGL_n$ are neat, i.e., the eigenvalues of each element in the standard
and adjoint representations, respectively, generate a torsion-free group.

We identify the completed lattices and their trace duals by
\[
 \wh\Lambda_g\xrightarrow{\sim}\wh\Lambda,\quad
 x\mapsto xg,\qquad
 \wh\Lambda_g^*\xrightarrow{\sim}\wh\Lambda^*,\quad
 u\mapsto g^{-1}u.
\]
For $g'=\gamma gk$, $\gamma\in\GL_n(L)$, $k\in U_f\subset K_{r_0}$, the lattice
maps $x\mapsto x\gamma^{-1}$ and $u\mapsto\gamma u$ from $g$ to
$g'$ become $xg\mapsto xgk$ and $g^{-1}u\mapsto k^{-1}g^{-1}u$.
Thus $f_{i,g'}(\tau\gamma^{-1})=f_{i,g}(\tau)$ and
$\Gamma_g(U_f)$ preserves $\Lambda_g$ and $f_{i,g}$.

By strong approximation for $\mathrm{SL}_n$, the determinant map identifies
$\GL_n(L)\backslash\GL_n(\A_f)/K_{r_0}$ with the finite quotient
$L^\times\backslash\A_f^\times/\det K_{r_0}$. By weak approximation
choose representatives $\{g_l\}_l$ with $g_1=1$ and $g_{l,p}=1$.
Every class at level $K_r$ has a representative $g_l u$ with $u\in K_{r_0,p}$, and
\[
 \Lambda_{g_l u}=\Lambda_{g_l},\qquad
 f_{i,g_l u}=f_{i,g_l},\qquad
 \Gamma_{g_l u}(K_r)\subset\Gamma_{g_l}(K_{r_0}).
\]
We enlarge $E$ so that all $M$-torsion points of the $A_{g_l}$
are $E$-rational and all $\iotaP f_{i,g_l}$ take values in $E$.
We continue to write $R=\cO_E$ and suppress $\iotaP$ on these functions
in $p$-adic constructions.
Since $p\nmid M$, each $A_{g_l}[M]$ is finite \'etale
over $R$ with split generic fiber, hence constant.

\section{Equivariant Eisenstein--Kronecker classes}\label{sec:ek}

In this section, we construct a family of equivariant Eisenstein--Kronecker classes
over $A^\vee$ whose completion at zero recovers the class of Kings and
Sprang. Translation by torsion twists the residues by the Weil pairing
(Proposition~\ref{ek:shift}).

\subsection{A family over the dual abelian scheme}

Let $A$ be an abelian scheme of relative dimension $D$ over a
noetherian ring $R$, with dual $A^\vee$. Put
\[
 \omega_A=0^*\Omega^1_{A/R},\qquad
 \Delta_A=\bigwedge\nolimits^D\omega_A,\qquad
 \Omega^D_{A/R}=\cO_A\otimes_R\Delta_A.
\]
Translation gives the last identification. Let a discrete group $\Gamma$
act on $A$ by $R$-group automorphisms, on $A^\vee$ by
$\gamma\mapsto(\gamma^{-1})^\vee$ and on differentials by inverse pullback.

For a scheme $V$ with a left $\Gamma$-action and a
$\Gamma$-equivariant $\cO_V$-module $\mathscr F$ put
\[
 H^j_\Gamma(V,\mathscr F)
 =H^j\bigl(\operatorname{Tot}
 C^\bullet(\Gamma,H^0(V,\mathscr I^\bullet))\bigr),
\]
where $C^\bullet$ denotes group cochains and $\mathscr I^\bullet$
is a $\Gamma$-equivariant flasque resolution of $\mathscr F$.
This gives the spectral sequence \cite[Appendix A]{KS}
\begin{equation}\label{ek:sseq}
 H^i(\Gamma,H^j(V,\mathscr F))\Longrightarrow
 H^{i+j}_\Gamma(V,\mathscr F).
\end{equation}
Sections supported on a stable closed subset $Z$ give the analogue
for $H^j_{Z,\Gamma}$ and the localization sequence for $V\setminus Z$.
For equivariant $j:V'\to V$ the composite
$\mathscr F\to Rj_*j^{-1}\mathscr F\to Rj_*j^*\mathscr F$
induces pullback, compatible with composition and localization.
For affine $V$ and quasi-coherent $\mathscr F$, \eqref{ek:sseq} gives
\[
 H^j_\Gamma(V,\mathscr F)\simeq H^j(\Gamma,H^0(V,\mathscr F)).
\]
If $V'$ is also affine, pullback acts on group cochains through
the map on sections, in particular for infinitesimal neighborhoods.

Write $\cP_A(z,w)$ for the pullback of the Poincar\'e bundle
on $A\times_R A^\vee$ to points $z,w$ over any $R$-scheme.
It is rigidified along both axes, with $\cP_A(-,w)$ representing
$w$. Its biextension laws
\[
 \begin{aligned} \cP_A(z_1+z_2,w)&\simeq\cP_A(z_1,w)\otimes\cP_A(z_2,w),\\
 \cP_A(z,w_1+w_2)&\simeq\cP_A(z,w_1)\otimes\cP_A(z,w_2)
 \end{aligned}
\]
are associative and symmetric in each variable and commute with
each other. We use them implicitly. For a homomorphism $u:A'\to A$ we use
\begin{equation}\label{ek:fun}
 \cP_A(uz',w)\simeq \cP_{A'}(z',u^\vee w).
\end{equation}
It respects composition and rigidifications and gives
$\cP_A(\gamma z,(\gamma^{-1})^\vee w)\simeq\cP_A(z,w)$.

Let $M$ be a positive integer invertible in $R$ and $C\subset A[M]$
a $\Gamma$-stable open and closed subscheme. We put $U=A\setminus C$
and fix
\[
 f\in H^0(C,\cO_C)^\Gamma,\qquad \Tr_{C/R}(f)=0.
\]
We put
\[
 \cB_M=A^\vee\setminus(A^\vee[M]\setminus\{0\}),\qquad
 \cL_M=(1,[M])^*\cP_A\otimes\pr_1^*\Omega^D_{A/R}
 \quad\text{on } A\times\cB_M.
\]
For $\tau\in A[M]$ and $v\in\cB_M$, let $s^M_\tau(v)$ correspond
to $1$ under
\begin{equation}\label{ek:rigid}
 \cP_A(\tau,[M]v)\simeq\cP_A([M]\tau,v)
 =\cP_A(0,v)\simeq\cO.
\end{equation}
For the inclusion $\tau:C\hookrightarrow A[M]$, this gives
a nowhere vanishing section $s^M_\tau(v)$ of
$(\tau,[M])^*\cP_A$ on $C\times\cB_M$.

We apply the residue construction of Kings and Sprang
\cite[\S\S2.3 and 2.6]{KS} over $\cB_M$ before completing at $v=0$.
For elliptic curves
see also \cite[Corollary~5.2]{Spr20}.

\begin{lemma}\label{ek:family}
There is a unique class
\[
 \mathscr E_{A,M}(f)\in
 H^{D-1}_\Gamma(U\times\cB_M,\cL_M)
\]
whose image under the localization boundary map is the
simple residue $f(\tau)s^M_\tau(v)$ on $C\times\cB_M$.
\end{lemma}

\begin{proof}
Write $i:Z=C\times\cB_M\hookrightarrow V=A\times\cB_M$ for the inclusion,
$q:V\to\cB_M$ for the projection and $j:\Spec R\to\cB_M$
for the zero section. Then
\begin{equation}\label{ek:vanish}
 Rq_*\cL_M\simeq j_*\cO_{\Spec R}[-D].
\end{equation}
This follows from \cite[Lemme~1.2.5]{Laumon}
by tensoring with $\Delta_A$ and applying flat base change
along $[M]:\cB_M\to A^\vee$, whose inverse image of zero
is $j(\Spec R)$. In particular, restriction to $v=0$
induces an isomorphism
\[
 H^D(V,\cL_M)\xrightarrow{\sim}
 H^D(A,\Omega^D_{A/R})\xrightarrow[\Tr]{\sim}R,
\]
since the higher Tor groups in derived base change
contribute only in degrees less than $D$.

As $C/R$ is finite \'etale, $i$ is a regular immersion
of codimension $D$ with conormal sheaf
$i^*\pr_1^*\Omega^1_{A/R}$. The Koszul resolution
gives the simple residue map, as in \cite[\S2.6]{KS},
\[
 H^0(Z,i^*(1,[M])^*\cP_A)
 \simeq \operatorname{Ext}^D_{\cO_V}(i_*\cO_Z,\cL_M)
 \longrightarrow H^D_Z(V,\cL_M).
\]
Here $i^*\pr_1^*\Omega^D_{A/R}$ pairs with
$\det N_{Z/V}$. 
In a local trivialization of $(1,[M])^*\cP_A$ on $V$
and relative parameters $z_1,\ldots,z_D$ cutting out $Z$,
the residue map is given locally by
\[
 1\longmapsto
 \left[\frac{\od z_1}{z_1}\wedge\cdots\wedge
       \frac{\od z_D}{z_D}\right].
\]
The brackets denote the image in local cohomology of the top Koszul
cochain $e_1\wedge\cdots\wedge e_D\mapsto
\od z_1\wedge\cdots\wedge\od z_D$,
where $\deg e_i=-1$ and $\partial e_i=z_i$.

Since $V$ and $Z$ are flat over $\cB_M$, the Koszul resolution remains exact after any base change $T\to\cB_M$. The \v Cech representative
pulls back termwise, so the residue map commutes with base change.
By regularity, $H^k_Z(V,\cL_M)=0$ for $k<D$. Thus
\eqref{ek:vanish} and \eqref{ek:sseq} with and without supports
give the exact sequence
\[
 0\longrightarrow H^{D-1}_\Gamma(U\times\cB_M,\cL_M)
 \longrightarrow H^D_Z(V,\cL_M)^\Gamma
 \longrightarrow H^D(V,\cL_M)^\Gamma.
\]
At $v=0$ we have $s^M_\tau(0)=1$, and the Gysin map is dual to
restriction $H^0(A,\cO_A)\to H^0(C,\cO_C)$. Under the trace
isomorphism the prescribed residue therefore maps to $\Tr_{C/R}(f)=0$.
\end{proof}

Write $\wh{A^\vee}$ and $\wh{\cB_M}$ for completions at zero. Since $M\in R^\times$, the
\'etale map $[M]:\cB_M\to A^\vee$ induces an isomorphism on
completions. Its inverse gives
\[
 j_M:\wh{A^\vee}\xrightarrow{\sim}\wh{\cB_M}\longrightarrow\cB_M,\qquad
 W\longmapsto v=[M]^{-1}W.
\]
Under $(1,j_M)$ we have $\cP_A(z,[M]v)=\cP_A(z,W)$. Writing $\wh{\cP}_A$ for the
completion of $\cP_A$ along $A\times0$ viewed as a sheaf on $A$, put
\begin{equation}\label{ek:completion}
 \EK_{A,\Gamma}(f):=(1,j_M)^*\mathscr E_{A,M}(f)
 \in H^{D-1}_\Gamma
 (U,\wh{\cP}_A\otimes\Omega^D_{A/R}).
\end{equation}

For the $m$-th infinitesimal neighborhood $A^\vee_{(m)}$ of zero
let $\mathscr F_m$ be the direct image on $A$ of
$\cP_A\otimes\pr_1^*\Omega^D_{A/R}$ restricted to $A\times A^\vee_{(m)}$.
For $i_0(z)=(z,0)$, pullback along $(1,j_M)$ induces compatible maps
$i_0^{-1}\cL_M\to\mathscr F_m$ with
$\varprojlim_m\mathscr F_m=\wh{\cP}_A\otimes\Omega^D_{A/R}$.
At $v=j_M(W)$, \eqref{ek:rigid} gives the torsion splitting of
\cite[Corollary~2.9]{KS}. It sends $s^M_\tau(v)$ to $1$, so by
Lemma~\ref{ek:family} the simple residue of \eqref{ek:completion}
at $\tau\in C$ is $f(\tau)$ at every finite order.
Each $\mathscr F_m$ is locally free, the transition maps are
surjective and $H^i_{C,\Gamma}(A,\mathscr F_m)=0$ for $i<D$
by regularity of the immersion. Thus
\cite[Lemma~B.3 and Corollary~B.4]{KS} give
\[
 H^D_{C,\Gamma}(A,\wh{\cP}_A\otimes\Omega^D_{A/R})
 \simeq\varprojlim_m H^D_{C,\Gamma}(A,\mathscr F_m).
\]
The residue therefore determines the completed class uniquely,
since $H^{D-1}_\Gamma(A,\wh{\cP}_A\otimes\Omega^D_{A/R})=0$
by \cite[Corollary~2.17]{KS}. For $C=A[M]$ or $A[M]\setminus\{0\}$
this recovers \cite[Theorem~2.20 and Definition~2.21]{KS}.

Uniqueness gives compatibility with restriction to subgroups
and flat base change. Over a finite \'etale $R$-algebra $R'$
with a $\Gamma$-action by $R$-algebra automorphisms, we use
the diagonal action on scalar extensions.
The same proofs apply since \eqref{ek:vanish} persists over
$R'$ and \eqref{ek:sseq} allows this semilinear action.

\subsection{Translation in the dual variable}

We work over a field $E$ of characteristic zero or a finite \'etale
$E$-algebra. Let $\varphi:A'\to A$ be a $\Gamma$-equivariant
isogeny with kernel killed by $N$ prime to $M$. Then $[N]$
factors through $\varphi$, so $[N]\ker\varphi^\vee=0$.
Put $C'=\varphi^{-1}C\subset A'[MN]$.
As $\varphi:A'[M]\to A[M]$ is an isomorphism, every point of
$C'$ has a unique expression
\[
 \tau'+s',\qquad
 \tau'\in A'[M],\quad
 \varphi\tau'=\tau\in C,\quad
 s'\in\ker\varphi.
\]

For a $\Gamma$-equivariant section $y$ of $\ker\varphi^\vee$
let $a_y=[M]^{-1}y$ in this kernel. Then $a_y\in\cB_M$.
To complete at $a_y$, put
\[
 j_{M,y}:\wh{A^\vee}\to\cB_M,\qquad
 W\mapsto v=a_y+[M]^{-1}W, 
\]
so $[M]v=y+W$. For $z$ on $U$ write
\[
 \mathscr E_{A,M}(f)(z,y+W):=(1,j_{M,y})^*\mathscr E_{A,M}(f).
\]
The second argument is the Poincar\'e parameter $[M]v$, so the coefficients are
$\cP_A(z,y+W)\otimes\pr_1^*\Omega^D_{A/E}$.
At $y=0$ this recovers \eqref{ek:completion}.

Let $\alpha_y$ be the section mapping to $1$ under the
trivialization given by \eqref{ek:fun} and rigidification,
\[
 \varphi^*\cP_A(-,y)\xrightarrow{\sim}
 \cP_{A'}(-,\varphi^\vee y)=\cP_{A'}(-,0)\xrightarrow{\sim}\cO_{A'}.
\]
Our convention for the Weil pairing is
\begin{equation}\label{ek:weil}
 h_\varphi(s',y)=\alpha_y(s')^{-1}\alpha_y(0),
 \qquad s'\in\ker\varphi,
\end{equation}
as in \cite[(5.5.7)]{KS}. More generally,
\[
 \alpha_y(z'+s')^{-1}\alpha_y(z')=h_\varphi(s',y),
 \qquad z'\in A'.
\]
Indeed, $\varphi(z'+s')=\varphi z'$, so the ratio is an invertible
function on $A'$ and comes from the base. Put
\begin{equation}\label{ek:fy}
 f_y(\tau'+s')=f(\tau)h_\varphi(s',y).
\end{equation}
This function on $C'$ is $\Gamma$-invariant by functoriality.
Its trace vanishes since the sum over $\tau$ is zero for each $s'$.

\begin{proposition}\label{ek:shift}
With the Weil pairing convention above, we have 
(cf.~\cite[(5.5.5)]{KS})
\begin{equation}\label{ek:translated}
 \mathscr E_{A,M}(f)(\varphi z',y+W)
 =
 \mathscr E_{A',MN}(f_y)(z',\varphi^\vee W).
\end{equation}
The pullback by $\varphi$ includes the top differential.
Since $\varphi^\vee y=0$, \eqref{ek:fun} identifies the coefficient
lines. With $W'=\varphi^\vee W$ as formal variable, the equality
holds in $H^{D-1}_\Gamma(A'\setminus C',\wh{\cP}_{A'}\otimes\Omega^D_{A'/E})$.
\end{proposition}

\begin{proof}
By uniqueness in \eqref{ek:completion} it suffices to compare
residues to each order in $W$, using pulled back parameters since
$\varphi$ is \'etale. Put $t=[MN]^{-1}W$, so $j_{M,y}(W)=a_y+[N]t$.
The biextension law and functoriality of \eqref{ek:fun} give
\begin{equation}\label{ek:resprod}
 s^M_\tau(a_y+[N]t)
 =
 s^M_\tau(a_y)\otimes s^{MN}_\tau(t).
\end{equation}
At $\tau'+s'\in C'$, \eqref{ek:fun} sends $s^{MN}_\tau(t)$ to
$s^{MN}_{\tau'+s'}(\varphi^\vee t)$ since $[MN](\tau'+s')=0$.

To determine the image of $s^M_\tau(a_y)$, we use the commutative diagram
\[
 \begin{CD}
 \cP_A(\varphi\tau',[M]a_y)
    @>>> \cP_{A'}(\tau',[M]\varphi^\vee a_y)\\
 @VVV @VVV\\
 \cP_A(\varphi[M]\tau',a_y)
    @>>> \cP_{A'}([M]\tau',\varphi^\vee a_y).
 \end{CD}
\]
Since $[M]\tau'=\varphi^\vee a_y=0$, the rigidifications give
$s^M_\tau(a_y)=\alpha_y(\tau')$. At $\tau'+s'$ its coefficient
is $\alpha_y(\tau'+s')^{-1}\alpha_y(\tau')=h_\varphi(s',y)$.
Thus both residues are
$f_y(\tau'+s')s^{MN}_{\tau'+s'}([MN]^{-1}W')$.
\end{proof}

\subsection{The CM splitting and the connection on the Poincar\'e bundle}

Let $A=\Lambda\otimes_{\cO_K}B$ be as in \eqref{eq:serre}.
Let $E$ be a field of definition for $B$, its $\cO_K$-action
and the chosen differentials, containing the images of all
embeddings of $L$. Assume that $\Gamma$ acts on $A$ by
$\cO_L$-linear automorphisms. On $A^\vee$ we
use the action $\alpha\mapsto\alpha^\vee$ of $\cO_L$.
The Serre construction gives
\[
 \Lie A=\Lambda\otimes_{\cO_K}\Lie B,\qquad
 \Lie A^\vee=\Hom_{\cO_K}(\Lambda,\Lie B^\vee).
\]
Since $B$ and $B^\vee$ have CM types $\Psi$ and $\bar\Psi$,
respectively, we obtain
\begin{equation}\label{ek:cm}
 \omega_A=\bigoplus_{\phi\in\Phi}\omega_{A,\phi},\qquad
 \omega_{A^\vee}=\bigoplus_{\phi\in\Phi}
                         \omega_{A^\vee,\bar\phi},
\end{equation}
with each summand of dimension $n$ over $E$.

For $\gamma\in\Gamma\subset\GL_n(L)$ preserving $\Lambda$,
the actions $\ell\mapsto\ell\gamma^{-1}$ on $\Lambda$ and
$u\mapsto\gamma u$ on $\Lambda^*$ give, by inverse pullback
in the bases \eqref{eq:periods},
\[
 v\mapsto\phi(\gamma)v,\qquad w\mapsto w\bar\phi(\gamma)^{-1}
\]
for $v\in\omega_{A,\phi}\simeq E^{n\times1}$ and
$w\in\omega_{A^\vee,\bar\phi}\simeq E^{1\times n}$.
Thus $\gamma$ acts on $\Delta_A$ by $\prod_\phi\det\phi(\gamma)$.

Let $q:A^\natural\to A^\vee$ be the universal vector extension.
For an $E$-scheme $T$, lifting $w\in A^\vee(T)$ to $A^\natural(T)$
amounts to choosing an integrable connection on the rigidified
bundle $\cP_A(-,w)$ relative to $T$. Tensor product gives the group law.
The universal pair is $(\cP_A^\natural,\nabla^\natural)$, with
$\cP_A^\natural=(1,q)^*\cP_A$ and connection relative to $A^\natural$
\cite[\S\S2.1--2.2]{Laumon}, \cite[Notation~2.2]{KS}.

The tangent sequence of $q$ identifies with the Hodge sequence
\begin{equation}\label{ek:hodge}
 0\longrightarrow\omega_A\longrightarrow
 \Lie A^\natural=H^1_{\rm dR}(A/E)
 \xrightarrow{\ \od q\ }\Lie A^\vee=H^1(A,\cO_A)
 \longrightarrow0
\end{equation}
by \cite[Ch.~I, \S4]{MM}. Our convention is that
$\xi\in\omega_A$ corresponds over $E[\epsilon]/(\epsilon^2)$
to the trivial line bundle with connection $\od+\epsilon\xi$.
The action of $\cO_K$ on $A^\natural$ is by pullback of
line bundles with connection.

By \eqref{ek:cm}, the $K$-types of $\omega_A$ and
$\Lie A^\vee$ belong to $\Psi$ and $\bar\Psi$, respectively.
Hence $\od q$ restricts to an isomorphism
\[
 \bigoplus_{\xi\in\bar\Psi} H^1_{\rm dR}(A/E)_\xi
 \xrightarrow{\ \sim\ }\Lie A^\vee.
\]
Its inverse is the unique $K\otimes_\Q E$-linear section $s_0$
of $\od q$. Its dual $s_0^*:H^1_{\rm dR}(A/E)^\vee\to\omega_{A^\vee}$
is the CM projection. On formal groups put
\begin{equation}\label{ek:section}
 s_A=\exp_{A^\natural}\circ s_0\circ\log_{A^\vee}
 :\wh{A^\vee}\longrightarrow\wh{A^\natural},\qquad
 \nabla_s=(1,s_A)^*\nabla^\natural.
\end{equation}
Since $q s_A=\id$, the connection $\nabla_s$ on
$(1,s_A)^*\cP_A^\natural=\wh{\cP}_A$ differentiates only along $A$.

For an $\cO_K$-linear homomorphism $u:A'\to A$ between such
varieties, pullback $u^\natural:A^\natural\to A'^\natural$ satisfies
\[
 u^\natural\circ s_A=s_{A'}\circ u^\vee.
\]
Indeed, in formal logarithms the difference is a $K\otimes_\Q E$-linear
map $\Lie A^\vee\to\omega_{A'}$, hence zero by \eqref{ek:cm}.
Thus $s_A$ is $\cO_L$-linear and $\Gamma$-equivariant, and
\eqref{ek:fun} respects the connections.

Both biextension laws preserve $\nabla_s$. In the first variable this follows
from the theorem of the square for line bundles with connection
\cite[Lemme~2.1.1]{Laumon} over each infinitesimal neighborhood of zero in
$A^\vee$, and in the second from the tensor product law and additivity of $s_A$.

We identify a trivialization of a line bundle with the section
corresponding to $1$ under it.

\begin{lemma}\label{ek:horizontal}
On $\wh A\times\wh{A^\vee}$ there is a unique trivialization
$H_{0,A}(Z,W)$ of $\cP_A(Z,W)$ horizontal in $Z$ for $\nabla_s$
and equal to $1$ at $Z=0$. It respects both rigidifications
and both biextension laws. Under \eqref{ek:fun} one has
\begin{equation}\label{ek:balance}
 H_{0,A}(uZ',W)=H_{0,A'}(Z',u^\vee W)
\end{equation}
for every $u: A'\to A$ as above. 
\end{lemma}

\begin{proof}
Choose formal coordinates $Z=(Z_1,\ldots,Z_D)$ and
$W=(W_1,\ldots,W_D)$ at the origins of $A$ and $A^\vee$,
respectively. The sections of $\cP_A$ on
$\wh A\times\wh{A^\vee}$ form a free $E[[Z,W]]$-module of
rank one. Choose a generator $H$ whose restriction to $Z=0$
corresponds to $1$ under the rigidification. Write
\[
 \nabla_s H=H\otimes\xi,\qquad
 \xi\in\bigoplus_{i=1}^D E[[Z,W]]\,\od Z_i.
\]
Integrability gives $\od_Z\xi=0$. By the formal Poincar\'e
lemma over $E[[W]]$ there is a unique
$F\in(Z_1,\ldots,Z_D)E[[Z,W]]$ with $\od_Z F=\xi$.
Then $H_{0,A}=\exp(-F)H$ is horizontal and equals $1$ at $Z=0$.
Uniqueness follows since the ratio of two horizontal generators
lies in $E[[W]]^\times$.

At $W=0$ the rigidification is horizontal. The biextension laws
and \eqref{ek:balance} follow by uniqueness since the isomorphisms
respect the connections and rigidifications.
\end{proof}

For a torsion section $x$ killed by $m>0$, put
\begin{equation}\label{ek:torsor}
 E_x(W)=s^m_x([m]^{-1}W)\quad\text{in }\cP_A(x,W).
\end{equation}
Compatibility of \eqref{ek:fun} with composition shows that
replacing $m$ by any multiple leaves $E_x$ unchanged.
Since $q$ commutes with $[m]$, the torsion splitting of
\cite[Corollary~2.9]{KS} over $\wh{A^\natural}$ is the isomorphism
\[
 \varrho_x:q^*\cP_A(x,-)\xrightarrow{\ \sim \ }
 \cO_{\wh{A^\natural}},\qquad q^*E_x\longmapsto1.
\]
By compatibility with addition in $A$,
the trivialization
\begin{equation}\label{ek:oneframe}
 E_x(W)H_{0,A}(Z,W)\quad\text{of }\cP_A(x+Z,W)
\end{equation}
is horizontal in $Z$ for $\nabla_s$.

\subsection{Moments and derivatives}

Fix $\wtype\in\cB_\Phi$ with $a,b$ as in Section~\ref{intro:balanced}
for $\eta=\eta_\wtype$. For a finite free module $\cV$ over a
commutative ring put
\[
 \TSym^m\cV=(\cV^{\otimes m})^{\mathfrak S_m}
 \simeq\bigl(\Sym^m(\cV^\vee)\bigr)^\vee,\qquad
 \operatorname{can}_m:\TSym^m\cV\longrightarrow\Sym^m\cV,
 \quad v^{[m]}:=v^{\otimes m}\longmapsto v^m .
\]
Tensor duality gives the isomorphism and the quotient map gives
$\operatorname{can}_m$. When $m!$ is invertible its inverse is averaging.

For $\bm a=(a_\phi)_\phi$ and $\bm b=(b_{\bar\phi})_\phi$,
project consecutive blocks in the order of $\Phi$ onto their CM
summands in \eqref{ek:cm}, giving
\begin{equation}\label{ek:blocks}
 \pr_\wtype:\TSym^a\omega_A\otimes\TSym^b\omega_{A^\vee}\otimes\Delta_A
 \longrightarrow V_\wtype:=
 \TSym^{\bm a}\omega_A\otimes
 \TSym^{\bm b}\omega_{A^\vee}\otimes\Delta_A,
\end{equation}
where $\TSym^{\bm a}\omega_A=\bigotimes_\phi
\TSym^{a_\phi}\omega_{A,\phi}$ and similarly for $A^\vee$.
Over a common coefficient field, $\operatorname{can}_m$ on
each block in the bases \eqref{eq:periods} gives an equivariant isomorphism
$\operatorname{can}_\wtype:V_\wtype\xrightarrow{\sim}F_\eta^\vee$.
For $v=\sum_\phi v_\phi\in\omega_A$ with $v_\phi\in\omega_{A,\phi}$,
this projection gives
\[
 v^{[a]}\longmapsto\bigotimes_\phi v_\phi^{[a_\phi]}
 \longmapsto\bigotimes_\phi v_\phi^{a_\phi}
\]
with coefficient $1$.

For a smooth commutative group scheme $G_0$ over a ring $R$, let
$m_b:\wh{G_0}^{\,b}\to\wh{G_0}$ be the addition map and
$\od_0:\wh{\cO}_{G_0,0}\to\omega_{G_0}$ the differential at the
identity. For $F\in\wh{\cO}_{G_0,0}$ the moment map
\cite[(2.1.3)]{KS} is given by
\[
 \mom_{G_0}^b(F):=(\od_0)^{\otimes b}m_b^*F
 \in\TSym^b\omega_{G_0}.
\]
It extracts the part of $F(Z_1+\cdots+Z_b)$ linear in each
variable, with $\mom_{G_0}^0(F)=F(0)$. Since the addition law
has zero constant term, only terms of degree at most $b$ in $F$
contribute. The construction commutes with base change.
For a homomorphism $u:\wh{G_1}\to\wh{G_2}$ of formal groups over $R$,
compatibility with addition and differentiation at the identity gives
\[
 \mom_{G_1}^b\circ u^*=\TSym^b(u^*)\circ\mom_{G_2}^b,
 \qquad u^*:\omega_{G_2}\longrightarrow\omega_{G_1}.
\]

For $R=E$ of characteristic zero, substituting
$Z_i=\exp_{G_0}(t_i u_i)$ for $u_i\in\Lie G_0$ gives
\begin{equation}\label{ek:moment}
 \langle\mom_{G_0}^b(F),u_1\otimes\cdots\otimes u_b\rangle
 =[t_1\cdots t_b]F\bigl(\exp_{G_0}(\textstyle\sum_i t_i u_i)\bigr)
 =(D_{u_1}\cdots D_{u_b}F)(0),
\end{equation}
where $D_u$ denotes invariant differentiation. This is the full
derivative, without division by $b!$. In particular
$\mom^b_{G_0}(e)=(\od\log e)^{[b]}$ for a formal character
$e:\wh{G_0}\to\wh{\Gm}$, where $\od\log e=e^*(\od z/z)$.
Since $\od s_A=s_0$, functoriality gives
\begin{equation}\label{ek:momnat}
 \mom_{A^\vee}^b\,s_A^*=\TSym^b(s_0^*)\,\mom_{A^\natural}^b .
\end{equation}

Let $x$ be a $\Gamma$-equivariant torsion section of $U$ and put
$\EK^\natural=(1,q)^*\EK_{A,\Gamma}(f)$.
For a local section $s$ of $\cP_A^\natural$ we set
\[
 \big\langle(\nabla^\natural)^a s,u_1\otimes\cdots\otimes u_a\big\rangle
 =\nabla^\natural_{u_1}\cdots\nabla^\natural_{u_a}s,
 \qquad u_i\in\Lie A.
\]
Flatness and commutativity of the invariant vector fields imply symmetry
in the $u_i$. Thus $(\nabla^\natural)^a s$ takes values in
$\cP_A^\natural\otimes\TSym^a\omega_A$. We leave $\Delta_A$ unchanged.
Following \cite[Definitions~2.23--2.24 and Remark~2.25]{KS},
we evaluate at $x$ and take the moment in the splitting $\varrho_x$, obtaining
\begin{equation}\label{ek:original}
 \EK^{\bm b,\bm a}_{A,\Gamma}(f,x)
 =
 \pr_\wtype\bigl(1\otimes\TSym^b(s_0^*)\otimes1\bigr)
 \mom_{A^\natural}^b\,\varrho_x\,x^*(\nabla^\natural)^a\EK^\natural
 \ \in H^{D-1}(\Gamma,V_\wtype).
\end{equation}

Restrict \eqref{ek:completion} by $(Z,W)\mapsto(x+Z,W)$ on
the product $A_{(a)}\times A^\vee_{(b)}$ of infinitesimal
neighborhoods of zero. Its coefficient in \eqref{ek:oneframe} is
\[
 F_x(Z,W)=\frac{\mathscr E_{A,M}(f)(x+Z,W)}
                    {E_x(W)H_{0,A}(Z,W)}
 \in H^{D-1}\bigl(\Gamma,\cO(A_{(a)})\otimes_E
       \cO(A^\vee_{(b)})\otimes_E\Delta_A\bigr).
\]

\begin{proposition}\label{ek:jet}
We have
\begin{equation}\label{ek:jetformula}
 \EK^{\bm b,\bm a}_{A,\Gamma}(f,x)=
 \pr_\wtype(\mom_A^a\otimes\mom_{A^\vee}^b\otimes1)(F_x).
\end{equation}
\end{proposition}

\begin{proof}
By \eqref{ek:momnat} we may pull back along $s_A$ before
taking the moment in \eqref{ek:original}. Since $q s_A=\id$, this
recovers \eqref{ek:completion} with connection $\nabla_s$ and
trivialization $E_x$ at $x$. In the horizontal trivialization
\eqref{ek:oneframe}, covariant differentiation acts on the scalar
coefficient by invariant differentiation. Thus \eqref{ek:moment} gives
\[
 s_A^*\bigl(\varrho_x\,x^*(\nabla^\natural)^a\EK^\natural\bigr)
 =(\mom_A^a\otimes1\otimes1)(F_x)
 \quad\text{to order }b\text{ in }W.
\]
Taking the $b$-th moment in $W$ and applying \eqref{ek:blocks}
gives \eqref{ek:jetformula}.

The two moments factor through $A_{(a)}$ and $A^\vee_{(b)}$,
respectively. All maps are $\Gamma$-equivariant, so by
\eqref{ek:sseq} on the affine product the calculation holds on
group cochains, also over finite \'etale $E$-algebras with $\Gamma$-action.
\end{proof}

\section{Evaluation on finite flat group schemes}\label{sec:jets}

In this section, we evaluate the class of Section~\ref{sec:ek} on finite flat subgroups
of $A\times A^\vee$ and recover the Schwartz functions at $p$ by finite
Fourier inversion. For ordinary $\Phi$ we express these evaluations as
moments of bounded measures.

We retain $R,E$ of Section~\ref{sec:levels}. For $g_l$ with $g_{l,p}=1$
we write $A,\Lambda,\Gamma$ for $A_{g_l},\Lambda_{g_l},\Gamma_{g_l}(K_{r_0})$,
allowing restriction to subgroups of $\Gamma$. With $M,C,f$ as in
Lemma~\ref{ek:family}, $p\nmid M$ and $0\notin C$, we bound denominators
on coefficient modules as $r\ge1$ and $\wtype\in\cB_\Phi$ vary independently.

\subsection{Decomposition of the $p$-divisible groups}

For $v\mid p$ put $\Phi_v=\Phi\cap\Emb_{L,v}$ and
$\bar\Phi_v=\bar\Phi\cap\Emb_{L,v}$. The action of $\cO_L$ on $A[p^r]$ extends by reduction to
$\cO_{L,p}=\cO_L\otimes_\Z\Zp$. For the idempotent
$e_S=(\epsilon_v)_{v\mid p}\in\cO_{L,p}$ and its adjoint
$e_S^\vee$ put
\[
 \begin{aligned}
 X&=e_S A[p^\infty],& X^c&=(1-e_S)A[p^\infty],\\
 Y&=(1-e_S^\vee)A^\vee[p^\infty],& Y^c&=e_S^\vee A^\vee[p^\infty].
 \end{aligned}
\]
Write $N=p^r$, $C_r=X[N]\times Y[N]$ and
$B_r=H^0(C_r,\cO_{C_r})$. The projections $x,y$ of $C_r$ give
$\Gamma$-equivariant points over $B_r$ with its inverse
pullback action. We call a $p$-divisible group connected if
its geometric special fiber is connected at every level.
Writing hats for the formal groups of the connected parts, we have
\[
 \wh A=\wh X\times\wh{X^c},\qquad
 \wh{A^\vee}=\wh Y\times\wh{Y^c}.
\]

\begin{lemma}\label{jet:connected}
The groups $X$ and $Y$ are connected. Their product has height $h_S$
and dimension $g_S$, where
\begin{equation}\label{jet:hg}
 h_S=n\sum_{v\mid p}d_v=2D,\qquad
 g_S=n\left(\sum_{v\in S}|\Phi_v|+
           \sum_{v\mid p,\, v\notin S}|\bar\Phi_v|\right).
\end{equation}
\end{lemma}
\begin{proof}
For $w\mid p$ in $K$, the rational Tate module of $B[w^\infty]$
is a $K_w$-line by the Betti description of $B[p^r]$.
Any nonzero \'etale quotient in the connected--\'etale sequence
has full height by $\cO_{K,w}$-linearity, forcing dimension zero.
The same holds for $B^\vee$. For $v\mid w$ a basis of $\Lambda_v$
over $\cO_{K,w}$ identifies $A[v^\infty]$ with a sum of
$n[L_v:K_w]$ copies of $B[w^\infty]$, and likewise for the dual.
Thus $A[v^\infty]$ and $A^\vee[v^\infty]$ have height $nd_v$
and respective dimensions $n|\Phi_v|$ and $n|\bar\Phi_v|$.
The choice of $S$ selects precisely one of these groups at each $v$,
of positive dimension and hence connected by the preceding argument.
\end{proof}

On the faithfully flat cover $q=[N]\times 1:X[N^2]\times Y[N]\to C_r$,
the first projection $\tilde x$ satisfies $[N]\tilde x=x\circ q$.
Writing $y$ also for its pullback, set
\begin{equation}\label{jet:tau}
 \beta_{\tilde x}:q^*\cP_A(x,y)=\cP_A([N]\tilde x,y)
 \simeq\cP_A(\tilde x,[N]y)\simeq\cO.
\end{equation}
For $\varphi=[N]$ the definition in \eqref{ek:weil} makes sense
over $R$ by \eqref{ek:fun} and gives
$\alpha_y(\tilde x)=\beta_{\tilde x}^{-1}(1)$. For $u\in X[N]$ the
first biextension law gives
$\beta_{\tilde x+u}\beta_{\tilde x}^{-1}
=\alpha_y(\tilde x+u)^{-1}\alpha_y(\tilde x)
=\alpha_y(u)^{-1}\alpha_y(0)=h_{[N]}(u,y)$. We have
\[
 h_{[N]}(u,y)=h_{[N]}(e_S u,y)=h_{[N]}(u,e_S^\vee y)=1.
\]
Adjunction here follows from \eqref{ek:fun} by lifting $e_S$
modulo $N$ to $\cO_L$. On the fiber product of the cover with itself
over $C_r$ the two lifts differ by such a $u$, so the two pullbacks of
$\beta_{\tilde x}^{-1}(1)$ agree. By faithfully flat descent we define
$\mathfrak t(x,y)$ as the unique trivializing section of $\cP_A(x,y)$
on $C_r$ satisfying
\begin{equation} \label{frakt}
 q^*\mathfrak t(x,y)=\beta_{\tilde x}^{-1}(1).
\end{equation}
The trivializations are compatible under $C_r\subset C_{r+1}$.
If $[pN]\tilde x_1=x$ with $x\in X[N]$, then $[p]\tilde x_1\in X[N^2]$
lifts $x$ under $[N]$. The map for $[pN]$ factors through that
for $[N]$ at $([p]\tilde x_1,y)$ followed by that for $[p]$
at $(\tilde x_1,0)$, which preserves the rigidification.
Functoriality gives biadditivity and $\Gamma$-equivariance.
These sections define $\mathfrak t$ on $\wh X\times\wh Y$,
since in formal parameters $Z_t,W_t$ the linear term of $[p]$
is $p$ times the identity, so a power of $p$ kills the universal
points modulo $(p^s,(Z_t,W_t)^l)$ for each $s,l$. Over $E$ we have
\begin{equation}\label{jet:origin}
 \mathfrak t(Z_t,W_t)=H_{0,A}(Z_t,W_t).
\end{equation}
By \eqref{jet:tau} and Lemma~\ref{ek:horizontal}, the ratio of the two
sections is a bicharacter for which $\alpha$ and $\alpha^\vee$ are adjoint
for every $\alpha\in\cO_L$. In formal logarithmic coordinates this
adjointness extends by continuity at each finite order to $\cO_{L,p}$.
Since $e_S$ acts as the identity on $\wh X$ and $e_S^\vee$ vanishes
on $\wh Y$, the ratio is identically $1$.

\subsection{The integral class and its translates}

Write $\mathscr L_A$ for the sections of $\cP_A\otimes\Delta_A$
over the completion of $A\times A^\vee$ at the closed point
of the zero section. This is a free $R[[Z,W]]$-module of rank
one, with the given $\Gamma$-action on $\Delta_A$.
Since $0\notin C$ and $p\nmid M$, pullback of $\mathscr E_{A,M}(f)$
to $\Spec R[[Z,W]]$ by $(Z,W)\mapsto(Z,[M]^{-1}W)$ gives, by \eqref{ek:sseq},
\begin{equation}\label{jet:mother}
 \mathscr K_A(f)\in H^{D-1}(\Gamma,\mathscr L_A).
\end{equation}
By \eqref{ek:completion} this is the restriction of the original
class to the formal neighborhood of zero in $A$. After inverting $p$, we extend this construction to $E$-valued $f$ by linearity.

By Lemma~\ref{jet:connected} the coordinates of $x,y$ are nilpotent
modulo the maximal ideal of $R$. Completeness of $B_r$ thus allows
integral translation to $\cP_A(x+Z,y+W)\otimes\Delta_A$ over
$B_r[[Z,W]]$. Modulo $(Z,W)^{l+1}$ for $l\ge0$, the translated
class is the pullback at
\begin{equation}\label{jet:argument}
 (x+Z,a_y+[M]^{-1}W),\qquad a_y=[M]^{-1}y\in Y[N].
\end{equation}
Indeed $[M]$ is invertible on $Y[N]$ and $\wh{A^\vee}$, so the second
component is $[M]^{-1}(y+W)$. On affines \eqref{ek:sseq} computes
pullback by substitution on sections. We invert $p$ only after
translation and truncation, since $x,y$ need not vanish generically.

Over $B_r[1/p]$ use the trivialization $E_x(W)$ of
\eqref{ek:torsor} and its analogue $E_y(Z)$ in the other variable.
They are given by the rigidifications on the right in
\[
 \cP_A(x,W)\simeq\cP_A([N]x,[N]^{-1}W),\qquad
 \cP_A(Z,y)\simeq\cP_A([N]^{-1}Z,[N]y).
\]
Define the trivialization at $(x,y)$ by
\begin{equation}\label{jet:frame}
 H_{x,y}(Z,W)=
 \mathfrak t(x,y) E_x(W) E_y(Z) H_{0,A}(Z,W)
 \quad\text{in }\cP_A(x+Z,y+W).
\end{equation}
In tensor products over $E$, invariant differentials and their determinants
are taken on the generic fiber.
With $\pr_\wtype$ and $V_\wtype$ as in \eqref{ek:blocks}, the
moments in $Z$ and $W$ over $B_r[1/p]$ give the $\Gamma$-equivariant map
\begin{equation}\label{jet:eval}
 \begin{aligned}
 J_{\wtype,r}:\mathscr L_A&\to B_r[1/p]\otimes_E V_\wtype,\\
 F&\mapsto
 \pr_\wtype(\mom_A^a\otimes\mom_{A^\vee}^b\otimes1)
 \left(\frac{F(x+Z,y+W)}{H_{x,y}(Z,W)}\right).
 \end{aligned}
\end{equation}

Form the isogenies
\[
 A\xrightarrow{\pi} A'=A/X[N]\xrightarrow{\varphi} A,\qquad
 \varphi\pi=[N].
\]
Then $\ker\varphi=\pi X^c[N]$ since $\pi^{-1}(\ker\varphi)=A[N]$.
By faithful flatness of $\pi^\vee$ and finite flat duality,
\[
 \ker\varphi^\vee=\pi^\vee(A'^\vee[N])=X[N]^\perp=Y[N]
\]
for the perfect pairing on $N$-torsion. The isogenies $\pi$ and $\varphi$ are $\cO_L$-linear
and $\Gamma$-equivariant. Since $\pi X[N]=0$, $x'=\pi\tilde x$
descends to $B_r$ with $[N]x'=\pi x=0$ and $\varphi x'=x$.
It avoids $\varphi^{-1}C$ since $(N,M)=1$.
In rational Betti coordinates with $\varphi=1$ we have $\pi=N$.
Writing $\Lambda_v=\Lambda\otimes_{\cO_L}\cO_v$ at each finite place,
we obtain the lattice of $A'$
\begin{equation}\label{jet:lattice}
 \Lambda'_v=
 \begin{cases}
 N\Lambda_v,&v\mid p,\ v\notin S,\\
 \Lambda_v,&\text{otherwise}.
 \end{cases}
\end{equation}
Indeed, quotienting adjoins $N^{-1}\Lambda_v$ for $v\in S$,
then passing to the coordinates of $\varphi$ multiplies the lattice by $N$.

\begin{proposition}\label{jet:comparison}
Put $\mathcal J_{\wtype,r}^{\rm alg}=J_{\wtype,r,*}\mathscr K_A(f)$.
Over the finite \'etale $E$-algebra $B_r[1/p]$ with its
$\Gamma$-action, we have for $f_y$ as in \eqref{ek:fy}
\begin{equation}\label{jet:432}
 (\TSym^{\bm a}\varphi^*\otimes 1\otimes
                 \det\varphi^*)\mathcal J_{\wtype,r}^{\rm alg}=
 (1\otimes\TSym^{\bm b}(\varphi^\vee)^*\otimes1)
 \EK_{A',\Gamma}^{\bm b,\bm a}(f_y,x')
\end{equation}
in degree $D-1$ group cohomology with coefficients in
\[
 B_r[1/p]\otimes_E
 \TSym^{\bm a}\omega_{A'}\otimes_E
 \TSym^{\bm b}\omega_{A^\vee}\otimes_E\Delta_{A'}.
\]
\end{proposition}

\begin{proof}
Over $B_r[1/p]$ put $Z=\varphi Z'$, $W'=\varphi^\vee W$.
We claim that under \eqref{ek:fun}
\begin{equation}\label{jet:pullframe}
 H_{x,y}(\varphi Z',W)\mapsto
 E_{x'}(W')H_{0,A'}(Z',W').
\end{equation}
On $\cP_A(x,y)$, composing with the map for $\pi$ gives
\eqref{jet:tau} since $\varphi\pi=[N]$. The map for $\pi$
respects the rigidification at $\varphi^\vee y=0$, so
$\mathfrak t(x,y)$ maps to $1$. Since $[N]x'=0$ and
$\varphi^\vee[N]^{-1}W=[N]^{-1}W'$, $E_x(W)$ maps to $E_{x'}(W')$.
Likewise $E_y(\varphi Z')$ maps to $1$ by
$[N]^{-1}\varphi Z'=\varphi[N]^{-1}Z'$ and $\varphi^\vee y=0$.
By Lemma~\ref{ek:horizontal}, $H_{0,A}(\varphi Z',W)$ maps to
$H_{0,A'}(Z',W')$. The interchange law now gives \eqref{jet:pullframe}.

We apply \eqref{ek:translated} at $z'=x'+Z'$ to order $a+b$.
By \eqref{jet:argument} the left side is the translate of
\eqref{jet:mother} with $\det\varphi^*$ on top differentials.
In the trivializations of \eqref{jet:pullframe}, we take moments
in $Z'$ and $W$ as in \eqref{jet:eval} and \eqref{ek:jetformula}.
Functoriality for $Z=\varphi Z'$ and $W'=\varphi^\vee W$ gives
$\TSym^{\bm a}\varphi^*$ on the left of \eqref{jet:432} and
$\TSym^{\bm b}(\varphi^\vee)^*$ on the right, since both pullbacks
preserve the CM summands and commute with \eqref{ek:blocks}.
All maps are equivariant over $B_r[1/p]$,
including the action on geometric points.
\end{proof}

\subsection{A uniform bound on denominators}

Fix a $\Gamma$-stable lattice $V_{\wtype,R}$ in $V_\wtype$.
For instance, form the invariant tensors of \eqref{ek:blocks}
over $R$ in the bases \eqref{eq:periods}, with determinant line
$R d_{\rm alg}$. Stability follows from \eqref{eq:pmark}. Put
\begin{equation}\label{jet:m}
 d_\wtype=
 \sum_{v\mid p,\, v\notin S}\ \sum_{\phi\in\Phi_v}a_\phi+
 \sum_{v\in S}\ \sum_{\bar\phi\in\bar\Phi_v}b_{\bar\phi} .
\end{equation}

\begin{proposition}\label{jet:normal}
There is an integer $C_\wtype\geq 0$, independent of $r$, such that
\begin{equation}\label{jet:integral}
 p^{C_\wtype}N^{d_\wtype}J_{\wtype,r}\in
 \Hom_{R[\Gamma]}(\mathscr L_A,B_r\otimes_R V_{\wtype,R}).
\end{equation}
\end{proposition}
\begin{proof}
Write $Z_t,Z_n$ for variables of $\wh X,\wh{X^c}$ and $W_t,W_n$
for variables of $\wh Y,\wh{Y^c}$. Consider the endomorphism of
$\wh A\times\wh{A^\vee}$ given by
\[
 s_r:(Z_t,Z_n,W_t,W_n)\mapsto
 (Z_t+[N]Z_n,W_t+[N]W_n).
\]
In \eqref{jet:frame}, $\mathfrak t(x,y)$ is integral by \eqref{frakt}.
To see that $s_r^*E_x$ and $s_r^*E_y$ are integral to all orders,
we first multiply $\mathfrak t(x,W_t)$ by the section mapping to $1$ under
$\cP_A(x,[N]W_n)\simeq\cP_A([N]x,W_n)\simeq\cO$.
This gives $s_r^*E_x$ after inverting $p$ at each finite order.
Indeed, biadditivity gives the integral identity
\[
 \mathfrak t(x,[N]Q)\mapsto\mathfrak t([N]x,Q)=1
\]
over $B_r[[Q]]$, with $Q$ a formal variable on $\wh Y$.
After inverting $p$ at fixed order, substitution of $Q=[N]^{-1}W_t$
gives $\mathfrak t(x,W_t)=E_x(W_t)$. The section on
$\cP_A(x,[N]W_n)$ is $E_x([N]W_n)$ by definition.
Similarly $s_r^*E_y$ is $\mathfrak t(Z_t,y)$ times the section
mapping to $1$ under
$\cP_A([N]Z_n,y)\simeq\cP_A(Z_n,[N]y)\simeq\cO$.

For $F\in\mathscr L_A$ let $h$ be the $\Delta_A$-valued quotient
in \eqref{jet:eval}. Here $s_r^*$ acts by substitution in $Z,W$
and leaves $\Delta_A$ unchanged. Write $H_{0,A}=uH$, where $H$ generates
$\cP_A$ over $R[[Z,W]]$ and $u\in E[[Z,W]]^\times$.
Through degree $a+b$, a fixed power of $p$ clears the denominators
of $u^{-1}$ and hence of $s_r^*u^{-1}$ for every $r$, since $s_r$
has integral coordinates with zero constant terms. The same bound
holds for $s_r^*h$ by integrality of translation and of the first
three trivializations.

On invariant differentials $s_r^*$ acts by $1$ on the summands
for $\wh X,\wh Y$ and by $N$ on those for $\wh{X^c},\wh{Y^c}$.
Over $E$ the latter two have CM components indexed by $\Phi_v$
for $v\mid p$, $v\notin S$, and $\bar\Phi_v$ for $v\in S$,
respectively. By functoriality of the moment maps and \eqref{jet:m},
\[
 \pr_\wtype(\mom_A^a\otimes\mom_{A^\vee}^b\otimes1)(s_r^*h)
 =N^{d_\wtype}J_{\wtype,r}(F).
\]
The moments are defined over $R$ and use only terms of total
degree at most $a+b$. Relative to the integral lattices of invariant
differentials and $V_{\wtype,R}$, the $E$-linear projection
\eqref{ek:blocks} has a denominator independent of $r$.
This proves \eqref{jet:integral}, including equivariance since
the target is $R$-torsion free.
\end{proof}

\subsection{Finite Fourier coefficients}

By \eqref{eq:pmark}, $\Lambda_v$ for $v\in S$ and $\Lambda_v^*$
for $v\mid p$ outside $S$ have entries in $\mathfrak D_v^{-1}$.
The product of their trace duals is
\begin{equation}\label{jet:T}
 T=\prod_{v\in S}\cO_v^{n\times1}\times
   \prod_{v\mid p,\, v\notin S}\cO_v^{1\times n}.
\end{equation}
For $t\in T$ let $e_{t,r}$ be the character of $C_r$ defined in
Betti coordinates by
\begin{equation}\label{jet:exponential}
 e_{t,r}(x,y)=\zeta_N^{
   \sum_{v\in S}\Tr_v(\ell_v t_v)+
   \sum_{v\mid p,\, v\notin S}\Tr_v(t_v w_v)},
 \qquad x_v=\ell_v/N,\quad y_v=w_v/N .
\end{equation}
Here $\Tr_v=\Tr_{L_v/\Qp}$, $\zeta_N=\iotaP(\exp(2\pi\mathrm i/N))$,
and the exponents are taken modulo $N\Zp$. We use
$\ell_v\in(\mathfrak D_v^{-1}/N\mathfrak D_v^{-1})^{1\times n}$ for $v\in S$
and $w_v\in(\mathfrak D_v^{-1}/N\mathfrak D_v^{-1})^{n\times1}$
for $v\mid p$ outside $S$.
By trace duality $T/NT\simeq C_r^D(\Cp)$ compatibly with restriction,
where $C_r^D=\underline{\Hom}(C_r,\Gm)$ is the Cartier dual.
Inverse pullback gives $\gamma e_{t,r}=e_{\gamma t,r}$ for $\gamma\in\Gamma$,
with $(\gamma t)_v=\gamma_v t_v$ for $v\in S$ and
$t_v\gamma_v^{-1}$ otherwise. Since $C_r^D$ is finite over $R$,
the valuative criterion extends each character over $\cO_{\Cp}$.
Thus $e_{t,r}^{\pm1}\in B_r\otimes_R\cO_{\Cp}$.

In the convention of \cite[Definition~3.12 and Corollary~3.13]{KSII},
the Fourier transform of $\bfone_{z+NT}$ for $z\in T$ is $N^{-h_S}e_{z,r}^{-1}$.
For $F\in\mathscr L_A$ we therefore put
\begin{equation}\label{jet:proj}
 \pr_{z,r,\wtype}(F)=N^{-h_S}\Tr_{B_r/R}
          \bigl(e_{z,r}^{-1}J_{\wtype,r}(F)\bigr)
          \in V_\wtype\otimes_E\Cp,
\end{equation}
where after extension to $\Cp$ the trace is the sum over $C_r(\Cp)$.
Since $\gamma e_{z,r}=e_{\gamma z,r}$, we have
\[
 \pr_{\gamma z,r,\wtype}(\gamma F)=\gamma\pr_{z,r,\wtype}(F),
 \qquad \gamma\in\Gamma.
\]
For $\Gamma_{z,r}=\{\gamma\in\Gamma:\gamma z\equiv z\bmod NT\}$,
we define the $z$-th Fourier coefficient of
$\mathcal J_{\wtype,r}^{\rm alg}$ of Proposition~\ref{jet:comparison} by
\[
 \mathcal J_{\wtype,r}^{\rm alg}[z]
 :=(\pr_{z,r,\wtype})_*
   \operatorname{res}^{\Gamma}_{\Gamma_{z,r}}\mathscr K_A(f)
 \in H^{D-1}(\Gamma_{z,r},V_\wtype\otimes_E\Cp).
\]

For $r'\ge r$, $J_{\wtype,r'}|_{C_r}=J_{\wtype,r}$ by \eqref{frakt} and
\eqref{ek:torsor}. Thus character orthogonality in \eqref{jet:proj} gives
\begin{equation}\label{jet:refinement}
 \pr_{z,r,\wtype}=
 \sum_{ T/p^{r'}T\ni z'\equiv z\bmod p^rT}
       \pr_{z',r',\wtype}.
\end{equation}

\begin{proposition}\label{jet:bound}
Put $\delta_\wtype=h_S-g_S+d_\wtype$. For every $r,z$ we have
\begin{equation}\label{jet:growth}
 p^{C_\wtype+r\delta_\wtype}\pr_{z,r,\wtype}(\mathscr L_A)
       \subset V_{\wtype,R}\otimes_R\cO_{\Cp}.
\end{equation}
\end{proposition}
\begin{proof}
The finite free $R$-algebra $B_r$ has rank $N^{h_S}$ and is local
since its special fiber is connected with a rational point.
As a finite flat closed subgroup of the smooth group $A\times A^\vee$, $C_r$ is
a local complete intersection over $R$ by \cite[Exp.~III, 4.15]{SGA3}.

Write $\omega_{C_r}$ for the pullback of $\Omega^1_{C_r/R}$ to
the identity. The conormal sequence of $A[N]$ at the identity is
\[
 \omega_A\xrightarrow{\ [N]^*\ }\omega_A
       \longrightarrow\omega_{A[N]}\longrightarrow0,
\]
since $A[N]$ is the flat pullback of zero by $[N]$. The first map
is multiplication by $N$. Applying $e_S$ here and $1-e_S^\vee$
in the analogous sequence for $A^\vee$ gives
\[
 \omega_{C_r}\simeq
 \bigl(e_S\omega_A\oplus(1-e_S^\vee)\omega_{A^\vee}\bigr)
        \otimes_R R/NR\simeq (R/NR)^{g_S}
\]
by Lemma~\ref{jet:connected}. Translation of differentials
\cite[Lemma~39.6.3]{Stacks} now gives
\[
 \Omega^1_{B_r/R}\simeq B_r\otimes_R\omega_{C_r}
 \simeq (B_r/NB_r)^{g_S},\qquad
 \operatorname{Fitt}_0(\Omega^1_{B_r/R})=N^{g_S}B_r.
\]
By \cite[Lemmas~49.10.4 and~49.12.3]{Stacks}, the dualizing module
$\Hom_R(B_r,R)$ is invertible over $B_r$ and the different is
$N^{g_S}B_r$. Hence by \cite[Definition~49.9.1]{Stacks},
\[
 B_r\Tr_{B_r/R}=N^{g_S}\Hom_R(B_r,R).
\]
Evaluating at $1$ and using the augmentation $B_r\to R$ gives
\[
 \Tr_{B_r/R}(B_r)=N^{g_S}R.
\]
This trace identity persists over $\cO_{\Cp}$ by base change.
Since $e_{z,r}^{-1}$ is integral, the normalized trace in \eqref{jet:proj}
introduces at most the denominator $N^{h_S-g_S}$. Together with
\eqref{jet:integral} this proves \eqref{jet:growth}.
\end{proof}

\subsection{The finite Schwartz function}\label{jet:schwartzfunction}

In the complex model of Section~\ref{sec:levels} identify
$C(\C)\subset A[M](\C)$ with $C(\Cp)$ via $\iotaP$.
Betti coordinates and strong approximation give
\[
 A(\C)_{\rm tors}\simeq L^{1\times n}/\Lambda
 \simeq \A_f^{1\times n}/\wh\Lambda_{g_l}.
\]
For a function $f:C(\C)\to\C$ and a torsion point
$x\in A(\C)\setminus C(\C)$ put
\[
 \Sfun_{f,x}(\xi)=\sum_{\tau\in C(\C)}
 f(\tau)\bfone_{x-\tau+\wh\Lambda_{g_l}}(\xi),
 \qquad \xi\in\A_f^{1\times n}.
\]
We use the same convention for $A'$ with lattice $\Lambda'$.

We identify $C_r(\C)$ using Betti coordinates and $e_S\bmod N$,
and use $\exp(2\pi\mathrm i/N)$ in place of $\zeta_N$ in \eqref{jet:exponential}.
For $f=f_{i,g_l}$ we use the complex values in \eqref{eq:fres}.
For $v\mid p$, our convention \eqref{eq:psi} gives
\[
 \psi_v(\theta/N)=\exp(-2\pi\mathrm i\,\Tr_v(\theta)/N),
 \qquad \theta\in\mathfrak D_v^{-1},
\]
with the trace in the exponent taken modulo $N\Zp$.

\begin{lemma}\label{jet:schwartz}
For $z\in T$ and $\xi=(\xi^p,(\xi_v)_{v\mid p})\in\A_f^{1\times n}$
the normalized Fourier coefficient
\begin{equation}\label{jet:cosets}
 \Sfun_{f,z,r}(\xi)=N^{-h_S}\sum_{(x,y)\in C_r(\C)}
 e_{z,r}(x,y)^{-1}\Sfun_{f_y,x'}(\xi)
\end{equation}
factors as $\Sfun_f^p(\xi^p)\prod_{v\mid p}\Sfun_{z,r,v}(\xi_v)$,
where
\begin{equation}\label{jet:phis}
 \begin{aligned}
 \Sfun_f^p(\xi^p)&=\sum_{\tau\in C(\C)}
 f(\tau)\bfone_{-\tau+\wh\Lambda_{g_l}^p}(\xi^p),\\
 \Sfun_{z,r,v}(\xi_v)&=
 \begin{cases}
 p^{-d_vrn}\psi_v(\xi_v z_v)
 \bfone_{(p^{-r}\mathfrak D_v^{-1})^{1\times n}}(\xi_v),
 &v\in S,\\
 \bfone_{-z_v+p^r\cO_v^{1\times n}}(\xi_v),
 &v\mid p,\ v\notin S.
 \end{cases}
 \end{aligned}
\end{equation}
\end{lemma}

\begin{proof}
Write $y=\lambda/N$ with $\lambda\in\Hom(\Lambda,2\pi\mathrm i\Z)$
extended by real linearity. Since $\varphi^\vee y=0$,
$\lambda(\Lambda')\subset 2\pi\mathrm i N\Z$. In the dual Betti
coordinates of Section~\ref{sec:levels}, $y$ corresponds to
$\od+\od\lambda/N$ on the trivial smooth line. Its horizontal section
$\exp(-\lambda(\cdot)/N)$ is $\Lambda'$-periodic and equals $1$
at zero, hence represents $\alpha_y$ on $A'$. For
$s'\in\ker\varphi(\C)=\Lambda/\Lambda'$,
\eqref{ek:weil} and trace duality give
\begin{equation}\label{jet:sign}
 h_\varphi(s',y)=\exp(\lambda(s')/N)
 =\exp\left(\frac{2\pi\mathrm i}{N}
 \sum_{v\mid p,\, v\notin S}\Tr_v(s'_v w_v)\right).
\end{equation}

By \eqref{ek:fy},
\[
 \Sfun_{f_y,x'}(\xi)=
 \sum_{\tau\in C(\C)}\sum_{s'\in\Lambda/\Lambda'}
 f(\tau)h_\varphi(s',y)
 \bfone_{x'-\tau'-s'+\wh\Lambda'}(\xi).
\]
Away from $p$ the coset is $-\tau+\wh\Lambda_{g_l}^p$.
At $p$ we have $\tau'_v=0\bmod\Lambda'_v$ since $p\nmid M$.
By \eqref{jet:lattice} and \eqref{jet:exponential} the sums
over $s'$ and $(x,y)$ factor over $v\mid p$, with
$N^{-h_S}=\prod_{v\mid p}p^{-d_vrn}$.

For $v\in S$ we have $\Lambda'_v=\Lambda_v$ and
$x'_v=x_v\bmod\Lambda_v$. Thus $\xi_v$ must lie in
$N^{-1}\Lambda_v$, and the unique class
$\ell_v=N\xi_v\bmod N\Lambda_v$ contributes
$p^{-d_vrn}\psi_v(\xi_v z_v)$.

For $v\mid p$ outside $S$, we have $x'_v=0\bmod N\Lambda_v$
since $x'=\pi\tilde x$ with $\tilde x\in X[N^2]$.
Thus $\xi_v\in\Lambda_v$ and $s'_v=-\xi_v\bmod N\Lambda_v$
are necessary. By \eqref{jet:sign} the remaining sum is
\[
 p^{-d_vrn}\sum_{w_v\in\Lambda_v^*/N\Lambda_v^*}
 \exp\left(-\frac{2\pi\mathrm i}{N}\Tr_v((\xi_v+z_v)w_v)\right)
 =\bfone_{N\Lambda_v}(\xi_v+z_v)
\]
by character orthogonality. This proves \eqref{jet:phis}.
\end{proof}

For $z=\bigl((v_n^{\rm t})_{v\in S},(v_n)_{v\mid p,\,v\notin S}\bigr)\in T$,
\eqref{jet:phis} gives $\Sfun_{z,r,v}=\Sfun_{r,v}$ as in \eqref{loc:schwartz}.
For $f=f_{i,g_l}$ in \eqref{eq:fres}, we have
$\Sfun_f^p(\xi^p)=\Sfun_{i,c}^p(\xi^p g_l^p)$.
For $t\in T$ and a representative $g_l u$ with $u\in K_{r_0,p}$ as in
Section~\ref{sec:levels}, put
\[
 (u\cdot t)_v=
 \begin{cases}
 u_vt_v,&v\in S,\\
 t_vu_v^{-1},&v\mid p,\ v\notin S.
 \end{cases}
\]
Replacing $g_l$ by $g_lu$ changes the Betti coordinates of the torsion
points by $\ell_v\mapsto\ell_vu_v$ and $w_v\mapsto u_v^{-1}w_v$.
A superscript $(u)$ indicates that we use the coordinates of $g_lu$.
In the fixed algebraic bases of \eqref{eq:periods},
\eqref{jet:exponential} and \eqref{jet:proj} give, for $t,z\in T$,
\begin{equation}\label{jet:mark}
 e_{t,r}^{(u)}=e_{u\cdot t,r},\qquad
 \pr^{(u)}_{z,r,\wtype}=\pr_{u\cdot z,r,\wtype}.
\end{equation}
Equivalently, $\Sfun_{u\cdot z,r,v}(\xi_v)=
\Sfun_{z,r,v}(\xi_v u_v)$ for $v\mid p$.

\subsection{Hodge--Tate periods and ordinary measures}\label{jet:ordinary}

For any $\Phi$ write $\mathscr L_{A,\cO_{\Cp}}$ for the $(p,Z,W)$-adic
completion of $\mathscr L_A\otimes_R\cO_{\Cp}$. If $\Phi$ is ordinary at $p$, then $g_S=h_S$,
$d_\wtype=0$, $\wh A=\wh X$ and $\wh{A^\vee}=\wh Y$.
As the dual of $X\times Y$ has dimension zero, $C_r^D$ is
\'etale. Thus \eqref{jet:exponential} gives
\[
 \cO_{\Cp}[T/NT]\xrightarrow{\ \sim\ } B_r\otimes_R \cO_{\Cp},
 \qquad [t]\longmapsto e_{t,r}.
\]
Passing to the limit gives
\begin{equation}\label{jet:fourier}
 \cO_{\Cp}[[T]]\xrightarrow{\ \sim\ }
 \cO(\wh A\times\wh{A^\vee})_{\cO_{\Cp}},\qquad [t]\longmapsto e_t .
\end{equation}
The left side consists of $\cO_{\Cp}$-valued measures on $T$,
the right of power series after completed scalar extension.
Indeed, for the augmentation ideal $I$ and the ideal $I_r$ of
$C_r$, $I$ is nilpotent modulo $(p^s,I_r)$ and, for fixed $s,l$,
$I_r\subset(p^s,I^l)$ for large $r$ by iterating $[p]^*I\subset pI+I^2$.
Thus the completions agree.

The sections in \eqref{frakt} now give an integral trivializing section
$\mathfrak t$ on $\wh A\times\wh{A^\vee}$ extending $H_{0,A}$ by
\eqref{jet:origin}. Its translate over $B_r$ satisfies
\begin{equation}\label{jet:ordframe}
 \mathfrak t(x+Z,y+W)=H_{x,y}(Z,W)
\end{equation}
over $B_r[1/p]$ at every finite order, by biadditivity and the
two identifications in the proof of Proposition~\ref{jet:normal}.

We now define the periods for arbitrary $\Phi$. Let $U$ be a
$p$-divisible group over the integers of a finite extension of $\Qp$
and $U^D$ its Cartier dual. After base change to $\cO_{\Cp}$ write
\[
 T_pU=\varprojlim_r U[p^r](\Cp),
 \qquad V_pU=T_pU\otimes_{\Zp}\Qp
\]
for its Tate module and rational Tate module.
In $T_p(U^D)=\Hom_{\Zp}(T_pU,\Zp(1))$ use
$(\zeta_{p^r})_r$ of \eqref{jet:exponential} as basis of $\Zp(1)$.
Thus $l\in\Hom_{\Zp}(T_pU,\Zp)$ gives the compatible characters
$u\bmod p^r\mapsto\zeta_{p^r}^{\,l(u)}$ on $U[p^r](\Cp)=T_pU/p^rT_pU$.
They extend over $\cO_{\Cp}$ by properness of $U^D[p^r]$. On the
connected part they induce a formal character $e_l:\wh U\to\wh{\Gm}$
by the same argument with the ideals $I_r$ as in \eqref{jet:fourier}.
The Hodge--Tate map in this basis is
\[
 D_U:\Hom_{\Qp}(V_pU,\Qp)\longrightarrow
 \omega_{\wh U}\otimes_{\cO_{\Cp}}\Cp,\qquad
 D_U(l)=p^{-s}\od\log e_{p^sl},
\]
where $s\ge0$ makes $p^sl$ integral.
Logarithmic differentiation gives linearity and independence of $s$.
After scalar extension to $\Cp$, $D_U$ is dual to Tate's injection
$\od\alpha$ \cite[\S4, Proposition~11]{Tate67}.
For a quasi-homomorphism $q:U\to U'$, $l'\in\Hom_{\Qp}(V_pU',\Qp)$
and $\sigma\in G_{\Qp}$ we have
\[
 q^*D_{U'}(l')=D_U(l'\circ V_pq),\qquad
 \sigma D_U(l)=D_{U^\sigma}(\epsilon_p(\sigma)\,l\circ\sigma_T^{-1}),
\]
where $\sigma_T:V_pU\to V_p(U^\sigma)$ is induced by $\sigma$ and
$\sigma(\zeta_{p^r})=\zeta_{p^r}^{\epsilon_p(\sigma)}$. Both identities follow on
characters after clearing denominators.

For each place $w\mid p$ of $K$ the Betti coordinates of Section~\ref{levels:coordinates}
identify $T_p(B[w^\infty])$ and $T_p(B^\vee[w^\infty])$ with
$\cO_{K,w}$ and $\mathfrak D_{K_w/\Qp}^{-1}$, respectively.
For $\xi\in\Emb_K$ inducing $w$ write $\xi_p:K_w\hookrightarrow\Cp$
for the extension of $\iotaP\circ\xi$. For $\xi\in\Psi$ let $w$ and $\bar w$
be the places induced by $\xi$ and $\bar\xi$, respectively.
We define the periods in $\Cp^\times$ by
\[
 \begin{aligned}
 D_{B[w^\infty]}(\Tr_{K_w/\Qp})_\xi
    &=\Omega_{p,\xi}^{-1}\omega_{B,\xi},\\
 D_{B^\vee[\bar w^\infty]}(\Tr_{K_{\bar w}/\Qp})_{\bar\xi}
    &=(\Omega^\vee_{p,\bar\xi})^{-1}\omega^\vee_{B,\bar\xi}.
 \end{aligned}
\]
At each $w\mid p$, $\Tr_{K_w/\Qp}$ generates the $K_w$-line
$\Hom_{\Qp}(K_w,\Qp)$, where $(\alpha l)(x)=l(\alpha x)$ for $\alpha\in K_w$.
Since $D_U$ intertwines this action with $[\alpha]^*$, surjectivity after scalar extension gives a
nonzero component on each indicated eigenline. In the integral dual
$\mathfrak D_{K_w/\Qp}^{-1}$ of $\cO_{K,w}$ the trace corresponds to $1$,
which is not a generator at ramified $w$.
In the ordinary case, writing $\omega_{\rm can}$ for the corresponding
component of the logarithmic differential of the trace character,
we have $\omega=\Omega_p\omega_{\rm can}$ in the convention of
\cite[Definition~5.7]{KS}. With the same trace functional, pairing
with the tangent vector dual to $\omega$ gives $\Omega_p^{-1}$
as in \cite[Definition~11.4]{KSII}.

For $\eta$ satisfying \eqref{eq:inftype} put, with restriction to $K$ understood,
\begin{equation}\label{eq:pperiods}
 P_p(\eta)=
 \prod_{\phi\in\Phi}
   \Omega_{p,\phi}^{\eta_\phi}
   (\Omega^\vee_{p,\bar\phi})^{-\eta_{\bar\phi}},\qquad
 d_{\rm can}=\left(\prod_{\phi\in\Phi}
        \Omega_{p,\phi}^{-n}\right)d_{\rm alg}.
\end{equation}

For arbitrary $\Phi$ take $A$ as in \eqref{eq:serre}, allowing also $n=1$.
The Betti coordinates give $V_p(A[p^\infty])=L_p^{1\times n}$ and
$V_p(A^\vee[p^\infty])=L_p^{n\times1}$. For $u\in L_p^{n\times1}$
and $u'\in L_p^{1\times n}$ put
\[
 l_u(x)=\Tr_{L_p/\Qp}(xu),\qquad l'_{u'}(y)=\Tr_{L_p/\Qp}(u'y).
\]
In the bases \eqref{eq:periods} we have for every $\phi\in\Phi$
\[
 D_{A[p^\infty]}(l_u)_\phi=\Omega_{p,\phi}^{-1}\phi_p(u),\qquad
 D_{A^\vee[p^\infty]}(l'_{u'})_{\bar\phi}
     =(\Omega^\vee_{p,\bar\phi})^{-1}\bar\phi_p(u').
\]
Indeed, for $x\in L^{1\times n}$ and $y\in L^{n\times1}$ we use the
quasi-homomorphisms $B\to A$ and $B^\vee\to A^\vee$ induced by $x$
and, by duality, by $\ell\mapsto\Tr_{L/K}(\ell y)$, respectively.
By transitivity of trace, the $w$-components of the pullbacks
of $l_u$ and $l'_{u'}$ are
\[
 s\longmapsto\Tr_{K_w/\Qp}\left(s\sum_{v\mid w}\Tr_{L_v/K_w}(\alpha_v)\right),
 \qquad s\in K_w,
\]
with $\alpha=xu$ and $\alpha=u'y$, respectively.
For $\xi\in\Emb_K$ inducing $w$, the decomposition $L_p\otimes_{\Qp}\Cp=\prod_{\iota\in\Emb_L}\Cp$ gives
\[
 \xi_p\left(\sum_{v\mid w}\Tr_{L_v/K_w}(\alpha_v)\right)
 =\sum_{\iota|_K=\xi}\iota_p(\alpha).
\]
By functoriality of $D_U$ and \eqref{eq:periods} the two sides of each
formula thus have equal pullbacks. These determine the differentials
since the vectors $x\in L^{1\times n}$ and $y\in L^{n\times1}$
span the respective spaces after scalar extension.

Now suppose $\Phi$ is ordinary and take the lattices in \eqref{eq:pmark}.
For $t\in T$ let $u\in L_p^{n\times1}$ and $u'\in L_p^{1\times n}$
be the extensions by zero of $(t_v)_{v\in S}$ and
$(t_v)_{v\mid p,\,v\notin S}$, respectively. By trace duality $l_u,l'_{u'}$
are integral on the respective Tate modules and their characters
give $e_t$ by \eqref{jet:exponential}. Writing $t_\phi=\phi_p(t_v)$
if $\phi$ induces $v$, and similarly for $\bar\phi$, we obtain
\begin{equation}\label{jet:dlog}
 (\od\log e_t)_\phi=\Omega_{p,\phi}^{-1}t_\phi,\qquad
 (\od\log e_t)_{\bar\phi}=
       (\Omega^\vee_{p,\bar\phi})^{-1}t_{\bar\phi}.
\end{equation}

Under the identification of determinant lines in Section~\ref{levels:coordinates},
$\operatorname{can}_\wtype$ is given by
\[
 \bigotimes_{\phi\in\Phi}t_\phi^{[a_\phi]}
 \otimes\bigotimes_{\phi\in\Phi}t_{\bar\phi}^{[b_{\bar\phi}]}
 \otimes d_{\rm alg}
 \ \mapsto\ Q_\wtype(t)
\]
with $Q_\wtype(t)$ as in Section~\ref{periods:coeff}.
For a bounded $\Cp$-valued measure $\mathfrak m$ on $T$ write
$\mathcal F(\mathfrak m)$ for its image under \eqref{jet:fourier}
after inverting $p$.

\begin{proposition}\label{jet:ord}
The map $\mathfrak m\mapsto \mathfrak t\,\mathcal F(\mathfrak m)d_{\rm can}$
identifies bounded $\Cp$-valued measures on $T$ with
$\mathscr L_{A,\cO_{\Cp}}[1/p]$. For $z\in T$ we have
\begin{equation}\label{jet:474}
 \operatorname{can}_\wtype\pr_{z,r,\wtype}
        \bigl(\mathfrak t\,\mathcal F(\mathfrak m)d_{\rm can}\bigr)
   =P_p(\eta)^{-1}
       \int_{z+NT} Q_\wtype(t)\,\od\mathfrak m(t).
\end{equation}
The measures in the inverse image of $\mathscr L_{A,\cO_{\Cp}}$
are bounded by a constant independent of $r$ and $\wtype$. The $\Gamma$-action is pushforward
on $T$ tensored with the action on $\Cp d_{\rm can}$.
\end{proposition}
\begin{proof}
The bound follows from \eqref{jet:fourier} since $\mathfrak t$ is an
integral trivialization and $\cO_{\Cp}d_{\rm can}$ is commensurable with
$\Delta_A\otimes_R\cO_{\Cp}$. Equivariance follows from
$\gamma e_t=e_{\gamma t}$ and the equivariance of $\mathfrak t$.

For the Dirac measure at $t$, \eqref{jet:ordframe} gives the
coefficient of the translated section in \eqref{jet:eval} as
\[
 e_{t,r}(x,y)e_t(Z,W)d_{\rm can}.
\]
By \eqref{ek:moment} the moments of $e_t$ in $Z$ and $W$ give
tensor powers of the two components of $\od\log e_t$.
Applying \eqref{jet:dlog}, \eqref{ek:blocks} and
$\operatorname{can}_\wtype$ gives
$e_{t,r}P_p(\eta)^{-1}Q_\wtype(t)$.
Character orthogonality gives normalized trace $\bfone_{z+NT}(t)$
for $e_{z,r}^{-1}e_{t,r}$. Thus \eqref{jet:474} holds on finite
sums of Dirac measures, dense in the inverse limit of integral
measure modules. Continuity follows on the left from nilpotence
modulo the maximal ideal of $R$ in \eqref{jet:argument} at fixed $r$ and
order, on the right by uniform approximation of $\bfone_{z+NT}Q_\wtype$
by locally constant functions.
\end{proof}

In particular the ball on the right of \eqref{jet:474} becomes
$u\cdot z+NT$ for the projection in \eqref{jet:mark}. If the
coefficient vector is also transported by $u^{-1}$, the resulting
integrand, including the top form, is given by
\begin{equation}\label{jet:det}
 u^{-1} Q_\wtype(t)=
 \left(\prod_{\phi\in\Phi}\det\phi_p(u)^{-1}\right)
 Q_\wtype(u^{-1}\cdot t)
\end{equation}
by \eqref{eq:coeff}.

\section{The complex realization and integration along the centre}
\label{sec:heat}

Kings and Sprang \cite[\S3]{KS} and Du \cite[\S3]{Du} construct
Eisenstein--Kronecker currents by Fourier expansion. In this section, we represent
\eqref{ek:completion} by a Gaussian integral and show that, after
specialization as in \eqref{ek:original}, integration along the centre
modulo homotheties gives the Eisenstein cochain and its analytic continuation.

\subsection{The smooth trivialization}

For a full $\cO_L$-lattice $\Lambda\subset L^{1\times n}$, let $A$
be the abelian variety in \eqref{eq:serre}. We order the coordinates
first by $\Phi$, then by column, and write
\[
 \cV=V^\vee(L_\infty)\simeq\bigoplus_{\phi\in\Phi}\C^{1\times n},\qquad
 A(\C)=\cV/\Lambda,\qquad
 \od z_{[D]}=\od z_1\wedge\cdots\wedge \od z_D .
\]
We identify $L^{1\times n}$ with its image in $\cV$. The arithmetic
subgroup $\Gamma\subset\GL_n(L)$ acts by $z\mapsto z\gamma^{-1}$
and is assumed to preserve $\Lambda$ and the torsion data.
Over $\C$ we may pass to a torsion-free normal subgroup of finite
index and then take invariants under the finite quotient.

Let $u_i,\bar u_i$ be the basis of $\cH_{\C}=H^1_{\rm dR}(A/\C)^\vee$
dual to $\od z_i,\od\bar z_i$ under de Rham--Betti comparison. The smooth
realization of $(\cP_A^\natural,\nabla^\natural)$ completed at
$0\in A^\natural$ has constant fiber and connection
\begin{equation}\label{heat:connection}
 \prod_{m\geq 0}\TSym^m\cH_{\C}\qquad \text{and}\qquad
 \od+\vartheta,\quad
 \vartheta=\sum_{i=1}^D (u_i\,\od z_i+\bar u_i\,\od\bar z_i).
\end{equation}
The product $U_i U'_j$ of tensors of degrees $i,j$ is the sum
of all $(i,j)$-shuffles of $U_i\otimes U'_j$. In particular, the
$m$-fold product of $w\in\cH_\C$ with itself is $m!w^{[m]}$.

In logarithmic coordinates on $A^\natural$, a real linear form
$\xi:\cV\to\C$ defines an invariant one-form on $\cV/\Lambda$.
The connection $\od+\xi$ on the trivial smooth line induces
the holomorphic structure $\bar\partial+\xi^{0,1}$. Its holonomies
$\exp(-\xi(x))$, $x\in\Lambda$, determine the rigidified
flat line. If $\lambda:\cV\to\C$ is real linear and
$\lambda(\Lambda)\subset2\pi\mathrm i\Z$, multiplication by
$\exp(-\lambda)$ carries $\od+\xi$ to $\od+\xi+\od\lambda$.
This gives the universal family near zero with tautological form $\vartheta$.
Forgetting the connection retains $\xi^{0,1}$, so $q^*$ identifies
the completion in the dual variable with the subalgebra in the $\bar u_i$.
The complex Hodge splitting is $K$-equivariant, hence equals $s_0$
over $\C$. Thus $s_A$ in \eqref{ek:section} sets the $u_i$ to zero.

In logarithmic coordinates the moment isomorphism of
\cite[Theorem~3.5]{KS} is given by
\[
 \begin{aligned}
 \wh{\cO}_{A^\natural_\C,0}&\xrightarrow{\ \sim\ }
          \prod_{m\ge0}\TSym^m\cH_\C,\\
 F&\longmapsto \bigl(\mom_{A^\natural}^m(F)\bigr)_{m\ge0},\\
 \exp\langle w,\xi\rangle&\longmapsto\sum_{m\ge0}w^{[m]},
              \qquad w\in\cH_\C.
 \end{aligned}
\]
By \eqref{ek:moment} we take the full $m$-th differential at zero,
so the last sum is the exponential for the shuffle product.
In these trivializations the two pullbacks in \eqref{ek:fun}
have the same connection form, namely $M\vartheta$ for $[M]$
before CM projection. The isomorphism is therefore constant
in the first variable, and rigidification fixes its coefficient at $1$.
Its inverse in \eqref{ek:rigid} also has coefficient $1$.
Thus $s^M_\tau(j_M(W))=E_\tau(W)$ has smooth coefficient $1$ for
every $\tau\in A[M]$, independently of the lift of $\tau$.
The same holds for $E_x$ in \eqref{ek:torsor}.

In the algebraic bases of \eqref{eq:periods}, the change of basis on
$\omega_A$ and projection by $s_0^*$ on $\cH_\C$ give, for $\phi\in\Phi$ and $1\le j\le n$,
\begin{equation}\label{heat:frames}
 \od z_{\phi,j}=\Omega_\phi^{-1}\omega_{\phi,j},\qquad
 u_{\phi,j}\mapsto 0,\qquad
 \bar u_{\phi,j}\mapsto
 \frac{2\pi\mathrm i}{\Omega^\vee_{\bar\phi}}\omega^\vee_{\bar\phi,j}.
\end{equation}
Here we suppress restriction to $K$ in the periods.
Indeed, a rational column $w\in L^{n\times1}$ defines the dual Betti
vector $\lambda\mapsto 2\pi\mathrm i\Tr_{L/\Q}(\lambda w)$.
In $\Lie A^\vee$ it is the $(0,1)$ part of
\[
 2\pi\mathrm i\sum_{\phi\in\Phi}\sum_{j=1}^n
 \bigl(\phi(w_j)\,\od z_{\phi,j}
             +\bar\phi(w_j)\,\od\bar z_{\phi,j}\bigr).
\]
Thus $\bar u_{\phi,j}$ takes the value $2\pi\mathrm i\bar\phi(w_j)$
on this vector, while $\omega^\vee_{\bar\phi,j}$ has period
$\Omega^\vee_{\bar\phi}\bar\phi(w_j)$, as in \cite[\S4.2]{KS}
with the trace dual lattice of \eqref{eq:serre}. Since
$\od z_{[D]}=(\prod_\phi\Omega_\phi^{-n})d_{\rm alg}$
by Section~\ref{levels:coordinates}, the change of basis in
multidegree $(\bm a,\bm b)$ contributes
\begin{equation}\label{heat:period}
 P_\infty(\eta)=\prod_{\phi\in\Phi}
 \Omega_\phi^{-\eta_\phi}
 \left(\frac{2\pi\mathrm i}{\Omega^\vee_{\bar\phi}}\right)^{-\eta_{\bar\phi}}.
\end{equation}

\subsection{A current on the family of Hermitian spaces}

Let $\mathscr H = \prod_{\phi\in\Phi}{\rm Herm}_n^+$, where $\mathrm{Herm}_n^+$ is the cone of positive definite Hermitian matrices of size $n$, and let
\[
 \mathscr H^1=\{ (H_\phi)_{\phi\in\Phi}\in\mathscr H:\ \textstyle\prod_\phi\det H_\phi=1\}.
\]
The action of $\gamma\in\GL_n(L)$ on $H=(H_\phi)_\phi\in\mathscr H$ is given by
\[
 \gamma \cdot H=\big(\phi(\gamma) H_\phi\phi(\gamma)^*\big)_{\phi\in\Phi}.
\]
Since $\Gamma$ preserves $\Lambda$, it is discrete and preserves
$\mathscr H^1$. The action is proper because $\mathscr H$ is the
quotient of $\GL_n(L_\infty)$ by a maximal compact subgroup.
Matrix logarithms identify $\mathscr H^1$ with the space of Hermitian
tuples of total trace zero.
On $A(\C)\times\mathscr H$ we use the differentials
\[
 \partial_0=\od_H+\bar\partial_z,\qquad
 \delta=\partial_0+\sum_i\bar u_i\,\od\bar z_i\wedge .
\]
With $\od z_{[D]}$ on the right, $\delta$ is the total
differential by \eqref{heat:connection}. The two summands of
$\partial_0$ anticommute by the exterior product convention.

For $v\in\cV$ set
\[
 Q_H(v)=\sum_\phi v_\phi H_\phi v_\phi^*,
 \qquad Y=Y_H(v)=H v^*,\qquad
 \mathsf E(v)=\exp\left(-\sum_i\bar v_i\bar u_i\right).
\]
Here $H$ acts as a block diagonal matrix, and the exponential
is formed using the shuffle product. On $\cV\times\mathscr H$ we use
$\partial_0$ and $\delta$ with $v$ in place of $z$. We write
\[
 \beta(Y)=\sum_{i=1}^D(-1)^{i-1}Y_i\,
 \partial_0Y_1\wedge\cdots\wedge\widehat{\partial_0Y_i}
                         \wedge\cdots\wedge\partial_0Y_D .
\]
In particular,
\[
 \beta(Y)(X_1,\ldots,X_{D-1})
 =\det[Y,\partial_0Y(X_1),\ldots,\partial_0Y(X_{D-1})].
\]
For $f\in H^0(C,\cO_C)^\Gamma$ as in Lemma~\ref{ek:family}, define
\begin{equation}\label{heat:current}
 \begin{split}
 \mathscr G(f)={}&(-1)^{\binom D2}\int_0^\infty t^D
 \sum_{\tau\in C(\C)}f(\tau)\sum_{\lambda\in\Lambda}
 e^{-tQ_H(z-\tau+\lambda)}\\
 &\qquad{}\cdot\mathsf E(z-\tau+\lambda)\,
 \beta\bigl(Y_H(z-\tau+\lambda)\bigr)\wedge \od z_{[D]}\,\frac{\od t}{t}.
 \end{split}
\end{equation}
Here a current is a differential form with distribution coefficients.
At each finite order in the dual variable, our currents in $z$ depend
smoothly on $H$ and may contain differentials in $H$.

\begin{lemma}\label{heat:green}
The integral \eqref{heat:current} defines a $\Gamma$-invariant
current on $A(\C)\times\mathscr H$, smooth off $C(\C)\times\mathscr H$.
With $\delta_\tau$ the unit point mass for the complex orientation,
one has
\begin{equation}\label{heat:residue}
 \delta \mathscr G(f)=(2\pi\mathrm i)^D\sum_{\tau\in C(\C)}f(\tau)\delta_\tau .
\end{equation}
For every $m\ge0$, the restriction of $\mathscr G(f)$ to
$(A(\C)\setminus C(\C))\times\mathscr H^1$ represents the image of
$\EK_{A,\Gamma}(f)$ in $H^{D-1}_\Gamma((A\setminus C)^{\rm an},\mathscr F_m^{\rm an})$.
\end{lemma}

\begin{proof}
We work modulo terms of degree $>m$ in the dual variable. As
$t\downarrow0$, we apply Poisson summation on $\Lambda$ to each
polynomial times the Gaussian. The constant term vanishes since
translations preserve the integral and $\sum_\tau f(\tau)=0$.
On compact sets the other frequencies contribute $O(t^{-N}e^{-c/t})$
for some $N,c>0$, even after any fixed number of derivatives.
As $t\to\infty$ the decay is locally exponential off
$C(\C)\times\mathscr H$. Near a lift of $\tau$ only the term centred
there requires an estimate. Since $\beta(Y)=O(\|v\|)$, its $L^1$ norm
before integration against $\od t/t$ is bounded by a constant times
\[
 t^D\int_{\R^{2D}}\|v\|e^{-ct\|v\|^2}\,\od v=O(t^{-1/2}).
\]
The bound persists under $H$-derivatives since those of $\beta$ are
$O(\|v\|)$ and decreasing $c$ absorbs any fixed power of $t\|v\|^2$.

Under $(z,H)\mapsto(z\gamma^{-1},\gamma\cdot H)$ we have
$Y\mapsto\gamma Y$, so the determinant factors in $\beta$ and
$\od z_{[D]}$ cancel. The quadratic form and the pairing in
$\mathsf E(v)$ are invariant under the induced changes of coordinates.
Reindexing the sums therefore gives $\Gamma$-invariance.

For $\Xi=\partial_0Y_1\wedge\cdots\wedge\partial_0Y_D$ we have
$\partial_0 Q_H(v)=v\partial_0Y$, $\delta \mathsf E(v)=0$ and
\[
 \partial_0\beta=D\Xi,\qquad
 \partial_0 Q_H(v)\wedge\beta=Q_H(v)\Xi .
\]
It follows that
\[
 \delta\big(t^De^{-tQ_H(v)}\mathsf E(v)\beta\big)
 =t\frac{\partial}{\partial t}\big(t^De^{-tQ_H(v)}\big)\mathsf E(v)\Xi .
\]
Termwise integration on compact subintervals of $(0,\infty)$ is valid.
Poisson summation gives zero at the lower limit. At infinity the
$L^1$ estimate eliminates terms containing $\od_H Y$ or $\mathsf E(v)-1$,
both $O(\|v\|)$ near zero. This leaves
$\det(H)\,\od\bar z_1\wedge\cdots\wedge\od\bar z_D$.
For $\od V=\bigwedge_i(\od\Re z_i\wedge \od\Im z_i)$ we have
\[
 \begin{split}
 \od\bar z_1\wedge\cdots\wedge \od\bar z_D\wedge \od z_{[D]}
   &=(-1)^{\binom D2}(2\mathrm i)^D\,\od V,\\
 \int_{\cV} t^D e^{-tQ_H(v)}\det(H)\,\od V&=\pi^D .
 \end{split}
\]
The Gaussian thus converges to a point mass with the normalization
in \eqref{heat:residue}.

For torsion-free $\Gamma$ the action on $\mathscr H^1$ is free and proper.
Since $\mathscr H^1$ is contractible, at each order the mixed Dolbeault
and de Rham complex of currents on $A(\C)\times\mathscr H^1$ descends
to a fine resolution on the quotient computing equivariant cohomology
\cite[Lemma~3.8 and Corollary~3.10]{KS},
\cite[Proposition~3.3 and Corollary~3.13]{Du}.
As in \cite[Corollary~3.22]{KS}, $\delta\mathscr G(f)$ represents
the equivariant localization boundary of
$\mathscr G(f)|_{(A(\C)\setminus C(\C))\times\mathscr H^1}$.

In coordinates $v$ centred at $\tau$, $\delta\mathsf E(v)=0$ and
$\mathsf E(0)=1$. Thus $\mathsf E(v)$ locally generates $\cP_A^{\rm an}$
on $(A\times A^\vee_{(m)})^{\rm an}$ and extends $E_\tau(W)$ at each order $m$.
By Lemma~\ref{ek:family} and the one-variable residue formula
(cf.~\cite[Lemma~3.25]{Du}), the class of residue one is
\[
 \bigwedge_{i=1}^D\big(\bar\partial(1/v_i)\wedge \od v_i\big)
 =(2\pi\mathrm i)^D\delta_\tau .
\]
Thus \eqref{heat:residue} gives the same residue
$f(\tau)E_\tau(W)$ as \eqref{ek:completion}.

Since $C(\C)$ is finite and $\mathscr F_m^{\rm an}$ is locally free
on the $D$-dimensional complex manifold $A^{\rm an}$, the
Scheja--Trautmann vanishing theorem \cite[Chap.~II, Theorem~3.6]{BS76}
gives $H^j_C(A^{\rm an},\mathscr F_m^{\rm an})=0$ for $j<D$.
Hence \eqref{ek:sseq} with supports shows that forgetting equivariance
is injective in degree $D$. The residue calculation thus identifies the
two equivariant boundaries.

By localization, the difference of the two classes at order $m$
lifts uniquely to $H^{D-1}_\Gamma(A^{\rm an},\mathscr F_m^{\rm an})$.
These lifts are compatible as $m$ varies. They all vanish, since
proper GAGA on $A$ and \cite[Corollary~2.35]{KS} give
\[
 \varprojlim_m H^{D-1}_\Gamma(A^{\rm an},\mathscr F_m^{\rm an})
 \simeq\varprojlim_m H^{D-1}_\Gamma(A,\mathscr F_m)=0. \qedhere
\]
\end{proof}

\subsection{Specialization}

We write $\wh\Lambda=\Lambda\otimes_\Z\wh\Z$. For $f$ of trace zero,
let $\Sfun$ denote either $\Sfun_{f,x}$ of Section~\ref{jet:schwartzfunction}
or the Fourier sum $\Sfun_{f,z,r}$ in \eqref{jet:cosets}. In both cases
\begin{equation}\label{heat:vanishing}
 \Sfun(0)=0,\qquad
 \int_{\A_f^{1\times n}}\Sfun(y)\,\od y=0.
\end{equation}
For $\Sfun_{f,x}$ the two assertions follow from $x\notin C$ and
$\sum_\tau f(\tau)=0$, respectively. The Fourier coefficient is a
finite linear combination of such functions. For $g\in\GL_n(\A_f)$
let $x_g,\tau_g$ be the classes of $xg^{-1},\tau g^{-1}$ modulo
$\wh\Lambda g^{-1}$. For $\ell\in L^{1\times n}$ and
$\Lambda_g=L^{1\times n}\cap\wh\Lambda g^{-1}$ we have
\[
 \ell\in x_g-\tau_g+\Lambda_g
 \quad\Longleftrightarrow\quad
 \ell g\in x-\tau+\wh\Lambda .
\]
This identifies $C$ with $C_g=\{\tau_g:\tau\in C\}$ and gives
$f_g(\tau_g)=f(\tau)$. In \eqref{jet:cosets} we take the
$p$-components of $\wh\Lambda$ as in \eqref{eq:pmark}. The same
transport identifies the lattices at $p$ and their trace duals by
$\ell\mapsto\ell g_p$ on $L_p^{1\times n}$ and
$w\mapsto g_p^{-1}w$ on $L_p^{n\times1}$.
Write $\beta_H(Y)$ for the form obtained from $\beta(Y)$ by
replacing $\partial_0$ by $\od_H$. With $Q_\wtype$ as in
Section~\ref{periods:coeff}, define the $F_\eta^\vee$-valued
$(D-1)$-form on $\mathscr H$ by
\begin{equation}\label{heat:form}
 \begin{split}
 \mathcal T_s(H,g)
  ={}&(-1)^{\binom D2+a+b}P_\infty(\eta)
        \int_0^\infty t^{D+a+Ds}
       \sum_{\ell\in L^{1\times n}\setminus\{0\}}
       \Sfun(\ell g)e^{-tQ_H(\ell)}\\
     &\hspace{12mm}{}\cdot \beta_H(Y_H(\ell))
       \otimes Q_\wtype\bigl((H_\phi\phi(\ell)^*,\bar\phi(\ell))_{\phi\in\Phi}\bigr)
       \,\frac{\od t}{t},
 \end{split}
\end{equation}
where $g\in\GL_n(\A_f)$ and $s\in\C$.

\begin{proposition}\label{heat:representative}
Let $\Gamma\subset\GL_n(L)$ be an arithmetic subgroup preserving
$\Lambda_g,C_g$ and $f_g$. For $\Sfun=\Sfun_{f,x}$, suppose also that
$\Gamma$ fixes $x_g$. Then the restriction of $\mathcal T_0(\cdot,g)$
to $\mathscr H^1$ represents the
image under $\operatorname{can}_\wtype$ of the complex realization
of \eqref{ek:original} for $(A_g,f_g,x_g)$.

For $\Sfun=\Sfun_{f,z,r}$ let $\Gamma_{z,r}$ be the stabilizer of
$z\bmod p^rT$, where $\gamma\in\Gamma$ acts on $T$ through
$g_p^{-1}\gamma_p g_p$. In $H^{D-1}(\Gamma_{z,r},F_\eta^\vee)$
the same restriction represents the image under $\operatorname{can}_\wtype$
of the complex realization of $\mathcal J_{\wtype,r}^{\rm alg}[z]$
for $(A_g,f_g)$. Let $\Gamma'$ be a normal subgroup of finite index
in $\Gamma_{z,r}$ fixing the torsion points in \eqref{jet:cosets}.
Over $\C$ we define the restriction of this realization to $\Gamma'$
by replacing each $\Sfun_{f_y,x'}$ in \eqref{jet:cosets} by
$\EK^{\bm b,\bm a}_{A',\Gamma'}(f_y,x')$ with coefficients identified
by \eqref{jet:432}, all data being transported to $A_g$.
In both cases $\mathcal T_s$ is entire in $s$ as a smooth form on $\mathscr H$.
\end{proposition}

\begin{proof}
After transporting the data we suppress $g$. By \eqref{heat:connection}
the invariant covariant derivatives on holomorphic sections extend
to the smooth resolution as $\partial_{z_i}+u_i$ and commute with
$\delta$. After CM projection only $\partial_{z_i}=\partial_{v_i}$
remains in each translated summand of \eqref{heat:current}.
Since $\mathsf E(v)$ and $\beta(Y)$ depend on $v$ only through
$\bar v$, the derivatives act only on the Gaussian, giving
\[
 \partial_{v_{i_1}}\cdots\partial_{v_{i_a}}e^{-tQ_H(v)}
       =(-t)^aY_{i_1}\cdots Y_{i_a} e^{-tQ_H(v)} .
\]
In computing $x^*$ we treat $\od z_{[D]}$ as a coefficient in
$\Delta_A$ via translation. Restriction to $\{x\}\times\mathscr H^1$
then kills the $\od\bar z_i$, carries $\beta(Y)$ to $\beta_H(Y)$,
and intertwines $\delta$ with $\od_H$. Since it evaluates holomorphic
sections at $x$, this equivariant map computes $x^*$ on derived
invariants at each order. As $E_x(W)$ has smooth coefficient $1$,
\eqref{ek:moment} gives the $b$-th moment of $\mathsf E(v)$ in the
pulled-back splitting $s_A^*\varrho_x$ as
\[
 (-1)^b\Big(\sum_i\bar v_i\bar u_i\Big)^{[b]}.
\]
The projection \eqref{ek:blocks} followed by
$\operatorname{can}_\wtype$ gives the symmetric powers in $Q_\wtype$ with coefficient $1$.
The derivatives and the moment together contribute $(-1)^{a+b}$.
Thus \eqref{heat:frames} and \eqref{heat:period} give
\eqref{heat:form} at $s=0$.

The estimates of Lemma~\ref{heat:green} justify differentiation
and restriction under the integral. As $t\downarrow0$ the constant
Fourier term still cancels since the Gaussian polynomial integral
is independent of the translation. As $t\to\infty$ the translates
avoid zero since $x\notin C$. Multiplication by $t^{Ds}$ preserves exponential
decay at both ends locally uniformly in $s$, giving entireness.

For \eqref{jet:cosets} we first work on $\Gamma'$.
In the rational Betti coordinates of \eqref{jet:lattice}, both
$\varphi$ and $\varphi^\vee$ act as the identity, so \eqref{jet:432}
contributes no extra determinant or power of $N$.
Applying $\operatorname{can}_\wtype$ to each summand, we obtain the
claimed representative on $\Gamma'$ by the first case and
Lemma~\ref{jet:schwartz}.
Equivariance of the isogenies and $\gamma e_{z,r}=e_{\gamma z,r}$
show that $\Gamma_{z,r}$ permutes the weighted summands.
The sum therefore descends uniquely, since restriction identifies
$H^{D-1}(\Gamma_{z,r},F_\eta^\vee)$ with
$H^{D-1}(\Gamma',F_\eta^\vee)^{\Gamma_{z,r}/\Gamma'}$
by exactness of finite group invariants over $\C$.
\end{proof}

\subsection{Integration along the centre}

We enumerate the archimedean places $v_1,\ldots,v_d$ in the chosen order.
At the place $v$ induced by $\phi\in\Phi$ we write $h_v=\eta_\phi$,
$b_v=-\eta_{\bar\phi}$ and $H_v=H_\phi$. For $\ell\in L^{1\times n}$ let
$\ell_v=\phi(\ell)$ and let $Y_v=H_v\ell_v^*$ denote the $v$-component of $Y_H(\ell)$.
Following \cite[\S3.2]{KS}, we put
\[
 L_\R^1=\{(r_v)\in\R_{>0}^d:\ \textstyle\prod_v r_v=1\}.
\]
We equip $L_\R^1$ with the orientation $\od\log r_{v_1}\wedge\cdots\wedge \od\log r_{v_{d-1}}$.
In the exterior product
$\whitcoch_{\eta_\infty,s}=\bigotimes_{v\mid\infty}\whitcoch_{\eta_v,s}$
we use the order of the pairs $(\bar\phi,\phi)$ fixed in
Section~\ref{intro:balanced}, as in \cite[\S5.2]{JLLS}.

Let $K_f\subset \GL_n(\A_f)$ be a compact open subgroup fixing
$\Sfun$ and put
\[
 U=Z_{\GL_n}(\A_f)\cap K_f,\qquad E_U=L^\times\cap U,\qquad
 C_U=L^\times\backslash\A_f^\times/U,\qquad
 \theta_s(t)=\eta_f(t)|t|_f^{ns}.
\]
Here we identify $Z_{\GL_n}$ with $\Gm$ and require $\eta_f|_U=1$.
For $g=(g_\infty,g_f)\in\GL_n(\A)$ and $z_0\in\A_f^\times$ we pull back
$\mathcal T_s(H,g_fz_0)$ along the map
\begin{equation}\label{heat:radial}
\pi_\infty:L_\R^1\times\GL_n(L_\infty)\to\mathscr H, \qquad ((r_v), (g_v))\mapsto (H_v) = (r_vg_vg_v^*).
\end{equation}
At $s=0$ we may replace $H$ in \eqref{heat:radial} by
$cH\in\mathscr H^1$, where $c=(\prod_v\det H_v)^{-1/D}$.
Indeed $Y_{cH}=cY_H$, and the terms involving $\od c$ in the
determinant for $\beta_{cH}$ vanish because two columns are proportional.
In \eqref{heat:form}, $\beta_H(Y_H(\ell))$ scales by $c^D$ and
$Q_\wtype$ by $c^a$ since it has degree $a$ in the column variables.
Since $Q_{cH}=cQ_H$, the substitution $t'=ct$ cancels $c^{D+a}$.
Let $\rho_\eta^\vee$ denote the action on $F_\eta^\vee$
in \eqref{eq:coeff}. For tangent vectors
we use 
\[
 g_\infty X=\left.\frac{\od}{\od t}\right|_{t=0}
 g_\infty\exp(tX),\qquad X\in\mathfrak{gl}_n(L_\infty).
\]

The group $E_U$ acts by $r_v\mapsto|\epsilon|_v r_v$ for $\epsilon\in E_U$,
with kernel $\boldsymbol\mu(L)\cap U$, where $\boldsymbol\mu(L)$
denotes the roots of unity in $L$.
The quotient is compact by the unit theorem. We integrate over a
fundamental domain for the image and divide by $|\boldsymbol\mu(L)\cap U|$,
which is $1$ at neat level. With the vertical vectors first, we define
\[
 \mathcal G_{[z_0],s}(g)=\theta_s(z_0)
   \int_{E_U\backslash L_\R^1}
    \rho_\eta^\vee(g_\infty^{-1})\,
          \pi_\infty^*\mathcal T_s(\,\cdot\,,g_fz_0).
\]
This is an $F_\eta^\vee$-valued form of degree $D-d=d(n-1)$.

For $\Re s$ sufficiently large we define
\begin{align}
 S_{[z_0],s}(y)
    &=\frac{1}{\vol^\times(U)}
       \int_{L^\times z_0U}\Sfun(ty)\theta_s(t)\,\od^\times t,
       \label{heat:partial}\\
 f_{\Sfun,s}(g_f)
    &=\int_{\A_f^\times}\Sfun(t e_n g_f)\theta_s(t)\,\od^\times t .
       \label{heat:mellin}
\end{align}
Here $y=\ell g_f\in\A_f^{1\times n}$ for $\ell\in L^{1\times n}\setminus\{0\}$, and $\od^\times t$
is the product measure of Section~\ref{periods:measures}.
Since $|\eta_f(t)|=|t|_f^{w_\eta/2}$ with $w_\eta=h_v-b_v$, both
integrals converge absolutely for $n\Re s+w_\eta/2>1$.
Indeed, $y_v$ is primitive integral almost everywhere, so a lattice
majorant for $|\Sfun|$ gives $\zeta_L(n\Re s+w_\eta/2)$ up to finitely
many local factors. At the remaining places $y_v\ne0$ bounds $|t_v|_v$
above on the support, and the sum near zero converges.

It is clear that $f_{\Sfun,s}\in {}^{\rm u}\Ind^{\GL_n(\A_f)}_{P_n(\A_f)}(1\otimes \eta_f^{-1}|\cdot|_f^{-ns})$.
Thus the components of $\whitcoch_{\eta_\infty,s}\otimes f_{\Sfun,s}$ belong to
$ {}^{\rm u}\Ind^{\GL_n(\A)}_{P_n(\A)}(1\otimes \eta^{-1}|\cdot|_\A^{-ns})$.
For a section $F_s$ of this induction we write
\[
 E(g;F_s,\eta)=\sum_{\gamma\in P_n(L)\backslash \GL_n(L)}
                            F_s(\gamma g)
\]
as in \cite[(2.3)]{JLLS}. We put
\begin{equation}\label{heat:constant}
 C_{\infty,\wtype}(s)=
 (-1)^{a+b+d-1+\binom d2} P_\infty(\eta)
                  \prod_{v\mid\infty}\Gamma(h_v+ns).
\end{equation}

\begin{proposition}\label{heat:push}
The cochain $\mathcal G_{[z_0],s}$ is well defined for $[z_0]\in C_U$.
For $\Re s$ sufficiently large one has
\begin{equation}\label{heat:sheet}
 \mathcal G_{[z_0],s}(g)=
 C_{\infty,\wtype}(s)\sum_{[\ell]\in\mathbb P^{n-1}(L)}
             \whitcoch_{\eta_\infty,s}(\ell g_\infty)\,S_{[z_0],s}(\ell g_f).
\end{equation}
In particular the sum over the central lifts satisfies
\begin{equation}\label{heat:eisenstein}
 \vol^\times(U)\sum_{[z_0]\in C_U}\mathcal G_{[z_0],s}(g)
      = C_{\infty,\wtype}(s)\,E(g;\whitcoch_{\eta_\infty,s}\otimes f_{\Sfun,s},\eta).
\end{equation}
The Eisenstein series in \eqref{heat:eisenstein} has a holomorphic continuation to $s\in \C$.
\end{proposition}

\begin{proof}
\emph{The archimedean form.}
We first check that $\pi_\infty^*\mathcal T_s(\,\cdot\,,g_fz_0)$ is invariant
under $r_v\mapsto|\epsilon|_v r_v$ for $\epsilon\in E_U$, with $g_\infty$ fixed.
After this change of variables, the substitution $\ell'=\epsilon\ell$ in
\eqref{heat:form} gives the Gaussian for $\ell'$ at $r$ and leaves
the finite coefficient unchanged since $\epsilon_f\in U$.
Relative to the term for $\ell'$, $Y_v$ and $\od Y_v$ are multiplied
by $\phi(\epsilon)$, while $\bar\ell_v$ is multiplied by $\bar\phi(\epsilon)^{-1}$.
Thus the form is multiplied by
\[
 \prod_{\phi\in\Phi}\phi(\epsilon)^{\eta_\phi}
              \bar\phi(\epsilon)^{\eta_{\bar\phi}}
 =\eta_f(\epsilon_f)^{-1}=1.
\]

Fix $\ell\in L^{1\times n}\setminus\{0\}$ and put
$y_v=\ell_vg_v$ and $Q_v=\|y_v\|^2$ for $v\mid\infty$.
For a tangent vector $\dot r\in T_rL_\R^1$ and
$X=(X_v)_v\in\mathfrak{gl}_n(L_\infty)$,
differentiating \eqref{heat:radial} gives
\[
 Y_v=r_vg_vy_v^*,\qquad
 \od Y_v(\dot r_v, g_vX_v)
 =r_vg_v\left(
 \frac{\dot r_v}{r_v}y_v^*
 +(X_v+X_v^*)y_v^*\right).
\]
Here $\sum_v\dot r_v/r_v=0$. Left translation to the identity
identifies $g_vX_v$ with $(X_v,\bar X_v)$ in $\mathfrak g_v$,
whose image in $\mathfrak p_v$ is $X_v+X_v^*\bmod\C I_n$.
In the $v$-th block the determinant character in \eqref{eq:coeff}
contributes $\det(g_v)^{-1}$, cancelling $\det(g_v)$ in $\beta_H$.
On the two symmetric powers $\rho_\eta^\vee(g_\infty^{-1})$ acts via
\[
 g_v^{-1}Y_v=r_v y_v^*,\qquad
 \bar\ell_v\bar g_v=\bar y_v.
\]
We evaluate $\beta_H(Y)$ first on the basis dual to
$\od\log r_{v_1},\ldots,\od\log r_{v_{d-1}}$
and then on $d(n-1)$ tangent vectors in the
$\GL_n(L_\infty)$-directions.
By multilinearity and alternation we may take each of the latter vectors
in a single $\GL_n(L_v)$-direction and group them
in the order of the places.
Suppose that $m_v$ of these vectors belong to the
$v$-th block. After extracting $r_vg_v$ from this
block, the first $d$ columns are multiples of $y_v^*$,
and at most $m_v$ of the remaining columns are nonzero
in this block. Thus the determinant vanishes unless
\[
 1+m_v\ge n\quad\text{for every }v.
\]
Since $\sum_v m_v=d(n-1)$, a nonzero determinant requires $m_v=n-1$ for every $v$.
Let $b_i$ be the column with $y_{v_i}^*$ in block $i$ and zeros elsewhere.
Since $\od\log r_{v_d}=-\sum_{i<d}\od\log r_{v_i}$, the first $d$ columns
are $\sum_i b_i,b_1-b_d,\ldots,b_{d-1}-b_d$. Their exterior product
is the determinant below times $b_1\wedge\cdots\wedge b_d$.
Moving each $b_i$ immediately before the $n-1$ columns of its block requires
$(n-1)\binom d2$ transpositions in all. By \eqref{heat:numerator}
each block now contributes $r_v^{n+a_\phi}N_v(y_v)=r_v^{h_v}N_v(y_v)$.
The signed determinant is
\begin{equation}\label{heat:orientation}
 (-1)^{(n-1)\binom d2}
 \det[\bfone,\epsilon_1-\epsilon_d,\ldots,\epsilon_{d-1}-\epsilon_d]
 =d\,(-1)^{d-1+(n-1)\binom d2},
\end{equation}
where $\epsilon_i$ are the standard columns of $\R^d$ and $\bfone=\sum_{i=1}^d\epsilon_i$.

\emph{Integration along the centre.}
We justify the change of variables of \cite[Lemma~3.26]{KS}
on a relatively compact fundamental domain $B$ for the image
of $E_U$ in $L_\R^1$. For $n\Re s+w_\eta/2>n$, the integral of
the absolute value of each summand of \eqref{heat:form} against
$\od t/t$ is $\ll\|\ell\|^{D+a+b-2(D+a+D\Re s)}$ uniformly on $B$.
Since $D+a-b=dw_\eta$, the exponent is less than $-2D$. The vectors
$\ell\in L^{1\times n}$ with $\Sfun(\ell g_f z_0)\ne0$ lie in a lattice
of rank $2D$ in $\cV$, so the sum converges absolutely.

We now put $\bm t=(t_v)_{v\mid\infty}$ with $t_v=tr_v$. Since $\sum_v h_v=D+a$, we have
\[
 \prod_v t_v^{h_v+ns}=t^{D+a+Ds}\prod_v r_v^{h_v},
 \qquad
 \prod_v\frac{\od t_v}{t_v}
   =d\,\frac{\od t}{t}\prod_{i<d}\frac{\od r_{v_i}}{r_{v_i}} .
\]
The Jacobian for positive densities cancels $d$ in
\eqref{heat:orientation}, leaving its sign. Up to a common constant,
the archimedean integrand for $\ell$ is
\[
 \mathcal K_s(\ell,\bm t)
 =\bigotimes_{v\mid\infty}
     \left(t_v^{h_v+ns}e^{-t_v Q_v}N_v(y_v)\right).
\]
For $\alpha\in L^\times$ we write $\alpha_v=\phi(\alpha)$ at the
place $v$ of $\phi$ and $a_\infty(\alpha)=(|\alpha|_v)_{v\mid\infty}$.
Since $N_v$ has degree $h_v+b_v$ in $\bar y_v$ and
$\bar\alpha_v^{h_v+b_v}|\alpha|_v^{-h_v}=\eta_v(\alpha_v)^{-1}$,
the product formula gives
\begin{equation}\label{heat:homogeneity}
 \mathcal K_s(\alpha\ell,\bm t)
 =\theta_s(\alpha_f)\mathcal K_s(\ell,a_\infty(\alpha)\bm t).
\end{equation}
For each $[\ell]\in\mathbb P^{n-1}(L)$ fix a representative
$\ell\in L^{1\times n}\setminus\{0\}$ and decompose $L^\times\ell$ into the
orbits $\alpha E_U\ell$ indexed by $\alpha\in L^\times/E_U$.
Both $\Sfun(\alpha_f z_0\ell g_f)$ and $\theta_s(\alpha_f z_0)$ are constant
on each coset. For fixed $\alpha$, applying \eqref{heat:homogeneity}
to $\alpha\epsilon\ell$ for $\epsilon\in E_U$ gives the domains
$a_\infty(\alpha\epsilon)\R_{>0}B$
covering $\R_{>0}^d$ with multiplicity $|\boldsymbol\mu(L)\cap U|$
almost everywhere. This cancels the divisor in the quotient measure.
Since $h_v+n\Re s>n+(h_v+b_v)/2>0$, we obtain
\[
 \int_{\R_{>0}^d}\mathcal K_s(\ell,\bm t)\prod_v\frac{\od t_v}{t_v}
 =\bigotimes_{v\mid\infty}
   \frac{\Gamma(h_v+ns)N_v(y_v)}{Q_v^{h_v+ns}}.
\]
By \eqref{heat:angularsign}, we have a total sign with exponent
\[
 \binom D2+a+b+d-1+(n-1)\binom d2+d\binom n2
 \equiv a+b+d-1+\binom d2\pmod 2.
\]
The sum at the finite places, including $\theta_s(z_0)$, is
\[
 \sum_{\alpha\in L^\times/E_U}
       \Sfun(\alpha_f z_0\,\ell g_f)\theta_s(\alpha_f z_0)
 = S_{[z_0],s}(\ell g_f),
\]
since the cosets $\alpha_f z_0U$ are disjoint and have volume
$\vol^\times(U)$. This proves \eqref{heat:sheet}, independently of
the lift of $[z_0]$. Replacing $\ell$ by $\alpha\ell$ multiplies
$\whitcoch_{\eta_\infty,s}(\ell g_\infty)$ by $\theta_s(\alpha_f)$
and $S_{[z_0],s}(\ell g_f)$ by its inverse.

\emph{The Eisenstein series.}
As $[z_0]$ runs through $C_U$, the sets $L^\times z_0U$ partition
$\A_f^\times$. Since $\gamma\mapsto[e_n\gamma]$ identifies
$P_n(L)\backslash \GL_n(L)$ with $\mathbb P^{n-1}(L)$, summing
\eqref{heat:sheet} gives \eqref{heat:eisenstein}.
For $\gamma\in\GL_n(L)$, reindexing \eqref{heat:sheet} by
$[\ell]\mapsto[\ell\gamma]$ gives $\mathcal G_{[z_0],s}(\gamma g)
=\mathcal G_{[z_0],s}(g)$.
For the central action, \eqref{heat:angularsign} and \eqref{heat:partial} give
\[
 \mathcal G_{[z_0],s}(zg)
   =\eta(z)^{-1}|z|_{\A}^{-ns}
                    \mathcal G_{[z_0z_f],s}(g),
 \qquad z\in\A^\times.
\]
By Proposition~\ref{heat:representative} and compactness of the radial
quotient, the defining integral of $\mathcal G_{[z_0],s}$ is entire
in $s$ for every lift $z_0$. The transformation laws and independence
of the lift therefore extend to all $s$. Since $1/\Gamma$ is entire,
so is $\vol^\times(U)/C_{\infty,\wtype}(s)$. Multiplying the finite
sum in \eqref{heat:eisenstein} by this function continues the series
also for $w_\eta<n$, without division by $\LSval(0,\eta_f)$.
At $s=0$ we have $C_{\infty,\wtype}(0)=C_{\infty,\wtype}\ne0$
since $h_v\ge n$.
\end{proof}

\subsection{Growth on Siegel sets}

On a Siegel set modulo the centre we choose representatives with
$|\det g_v|_v=1$ at infinity. Using the operator norm, we put
\[
 \operatorname{ht}(g_\infty)=
 1+\sum_{v\mid\infty}(\|g_v\|+\|g_v^{-1}\|).
\]

\begin{lemma}\label{heat:analytic}
The coefficients of
$\pi_\infty^*\mathcal T_s(\,\cdot\,,g_f z_0)$ and their derivatives
of any fixed order in $r$ and by right differentiation in $g_\infty$
are $O(\operatorname{ht}(g_\infty)^M)$ for some $M$, uniformly on compact
sets of $s$, $g_f z_0$ and $r$. The same bound holds after integration
for $\mathcal G_{[z_0],s}$ and for the Eisenstein series in
\eqref{heat:eisenstein}, with $z_0$ in a fixed set of representatives.
In particular, when the central characters cancel, the pairing
of this series modulo the centre with a cusp form and an automorphic
form of moderate growth may be specialized at $s=0$ under the integral.
\end{lemma}

\begin{proof}
For $y\in\A_f^{1\times n}$ we write $\varphi_f(y)=\Sfun(yg_f z_0)$.
For $x\in\cV$ the determinant
in $\beta_H(Y_H(x))$ is homogeneous of degree $D$ in $\bar x$.
Thus the polynomial factor in \eqref{heat:form} has degree $m=D+a+b$.
Rescaling $x$ by $\sqrt t$ expresses each coefficient as a constant times
\[
 \int_0^\infty t^{D+a+Ds-m/2}
    \sum_{\ell\in L^{1\times n}}
    \varphi_f(\ell)\varphi_{g_\infty,r}(\sqrt t\,\ell)\,\frac{\od t}{t},
\]
where $\varphi_{g_\infty,r}$ is $e^{-Q_H}$ times a homogeneous polynomial
of degree $m$ on $\cV$. Since $Q_H(x)\gg \operatorname{ht}(g_\infty)^{-2}\|x\|^2$
and the coefficients are polynomial in $g_v,\bar g_v$ with smooth
dependence on $r$, the Schwartz seminorms grow at most polynomially
in $\operatorname{ht}(g_\infty)$, also after differentiation and Fourier transform.

Since $\Sfun$ has open stabilizer, only finitely many $\varphi_f$ occur
on compact sets of $g_f z_0$. By \eqref{heat:vanishing},
$\varphi_f(0)=\wh\varphi_f(0)=0$. The rational points in their supports
lie in fixed lattices in $L^{1\times n}$ and $L^{n\times1}$, respectively.
For $t\ge1$ we use rapid decay on the first lattice. For $t\le1$
Poisson summation gives
\[
 t^{-D}\sum_{\xi\in L^{n\times1}\setminus\{0\}}
       \wh\varphi_f(\xi)\wh\varphi_{g_\infty,r}(\xi/\sqrt t),
\]
with the trace pairing and the measures of Section~\ref{periods:measures}.
Rapid decay on the second lattice absorbs $t^{-D}$. Thus for every $N>0$,
\[
 \left|\sum_\ell\varphi_f(\ell)\varphi_{g_\infty,r}(\sqrt t\,\ell)\right|
 \ll_N\operatorname{ht}(g_\infty)^{M_N}\min(t,t^{-1})^N
\]
also after differentiation. Choosing $N$ large enough for the given
compact set of $s$ gives the bound after integration in $t$.
Since $\rho_\eta^\vee(g_\infty^{-1})$ and its right derivatives have
polynomial growth by \eqref{eq:coeff}, the same bound holds after
integration over the compact radial quotient. It carries over to
the Eisenstein series by \eqref{heat:eisenstein}, since
$1/C_{\infty,\wtype}(s)$ is entire.

To apply \cite[Theorem~A]{MS}, we fix a common level $K_f$.
For $g_f\in\GL_n(\A_f)$ we have
$E_U^n\subset\det\Gamma_{g_f}(K_f)\subset\cO_L^\times$.
As $E_U$ has finite index in $\cO_L^\times$, the determinant-one
subgroup has finite index modulo scalars. Restriction to
$\Res_{L/\Q}\mathrm{SL}_n$ preserves cuspidality by strong
approximation for unipotent radicals, which identifies constant
terms up to volume. This group has compact real centre, and our
representatives differ from determinant-one matrices by scalars
in $\mathrm U(1)^d$. Rapid decay of the cusp form therefore dominates
the polynomial bounds above and gives a locally uniform integrable
majorant for the pairing.
\end{proof}

\section{The global pairing}\label{sec:cap}

In this section, we pair the Eisenstein--Kronecker classes with the two automorphic
classes at each finite level. Over $\C$ we compute the Fourier transform
of the pairing by integration along the centre. For the integral
estimates we retain the central units.

\subsection{Components and orientations}
We fix the finite id\`ele $c$ of \eqref{eq:smooth} and use the levels
$K_r=K^pK_{r,p}$, $r\ge r_0$, of Section~\ref{sec:levels}.
By the choice of $r_0$, every $\chi_\wtype$ with $\wtype\in\cB_\Phi$
has conductor dividing $\mathfrak f p^{r_0}$. We write $X_r=X(K_r)$ and
\[
 Y_r=\GL_n(L)\backslash \GL_n(\A)/
     \bigl(\R_{>0}\textstyle\prod_{v\mid\infty}\mathrm U(n)\ K_r\bigr),
 \qquad q:Y_r\longrightarrow X_r,
\]
where $\R_{>0}$ acts by simultaneous scalars and $q$ is the natural projection.
For $g\in\GL_n(\A_f)$ write $\Gamma_g=\Gamma_g(K_r)$.
In the coordinates of Section~\ref{sec:heat}, the component of $Y_r$
represented by $g$ is $\Gamma_g\backslash\mathscr H^1$, of dimension
$dn^2-1=2b_n+D-1$. We orient it by $L_\R^1$ followed by $\bm o_n$.
Since $\det K_r\subset U(\mathfrak f p^r)$, we may group the
components by $[\det g]=x\in\cR_r$, writing $Y_r(x)$ for their union.

We use $U,E_U,C_U$ of Proposition~\ref{heat:push} at level $K_r$.
At the projective level $K_r/U\subset\PGL_n(\A_f)$, the stabilizers
are finite by discreteness and compactness, hence trivial by neatness.
Thus the stabilizer in $\Gamma_g$ of each point of
$\GL_n(L_\infty)/\wt K_\infty$ is $E_U$, and $q$ is a bundle
with compact fiber $E_U\backslash L_\R^1$.
In the coordinates $r_v=(\det H_v)^{1/n}$, each $\gamma\in\Gamma_g$
acts by $r_v\mapsto|\det\gamma|_v^{1/n}r_v$.
This preserves $L_\R^1$ and its orientation since
$\det\gamma\in\cO_L^\times$. Connectedness of $\GL_n(L_\infty)$
gives invariance of $\bm o_n$. The kernel of the action of $E_U$ on
$L_\R^1$ consists of roots of unity, hence is trivial by neatness.
Thus $\Gamma_g$ acts freely on the contractible space $\mathscr H^1$,
and the cohomology of the component is the group cohomology of
$\Gamma_g$, including the central units.

The action of $C_U$ on $X_r$ by $[z]:(g_\infty,g_f)\mapsto(g_\infty,g_f z)$ is free.
Indeed, any rational matrix identifying these representatives is scalar
by triviality of projective stabilizers, so $z\in L^\times U$.
The translates of $(g_\infty,g_f)$ lying in $q(Y_r(x))$ are indexed by
\begin{equation}\label{eq:sheets}
 \{[z]\in C_U:[\det g_f]\,[z^n]=x\text{ in }\cR_r\}.
\end{equation}
The map $[z]\mapsto[z^n]$ to $\cR_r$ is well defined since
$u^n=\det(uI_n)\in\det K_r$ for $u\in U$.

Let $s_1,s_2\in\GL_n(\A_f)$ be trivial away from $p$ with components
$t^{r-r_0},w_nt^{r-r_0}$ at each $v\mid p$, respectively, as in
\eqref{loc:vectors}. Since
$s_m^{-1}K_rs_m\subset K_{r_0}$, we have finite coverings
\begin{equation}\label{eq:maps}
 \tau_m:X_r\to X_{r_0},\qquad
 (g_\infty,g_f)\mapsto(g_\infty,g_f s_m),\quad m=1,2.
\end{equation}
At level $K_{r_0}$ a scalar stabilizer $\epsilon I_n$ acts on $F_\mu^\vee$
by $\omega_{\Sigma,\infty}(\epsilon)^{-1}=\omega_{\Sigma,f}(\epsilon)$,
which equals $1$ by the choice of level. The same holds for $F_\nu^\vee$.

\subsection{The classes at finite level}\label{cap:classes}

We use the $\QQbar$-structures in Section~\ref{periods:coeff}.
By $K_{r_0}\times K_{r_0}$-invariance and 
\eqref{eq:varpi}, we have a cohomology class
\[
 B_i=\varpi_\Pi\left(W_i^p\otimes
                   \bigotimes_{v\mid p}(W_v\otimes W'_v)\right)
 \in H^{b_n}(X_{r_0},F_\mu^\vee)
 \otimes_{\QQbar}H_c^{b_n}(X_{r_0},F_\nu^\vee).
\]
Since $\Gamma_g\subset\Gamma_{gs_m}(K_{r_0})$, pullback by $\tau_m$
restricts the action on the coefficients to $\Gamma_g$. The cup product gives
\[
 B_{i,r}=\cup\bigl((\tau_1^*\otimes\tau_2^*)B_i\bigr)
 \in H_c^{2b_n}(X_r,F_\mu^\vee\otimes F_\nu^\vee).
\]
Both $\tau_2$ and $q$ are proper, so $q^*B_{i,r}$ has compact support on $Y_r$.

For fixed $\wtype\in\cB_\Phi$ let $\chi=\chi_\wtype$, $\eta=\eta_\wtype$.
On the component of $g=g_lu$ with $u\in K_{r_0,p}$ we write
$A=A_{g_l}$, $f=f_{i,g_l}$ and $N=p^r$.
For $\gamma\in\Gamma_g$, $u^{-1}\gamma_pu\in K_{r,p}$ implies
$\gamma_p\equiv1\bmod N$. Thus $\Gamma_g$ fixes $T/NT$ and, by
\eqref{jet:exponential}, $C_r(\Cp)$ pointwise, so \eqref{jet:proj}
is equivariant. For the vector $z\in T$ with all entries equal to $1$
as in Section~\ref{jet:schwartzfunction}, we define
$E_{i,\wtype,r,g}\in H^{D-1}(\Gamma_g,F_\eta^\vee)$ by
\[
 \iotaP E_{i,\wtype,r,g}
 =(\operatorname{can}_\wtype\circ\pr_{u\cdot z,r,\wtype})_*
   \bigl(\mathscr K_A(f)|_{\Gamma_g}\bigr).
\]
Indeed, the character indexed by $z$ in the coordinates of $g$
has index $u\cdot z$ in those of $g_l$ by \eqref{jet:mark}.
For $(x,y)\in C_r(\Cp)$ functoriality and \eqref{ek:fy} give
$\Gamma_g$-invariance of $x'$ and $f_y$. Thus \eqref{jet:432}
expresses the trace as a sum of classes \eqref{ek:original}
for $\Gamma_g$ itself. The torsion data, the isogenies identifying
the differentials and the weights $N^{-h_S}e_{u\cdot z,r}(x,y)^{-1}$
are algebraic. The class is therefore defined over $\QQbar$, since
cohomology commutes with scalar extension by finite homotopy type
\cite{BS}.

For $g'=\gamma_0gk$ with $\gamma_0\in\GL_n(L)$ and $k\in K_r$,
Section~\ref{sec:levels} gives $f_{i,g'}(\tau\gamma_0^{-1})=f_{i,g}(\tau)$
and the lattice maps $(\ell,\xi)\mapsto(\ell k_p,k_p^{-1}\xi)$ in
$L_p^{1\times n}\times L_p^{n\times1}$. Thus $e_{z,r}$ for $g'$ pulls back to
$e_{k_p\cdot z,r}=e_{z,r}$ for $g$ since $k_p\equiv1\bmod N$.
In the bases \eqref{eq:periods} inverse pullback acts by $\gamma_0$
on $F_\eta^\vee$, including the determinant in \eqref{eq:coeff}.
Uniqueness in Lemma~\ref{ek:family} and functoriality of \eqref{jet:proj} give
\[
 E_{i,\wtype,r,g'}=(\gamma_0)_*E_{i,\wtype,r,g}
 \quad\text{in } H^{D-1}(\Gamma_{g'},F_\eta^\vee),
\]
where $(\gamma_0)_*$ combines this action with conjugation
$\Gamma_{g'}=\gamma_0\Gamma_g\gamma_0^{-1}$.
Replacing $\gamma_0$ by $\gamma_0\gamma$ with $\gamma\in\Gamma_g$
does not change the induced map, since inner automorphisms with
the corresponding action on coefficients act trivially on group
cohomology. The classes therefore define
$E_{i,\wtype,r}\in H^{D-1}(Y_r,F_\eta^\vee)$.

By Lemma~\ref{jet:schwartz} and Proposition~\ref{heat:representative},
$\mathcal T_0(\cdot,g)$ represents $E_{i,\wtype,r}$ over $\C$ on the component of $g$, with
\begin{equation}\label{eq:fullphi}
 \Sfun_{i,c,r}=\Sfun_{i,c}^p\otimes
                   \bigotimes_{v\mid p}\Sfun_{r,v}.
\end{equation}
For the initial data $(\Lambda_1,f_{i,1})$ of Section~\ref{levels:lattices},
\eqref{eq:fres} gives $\Sfun_{i,c}^p(\ell g^p)$ and \eqref{jet:mark}
gives $\prod_{v\mid p}\Sfun_{r,v}(\ell g_v)$ in \eqref{heat:form}.

Finally $s_\wtype(g)=\chi_f(\det g)\,1\in F_\chi^\vee$ defines a section
$s_\wtype\in H^0(Y_r,F_\chi^\vee)$ since
\[
 s_\wtype(\gamma_0gk)=\chi_\infty(\det\gamma_0)^{-1}s_\wtype(g)
\]
by the conductor condition and triviality of $\chi$ on $L^\times$.
For the diagonal $\Gamma_g$-action on
$F_\mu^\vee\otimes F_\nu^\vee\otimes F_\eta^\vee\otimes F_\chi^\vee$,
contraction by $\cP_\wtype$ gives
\begin{equation}\label{eq:cap}
 A_{\wtype,c,r}(x)=\sum_i
 \left\langle
 \cP_\wtype\bigl(q^*B_{i,r}\cup E_{i,\wtype,r}\cup s_\wtype\bigr),
 [Y_r(x)]\right\rangle\in\QQbar ,
\end{equation}
where $[Y_r(x)]$ is the locally finite fundamental class
with the orientation fixed above.

\subsection{Evaluation of the cap product}

For a character $\rho$ of $\cR_r$ put $\chi=\chi_\wtype\rho$ and
$\eta=\omega_\Pi\chi^n=\eta_\wtype\rho^n$. Since $\rho_\infty=1$,
we have $F_\chi=F_{\chi_\wtype}$ and $F_\eta=F_{\eta_\wtype}$. Put
\[
 \begin{aligned}
 j_c(\chi)&=(1-\eta_f(c)^{-1})(1-|c|_f^n\eta_f(c)^{-1}),\\
 V_\C(\chi)&=
 \frac{C_{\infty,\wtype}Z_{\infty,\wtype}}
      {\Omega(\Pi)\LSval(0,\eta_\infty)}
 \LSval(0,\Pi\times\chi)\prod_{v\mid p}\Eul_{v,S}(0,\chi_v).
 \end{aligned}
\]
Since $c_p=1$, \eqref{eq:Jc} gives $\wh\chi(J_c)=\iotaP(j_c(\chi))$.
Write $\lambda_\Pi=\prod_{v\mid p}\lambda_v(p)$ with $\lambda_v$
as in \eqref{loc:lambda}.

\begin{proposition}\label{prop:comparison}
For every character $\rho$ of $\cR_r$ one has
\begin{equation}\label{eq:global}
 \vol(K^p)\lambda_\Pi^{r_0-r}
 \sum_{x\in\cR_r}\rho(x)A_{\wtype,c,r}(x)
 =j_c(\chi)V_\C(\chi).
\end{equation}
In particular $j_c(\chi)V_\C(\chi)$ is algebraic.
\end{proposition}

\begin{proof}
\emph{Integration along the centre.}
On $Y_r(x)$ we have $\rho(x)s_\wtype=s_\chi$, where
$s_\chi(g_f)=\chi_f(\det g_f)\,1\in F_\chi^\vee$. The invariant form
$\cP_\wtype$ induces the equivariant map
\[
 \cP_\wtype^\sharp:F_\eta^\vee\otimes F_\chi^\vee
 \longrightarrow F_\mu\otimes F_\nu,\qquad
 w\longmapsto\bigl(v\mapsto\cP_\wtype(v\otimes w)\bigr).
\]
We apply this map to the coefficients of $E_{i,\wtype,r}\cup s_\chi$
and integrate along the fibers of $q$,
\[
 q_!:H^{D-1}\bigl(Y_r,q^*(F_\mu\otimes F_\nu)\bigr)
       \longrightarrow H^{D-d}(X_r,F_\mu\otimes F_\nu).
\]
Here $D-d=c_n$ and the fiber $E_U\backslash L_\R^1$ is oriented by
$\bigwedge_{k=1}^{d-1}\od\log r_{v_k}$. Since the vertical vectors come first, moving
$q^*B_{i,r}$ past the fiber differentials gives the sign
$(-1)^{2b_n(d-1)}=1$. The projection formula thus gives
\[
 \sum_x\rho(x)A_{\wtype,c,r}(x)
 =\sum_i\left\langle B_{i,r}\cup
 q_!\bigl(\cP_{\wtype,*}^\sharp(E_{i,\wtype,r}\cup s_\chi)\bigr),
 [X_r]\right\rangle .
\]

By linearity we work term by term in a tensor decomposition of $W_i^p$.
To use the cuspidal form for $\Sigma'$ pulled back by $\tau_2$,
we pass on each component of $X_r$ to the cover defined by
$\Gamma_g\cap\mathrm{SL}_n(L)$. Its degree $[\det\Gamma_g:E_U^n]$
is finite by the unit theorem.
By \cite[Proposition~5.1 and Theorem~5.3]{Casselman} and averaging
over the deck group, the cuspidal form differs from a compactly
supported representative by $\od\vartheta$ with $\vartheta$ rapidly
decreasing. The form pulled back by $\tau_1$ has moderate growth,
as does the fiber integral by Lemma~\ref{heat:analytic}. Both are
closed. Their product with $\vartheta$ extends smoothly by zero
to the Borel--Serre compactification, so Stokes' theorem gives
the same integral for both representatives.

\emph{The adelic integral.}
For $g=(g_\infty,g_f)$ the diagonal action of $g_\infty^{-1}$ on the
coefficients is constant along the fiber, preserves $\cP_\wtype$ and gives
$g_\infty^{-1}\cdot s_\chi(g_f)=\chi(\det g)\,1$.
We write $B_{i,r}(g)$ for the resulting representative of $B_{i,r}$ from
\eqref{eq:varpi} and \eqref{eq:maps}. Replacing $g_f$ by $g_f z$ multiplies
$B_{i,r}(g)\chi(\det g)$ by
$\omega_{\Pi,f}(z)\chi_f(z)^n=\eta_f(z)$, trivial on $U$
since $\omega_{\Pi,f}|_U=1$ and $u^n\in\det K_r$ for $u\in U$.

The fiber integral $\mathcal G^{(i)}_{[z],s}$ of Section~\ref{sec:heat}
for \eqref{eq:fullphi} includes the weight
$\theta_s(z)=\eta_f(z)|z|_f^{ns}$. As in \eqref{eq:arch}, we identify
top forms with scalars using $\bm o_n$ and the density of
Section~\ref{periods:measures}. We consider the integral
\[ I(s)=\vol^\times(U)\int_{\PGL_n(L)\backslash\PGL_n(\A)}\sum_i\sum_{[z]\in C_U}
 \cP_\wtype\bigl((B_{i,r}(g)\wedge
             \mathcal G^{(i)}_{[z],s}(g))\otimes1\bigr)\cdot\chi(\det g)|\det g|_\A^s\,\od g .
\]
By Proposition~\ref{heat:push} the integrand descends to $\PGL_n$.
Lemma~\ref{heat:analytic} and cuspidality give locally uniform
absolute convergence, so $I(s)$ is entire.

Projection to $\PGL_n$ induces the identification
\[
 X_r/C_U\simeq\PGL_n(L)\backslash\PGL_n(\A)/
 \bigl(\textstyle\prod_{v\mid\infty}\mathrm{PU}(n)\,(K_r/U)\bigr).
\]
Indeed, projective matrices lift over $L$, its completions and $\cO_v$.
At $s=0$ the weight $\theta_0(z)=\eta_f(z)$ accounts for the
translation of $B_{i,r}(g)\chi(\det g)$. By \eqref{eq:sheets} the sum
over $C_U$ therefore counts each point of the orbit once, even when
several translates have the same determinant class. At infinity
the density is the pushforward of Haar measure. At the finite places
the volume $\vol(K_r/U)$ from the quotient combines with
$\vol^\times(U)$ in $I(s)$ to give $\vol(K_r)$. Thus
\[
 I(0)=\vol(K_r)\sum_x\rho(x)A_{\wtype,c,r}(x).
\]

\emph{Unfolding and specialization.}
For $\Re s$ sufficiently large, \eqref{heat:eisenstein} allows us to
unfold the Rankin--Selberg integral as in \cite[\S7.1]{JLLS}.
We evaluate the finite local integrals using Lemma~\ref{lem:tame}
and \eqref{eq:smooth} away from $p$, and \eqref{loc:normalized}
and \eqref{eq:maps} at $v\mid p$.
We denote by $Z_{\infty,\wtype}(s)$ the expression in \eqref{eq:arch}
with the normalized integrals in \eqref{eq:normalized} taken before
specialization at $s=0$. We obtain
\begin{equation}\label{eq:unfold}
 \begin{split}
 I(s)={}&
 \frac{C_{\infty,\wtype}(s)Z_{\infty,\wtype}(s)}
      {\Omega(\Pi)\LSval(ns,\eta_\infty)}
 \LSval(s,\Pi\times\chi)
 \prod_{m\in\{0,n\}}\bigl(1-|c|_f^{m-ns}\eta_f(c)^{-1}\bigr)\\
 &{}\cdot\vol(K_{r,p})\lambda_\Pi^{r-r_0}
               \prod_{v\mid p}\Eul_{v,S}(s,\chi_v).
 \end{split}
\end{equation}

Both sides of \eqref{eq:unfold} are meromorphic on $\C$, so the identity
holds everywhere. Even when $w_\eta<n$, the continuation in
Proposition~\ref{heat:push} requires no division by $\LSval(0,\eta_f)$.
Since $Q_v=1$ on the unit sphere, the sections in \eqref{heat:angularsign} are flat. Thus
$Z_{\infty,\wtype}(s)$ is holomorphic at zero with value
$Z_{\infty,\wtype}$ by \eqref{eq:normalized}. Moreover,
\eqref{heat:constant} gives
\[
 \frac{C_{\infty,\wtype}(s)}{\LSval(ns,\eta_\infty)}
 =(2\pi)^{Ds}\frac{C_{\infty,\wtype}}{\LSval(0,\eta_\infty)}.
\]
For $v\mid p$, $\Eul_{v,S}(s,\chi_v)$ is holomorphic at zero by
Proposition~\ref{loc:formula}.
By \cite[Theorems~2.2 and~2.4]{JS} applied to each cuspidal
constituent after unitary normalization, a pole of
$\LSval(s,\Pi\times\chi)$ would require
$\Sigma$ to be cuspidal and $\Sigma'\otimes\chi$ to be a norm
twist of $\Sigma^\vee$. Then $\eta$ would be a power of the
norm, contrary to \eqref{eq:inftype}.
Setting $s=0$ in \eqref{eq:unfold} and using
$\vol(K_r)=\vol(K^p)\vol(K_{r,p})$ gives \eqref{eq:global}.
\end{proof}

\subsection{Integral coefficient systems}

We extend the algebraic coefficient systems to $\Cp$ via $\iotaP$
and write $\rho_\lambda^\vee$ for the action of $\GL_n(L_p)$ on
$F_\lambda^\vee$ through the embeddings $\iota_p$ for
$\lambda=\mu,\nu,\eta,\chi$. For $h\in\GL_n(\A_f)$ and
$v\in F_\lambda^\vee$ write $[v]_{h,\lambda}=\rho_\lambda^\vee(h_p^{-1})v$.
For $\lambda=\mu,\nu$ put
\begin{equation}\label{eq:unit}
 \beta_\lambda=p^{\sum_{\iota,i}(n-i)\lambda_i^\iota},
 \qquad \alpha_\Pi=\beta_\mu\beta_\nu\,\iotaP\lambda_\Pi .
\end{equation}
Since $v_p(|p|_v)=-d_v$ and
$\sum_i(n-i)(n+1-2i)=\binom{n+1}{3}$, \eqref{eq:ord} and \eqref{loc:lambda} give
\[
 v_p(\iotaP\lambda_v(p))=
 -\sum_{\iota\in\Emb_{L,v}}\sum_i(n-i)(\mu_i^\iota+\nu_i^\iota).
\]
Thus $\alpha_\Pi\in\cO_{\Cp}^\times$.

\emph{The two pullbacks.}
For $\lambda=\mu,\nu$ we choose a $\GL_n(\cO_{L,p})$-stable
$\cO_{\Cp}$-lattice $\Lambda_\lambda\subset F_\lambda^\vee$
split into weight spaces, with
$\Lambda_\lambda\cap\Cp\ev_1=\cO_{\Cp}\ev_1$.
Such a lattice is obtained by rescaling the tensor product of
integral highest weight lattices indexed by $\iota\in\Emb_L$.
The lattice on the component of $h$ in $X_{r_0}$ is
$\rho_\lambda^\vee(h_p)\Lambda_\lambda$. We have
\[
 [\rho_\lambda^\vee(\gamma_p)v]_{\gamma hk,\lambda}
 =\rho_\lambda^\vee(k_p^{-1})[v]_{h,\lambda},
 \qquad\gamma\in\GL_n(L),\ k\in K_{r_0}.
\]
Since the scalar stabilizers act trivially, these lattices
define a local system $\mathscr L_\lambda$ on $X_{r_0}$.

For $g=g_lu$ as in Section~\ref{sec:levels}, we write $\Gamma=\Gamma_g$,
$Y=\Gamma\backslash\mathscr H^1$ and $u_\gamma=u^{-1}\gamma_pu$ for $\gamma\in\Gamma$.
For $(m,\lambda)=(1,\mu),(2,\nu)$ the map $v\mapsto[v]_{gs_m,\lambda}$
identifies $(\tau_m\circ q)^*\mathscr L_\lambda|_Y$ with the local system attached
to the $\Gamma$-module
\[
 \Lambda_{m,r}=\Lambda_\lambda,\qquad
 \gamma v=\rho_\lambda^\vee(s_m^{-1}u_\gamma s_m)v.
\]
Here $s_m$ acts through its $p$-component. Since
$[v]_{g,\lambda}=\rho_\lambda^\vee(s_m)[v]_{gs_m,\lambda}$, we set
$T_{m,r}=\beta_\lambda^{r-r_0}\rho_\lambda^\vee(s_m)$ as in
\cite[Lemma~7.10 and the normalization preceding (7.14)]{LiuSun}.
With $\ell_\lambda(v)=v(v_\lambda)$ we have
\begin{equation}\label{eq:flag}
 T_{1,r}\equiv\ev_1\ell_\mu,\qquad
 T_{2,r}\equiv\ev_{w_n}\ell_\nu\pmod{p^{r-r_0}}
\end{equation}
on the respective lattices. Indeed, $\ev_1(v_\lambda)=1$, so
$\ev_1\ell_\lambda$ projects onto the $-\lambda$ line, fixed by
$\beta_\lambda^{r-r_0}\rho_\lambda^\vee(t^{r-r_0})$. Other weights differ
from $-\lambda$ by nonzero sums of positive roots, each taking value
$p^{i'-i}$ at $t$ for some $i<i'$. This gives divisibility by $p^{r-r_0}$
on the other weight lattices. The second congruence follows from
$\rho_\nu^\vee(w_n)\ev_1=\ev_{w_n}$.

\emph{The coefficient maps.}
For $A=A_{g_l}$ and integral $f$ we use \eqref{jet:mother} in
$H^{D-1}(\Gamma,\mathscr L_{A,\cO_{\Cp}})$ as in Section~\ref{jet:ordinary}.
For fixed $r$, continuity of substitution and truncation in
\eqref{jet:argument} extends \eqref{jet:growth} to this completion. Put
\[
 M_r=\Lambda_{1,r}\otimes_{\cO_{\Cp}}\Lambda_{2,r}
                   \otimes_{\cO_{\Cp}}\mathscr L_{A,\cO_{\Cp}}.
\]
For $\wtype\in\cB_\Phi$ put $\chi=\chi_\wtype$,
$\eta=\eta_\wtype$ and
$W_{\wtype,r}=F_\mu^\vee\otimes F_\nu^\vee\otimes
F_\eta^\vee\otimes F_\chi^\vee$ over $\Cp$, with $\gamma$
acting diagonally through $u_\gamma$.
For $z$ as in Section~\ref{cap:classes}, let
$P_{\wtype,r}:\mathscr L_{A,\cO_{\Cp}}\to F_\eta^\vee$ be the coefficient
map for $E_{i,\wtype,r,g}$ in the coordinates $[\cdot]_{g,\eta}$.
Since $g_p=u$, \eqref{jet:mark} and the definition of $\wh\chi$ give
\[
 \begin{aligned}
 P_{\wtype,r}&=\rho_\eta^\vee(u^{-1})\operatorname{can}_\wtype
                         \pr_{u\cdot z,r,\wtype},\\
 q_{\wtype,g}&=\wh\chi_\wtype(\det g)
 =\iotaP\chi_{\wtype,f}(\det g)
                 \prod_\iota\iota_p(\det u)^{k_\iota}.
 \end{aligned}
\]
Thus $[s_\wtype(g)]_{g,\chi}=q_{\wtype,g}\,1\in F_\chi^\vee$.
Define $\Theta_{\wtype,r,g}:M_r\to W_{\wtype,r}$
and $\ell_{\wtype,r,g}:M_r\to\Cp$ by
\begin{equation}\label{eq:actual}
 \begin{aligned}
 \Theta_{\wtype,r,g}(v\otimes v'\otimes F)
   &=T_{1,r}v\otimes T_{2,r}v'\otimes P_{\wtype,r}F
                                       \otimes(q_{\wtype,g}\,1),\\
 \ell_{\wtype,r,g}&=D_\wtype P_p(\eta_\wtype)\cP_\wtype\Theta_{\wtype,r,g}.
 \end{aligned}
\end{equation}

For $\gamma\in\Gamma$ we have
\[
 \begin{aligned}
 T_{m,r}\rho_\lambda^\vee(s_m^{-1}u_\gamma s_m)
   &=\rho_\lambda^\vee(u_\gamma)T_{m,r}
      \qquad ((m,\lambda)=(1,\mu),(2,\nu)),\\
 P_{\wtype,r}(\gamma F)
   &=\rho_\eta^\vee(u_\gamma)P_{\wtype,r}F,\\
 \rho_\chi^\vee(u_\gamma)(q_{\wtype,g}\,1)
   &=q_{\wtype,g}\,1.
 \end{aligned}
\]
The first follows from the definition of $T_{m,r}$. Since
$u_\gamma\in K_{r,p}$ fixes $z\bmod p^rT$, the second follows from
\eqref{jet:proj}, equivariance of $\operatorname{can}_\wtype$ and
$u^{-1}\gamma_p=u_\gamma u^{-1}$. The third holds because
$q_{\wtype,g}\,1$ represents $s_\wtype|_Y$. Thus $\Theta_{\wtype,r,g}$
is equivariant, and the diagonal invariance of $\cP_\wtype$ implies
that $\ell_{\wtype,r,g}$ is invariant.

Let $\mathscr M_r,\mathscr W_{\wtype,r}$ be the local systems on
$Y$ attached to the underlying discrete $\Gamma$-modules
$M_r,W_{\wtype,r}$. Put $m_Y=\dim Y=2b_n+D-1$.
By functoriality of the cup product the diagram
\begin{equation}\label{eq:diagram}
\begin{CD}
 H_c^{2b_n}(Y,\Lambda_{1,r}\otimes_{\cO_{\Cp}}\Lambda_{2,r})
     \otimes_{\cO_{\Cp}}H^{D-1}(\Gamma,\mathscr L_{A,\cO_{\Cp}})
       @>{\cup}>> H_c^{m_Y}(Y,\mathscr M_r)\\
 @V{\Theta_{\wtype,r,g,*}\circ\cup}VV @VV{\ell_{\wtype,r,g,*}}V\\
 H_c^{m_Y}(Y,\mathscr W_{\wtype,r})
       @>{D_\wtype P_p(\eta_\wtype)\cP_{\wtype,*}}>> H_c^{m_Y}(Y,\Cp)
\end{CD}
\end{equation}
commutes.
After inverting $p$, we use $[\cdot]_{gs_1,\mu}\otimes[\cdot]_{gs_2,\nu}$
on the coefficients of $(q^*B_{i,r})|_Y$.
Writing $A_{\wtype,c,r}(Y)$ for the contribution
of $Y$ to \eqref{eq:cap}, we obtain
\begin{equation}\label{eq:onecomponent}
 \sum_i\left\langle\ell_{\wtype,r,g,*}
 \bigl((q^*B_{i,r})|_Y\cup\mathscr K_A(f_{i,g_l})|_\Gamma\bigr),[Y]\right\rangle
 =(\beta_\mu\beta_\nu)^{r-r_0}D_\wtype P_p(\eta_\wtype)\iotaP A_{\wtype,c,r}(Y).
\end{equation}
Indeed $T_{m,r}[v]_{gs_m,\lambda}=\beta_\lambda^{r-r_0}[v]_{g,\lambda}$,
so the lower path contributes $(\beta_\mu\beta_\nu)^{r-r_0}$ and the diagonal
action of $u^{-1}$, which preserves $\cP_\wtype$.

\begin{lemma}\label{lem:divided}
There is an integer $C\ge0$, independent of $r,g,\wtype$, such that
\[
 p^{C+r\delta_\wtype}\ell_{\wtype,r,g}
     \in\Hom_{\cO_{\Cp}[\Gamma]}(M_r,\cO_{\Cp}).
\]
If $\Phi$ is ordinary, let $\tilde x\in\cR$ be any lift of
$[\det g]\in\cR_r$. For all $\wtype,\wtype'\in\cB_\Phi$ one has
\begin{equation}\label{eq:divided}
 \frac{\wh\chi_\wtype(\tilde x)^{-1}\ell_{\wtype,r,g}
      -\wh\chi_{\wtype'}(\tilde x)^{-1}\ell_{\wtype',r,g}}
      {p^{r-C}}
 \ \in\Hom_{\cO_{\Cp}[\Gamma]}(M_r,\cO_{\Cp}).
\end{equation}
\end{lemma}

\begin{proof}
The maps $T_{m,r}$ are integral by \eqref{eq:flag}.
By compactness of $K_{r_0,p}$ and $\cR$, the operators
$\rho_\eta^\vee(u^{-1})$ are bounded and $q_{\wtype,g}\in\cO_{\Cp}^\times$.
The first assertion now follows from \eqref{jet:growth} since
only finitely many $g_l$ and $\wtype$ occur.

Suppose now that $\Phi$ is ordinary. For a pure tensor
$v\otimes v'\otimes F\in M_r$ with integral factors,
Proposition~\ref{jet:ord} gives
$F=\mathfrak t\,\mathcal F(\mathfrak m_F)d_{\rm can}$ with
$p^{C_0}\mathfrak m_F\in\cO_{\Cp}[[T]]$ for a fixed $C_0\ge0$.
With $\Delta(u)=\prod_{\phi\in\Phi}\det\phi_p(u)\in\cO_{\Cp}^\times$,
\eqref{jet:474} and \eqref{jet:det} yield
\begin{equation}\label{eq:contract}
 \frac{\ell_{\wtype,r,g}(v\otimes v'\otimes F)}{q_{\wtype,g}}
 =\Delta(u)^{-1}\!
 \int_{u\cdot z+p^rT}
 D_\wtype\cP_\wtype\bigl(T_{1,r}v,T_{2,r}v',
 Q_\wtype(u^{-1}\cdot t),1\bigr)
 \,\od\mathfrak m_F(t).
\end{equation}
In lattice bases the integrand is polynomial in $T_{1,r}v$,
$T_{2,r}v'$ and the coordinates of $u^{-1}\cdot t$ under $\iota_p$.
A single power $p^{C_1}$ clears the denominators of these finitely many polynomials.
On the ball, $u^{-1}\cdot t\equiv z\bmod p^rT$ and each $\iota_p$
preserves divisibility by $p^r$. By \eqref{eq:flag} and \eqref{eq:d0},
the integrand is therefore congruent to
$D_\wtype^2\ell_\mu(v)\ell_\nu(v')=\ell_\mu(v)\ell_\nu(v')$
modulo $p^{r-r_0-C_1}\cO_{\Cp}$.

By \eqref{eq:ray}, $1+p^r\cO_{L,p}$ surjects onto the kernel of
reduction to $\cR_r$ at every higher level, hence also in $\cR$
by compactness. On $1+p^r\cO_{L,p}$, $\chi_{\wtype,f}=1$ and the algebraic powers
are $1$ modulo $p^r$, so $q_{\wtype,g}/\wh\chi_\wtype(\tilde x)\in1+p^r\cO_{\Cp}$.
Multiplying by this ratio and integrating gives
\[
 \frac{\ell_{\wtype,r,g}(v\otimes v'\otimes F)}
      {\wh\chi_\wtype(\tilde x)}
 \equiv
 \Delta(u)^{-1}\ell_\mu(v)\ell_\nu(v')
       \mathfrak m_F(u\cdot z+p^rT)
 \pmod{p^{r-r_0-C_0-C_1}\cO_{\Cp}}.
\]
The right hand side is independent of $\wtype$. Thus for $C\ge r_0+C_0+C_1$
the invariant map in \eqref{eq:divided} is integral on pure tensors,
hence on $M_r$.
\end{proof}

\subsection{Values on ray classes}

For $r\geq r_0$ and $x\in\cR_r$ put
\begin{equation}\label{eq:masses}
 m_{\wtype,c,r}(x)=
 \vol(K^p)\,D_\wtype P_p(\eta_\wtype)
 \iotaP\bigl(\lambda_\Pi^{r_0-r}A_{\wtype,c,r}(x)\bigr).
\end{equation}
Here $\vol(K^p)\in\Q$. Write $\wh{\cR_r}$ for the character
group of $\cR_r$.

\begin{proposition}\label{prop:masses}
For fixed $c$ and $\wtype$ the values in \eqref{eq:masses} satisfy
\[
 m_{\wtype,c,r}(x)=
 \sum_{\cR_{r+1}\ni x'\mapsto x}m_{\wtype,c,r+1}(x'),
 \qquad x\in\cR_r.
\]
For $\rho\in\wh{\cR_r}$ and $\chi=\chi_\wtype\rho$ we have
\begin{align}
 \sum_{x\in\cR_r}\rho(x)m_{\wtype,c,r}(x)
    &=D_\wtype P_p(\eta_\wtype)\iotaP\bigl(j_c(\chi)V_\C(\chi)\bigr),
\label{eq:moments}\\
 |m_{\wtype,c,r}(x)|_p&\le C p^{r\delta_\wtype}.
                                      \label{eq:bound}
\end{align}
If $\Phi$ is non-ordinary, the right hand side of \eqref{eq:bound}
can be replaced by $C p^{r\delta_\wtype-\lfloor r/2\rfloor}$.
If $\Phi$ is ordinary, then for all $\wtype,\wtype'\in\cB_\Phi$
and every lift $\tilde x\in\cR$ of $x\in\cR_r$,
\begin{equation}\label{eq:congr}
 \left|\frac{m_{\wtype,c,r}(x)}{\wh\chi_\wtype(\tilde x)}
 -\frac{m_{\wtype',c,r}(x)}{\wh\chi_{\wtype'}(\tilde x)}
 \right|_p\le C p^{-r}.
\end{equation}
The constant $C$ may depend on $c$ but is independent of
$r,x,\tilde x,\wtype$ and $\wtype'$.
\end{proposition}

\begin{proof}
Substitution of \eqref{eq:global} into \eqref{eq:masses} gives
\eqref{eq:moments}. Its right hand side is unchanged when $\rho$
is inflated to $\cR_{r+1}$, so Fourier inversion on $\cR_r$
gives compatibility.

At level $K_{r_0}$ the finite cellular complexes of the Borel--Serre
compactification compute cohomology, relative to the boundary for
compact supports \cite{BS}. Since inverting $p$ is exact, a single power of $p$
puts all $B_i$ in the image of
\[
 H^{b_n}(X_{r_0},\mathscr L_\mu)
 \otimes_{\cO_{\Cp}} H_c^{b_n}(X_{r_0},\mathscr L_\nu).
\]
Only finitely many $f_{i,g_l}$ occur and $f_{i,g_lu}=f_{i,g_l}$.
A second power of $p$ thus makes all these functions integral,
and hence also the classes \eqref{jet:mother} by linearity.
We denote the product of the two powers by $p^{b_*}$.

On the component $Y$ represented by $g=g_lu$, we apply
$\cup\circ\bigl((\tau_1\circ q)^*\otimes(\tau_2\circ q)^*\bigr)$
to the integral lifts of the scaled $B_i$. The upper arrow
of \eqref{eq:diagram} then gives an integral lift
\[
 a_Y\in H_c^{m_Y}(Y,\mathscr M_r)
 \quad\text{of}\quad
 p^{b_*}\sum_i (q^*B_{i,r})|_Y\cup
              \mathscr K_{A_{g_l}}(f_{i,g_l})|_{\Gamma_g}.
\]
We use the same $a_Y$ for every $\wtype$.
By \eqref{eq:unit} and \eqref{eq:onecomponent},
\[
 p^{b_*}m_{\wtype,c,r}(x)
 =\vol(K^p)\alpha_\Pi^{r_0-r}
  \sum_{Y\subset Y_r(x)}
  \left\langle\ell_{\wtype,r,g,*}a_Y,[Y]\right\rangle.
\]
Evaluation on $[Y]$ preserves integrality. Since $\alpha_\Pi$ is a unit
and $\vol(K^p)$ is fixed, Lemma~\ref{lem:divided} and the ultrametric
inequality give \eqref{eq:bound}. For ordinary $\Phi$ we use the same
lift $\tilde x$ of $x$ on all $Y\subset Y_r(x)$. Applying
\eqref{eq:divided} to $a_Y$ and summing gives \eqref{eq:congr}.

Suppose now that $\Phi$ is non-ordinary. Fix $v\mid p$ with both
$\Phi_v$ and $\bar\Phi_v$ nonempty. Put $s=\lceil r/2\rceil$ and
assume $s\ge r_0$, absorbing the remaining levels into $C$.
Enlarge $K_r$ to $K'_r=K_rD_s$, where
\[
 D_s=\{\diag(1+y,(1+y)^{-1},1,\ldots,1):y\in p^s\cO_v\}
\]
is supported at $v$. It normalizes $K_r$ and has determinant one.
For $\Gamma'_g=\Gamma_g(K'_r)$, conjugation by $g^{-1}$ induces
$\Gamma'_g/\Gamma_g\simeq D_s/(D_s\cap K_r)$ since each
$g\delta K_rg^{-1}$ with $\delta\in D_s$ meets $\mathrm{SL}_n(L)$ by strong
approximation. Thus $Y\to Y'=\Gamma'_g\backslash\mathscr H^1$
is a finite orientation-preserving covering. Since $K'_r$ and
$s_m^{-1}K'_rs_m$ lie in $K_{r_0}$ for $m=1,2$, the action on $M_r$
extends to $\Gamma'_g$ and the maps $\tau_m\circ q$ on $Y$ factor
through proper maps on $Y'$. The same integral lifts of the two
automorphic classes, together with the restriction of \eqref{jet:mother}
to $\Gamma'_g$, give a class $a_{Y'}$ pulling back to $a_Y$.

For fixed $\wtype,r,g=g_lu$ and any $t\in T$ put
\[
 P_t=\rho_\eta^\vee(u^{-1})\circ\operatorname{can}_\wtype
          \circ\pr_{u\cdot t,r,\wtype}:
          \mathscr L_{A,\cO_{\Cp}}\longrightarrow F_\eta^\vee.
\]
Define $\ell_t:M_r\to\Cp$ by replacing $P_{\wtype,r}$ with $P_t$ in
\eqref{eq:actual}. Thus $P_z=P_{\wtype,r}$ and $\ell_z=\ell_{\wtype,r,g}$.
Since $\det K'_r=\det K_r$, $\Gamma'_g$ fixes $q_{\wtype,g}\,1$.
For $\gamma\in\Gamma'_g$ we again write $u_\gamma=u^{-1}\gamma_pu$.
By \eqref{jet:proj} and the invariance of $\cP_\wtype$ we have
\[
 P_t(\gamma F)=\rho_\eta^\vee(u_\gamma)P_{u_\gamma^{-1}\cdot t}(F),
 \qquad
 \ell_t\circ\gamma=\ell_{u_\gamma^{-1}\cdot t}.
\]
Lifting each oriented simplex of a locally finite fundamental cycle
of $Y'$ once on each sheet gives
\[
 \langle\ell_{z,*}a_Y,[Y]\rangle
 =\langle \ell'_*a_{Y'},[Y']\rangle,\qquad
 \ell'=\sum_{\gamma\in\Gamma_g\backslash\Gamma'_g}\ell_z\circ\gamma
   =\sum_{\delta\in D_s/(D_s\cap K_r)}\ell_{\delta\cdot z}.
\]
Here $\ell'$ is $\Gamma'_g$-invariant, and the last equality uses
inversion on $D_s/(D_s\cap K_r)$. Let $\xi=u\cdot\xi_0$, where
$\xi_0\in T$ is supported at $v$ with entries $(1,-1,0,\ldots,0)$.
Since $2s\ge r$, we have $(1+y)^{-1}\equiv1-y\bmod p^r$ for $y\in p^s\cO_v$.
Thus the indices $u\cdot(\delta\cdot z)$ run modulo $p^rT$ through
$u\cdot z+y\xi$ for $y\in p^s\cO_v/p^r\cO_v$.
For $v\notin S$, \eqref{jet:mark} uses right multiplication by
$\delta^{-1}$, so we reindex by $y\mapsto-y$.

The primitive vector $\xi_v$ extends to an $\cO_v$-basis of the
$v$-component of $T$. The dual basis change acts integrally on the
corresponding $p$-divisible group by the tensor construction in
Lemma~\ref{jet:connected}. Thus $C_r=G[p^r]\times C'_r$ over $R$,
where the first coordinate group $G$ has height $d_v$ and
$\dim G=|\Phi_v|$ for $v\in S$, $\dim G=|\bar\Phi_v|$ otherwise.
Put $H=G[p^s]\times C'_r$ and $B_H=H^0(H,\cO_H)$.
We now apply character orthogonality as in \eqref{jet:refinement},
varying only the first coordinate. By \eqref{jet:exponential} and trace
duality between $\cO_v$ and
$\mathfrak D_v^{-1}$, the sum of $e_{y\xi,r}^{-1}$ over $y$ on
the geometric generic fiber is $p^{(r-s)d_v}$ on $H$ and zero elsewhere.
Hence \eqref{jet:proj} gives
\[
 \sum_{y\in p^s\cO_v/p^r\cO_v}\pr_{u\cdot z+y\xi,r,\wtype}(F)
 =p^{-rh_S+(r-s)d_v}\Tr_{B_H/R}
 \left(\left.(e_{u\cdot z,r}^{-1}J_{\wtype,r}(F))\right|_H\right).
\]
The prefactor is the reciprocal of $\rank_R B_H$.
The integrality in \eqref{jet:integral} persists on restriction to $H$,
and the trace calculation of Proposition~\ref{jet:bound} applied to
$G[p^s]$ and $C'_r$ gives $\Tr_{B_H/R}(B_H)=p^{rg_S-(r-s)\dim G}R$.
Thus the bound for $\ell'$ on $M_r$ gains
$(r-s)(d_v-\dim G)\ge\lfloor r/2\rfloor$ powers of $p$ over that for
$\ell_z$ in Lemma~\ref{lem:divided}. Evaluating on $[Y']$ and summing
over $Y$ proves the asserted improvement.
\end{proof}

\section{Removal of the auxiliary factors and interpolation}
\label{sec:dist}

In this section, we remove the auxiliary factors $J_c$ and interpolate the different
infinity types by a single distribution. For ordinary $\Phi$ the
congruences of Proposition~\ref{prop:masses} give a bounded measure.

Put $U_r=\ker(\cR\to\cR_r)$ and write $xU_r$ for the fiber of $x\in\cR_r$.
Proposition~\ref{prop:masses} defines a functional
$m_{\wtype,c}(\bfone_{xU_r})=m_{\wtype,c,r}(x)$ on locally constant
$\Cp$-valued functions. For finite characters $\rho$ of $\cR$,
\eqref{eq:moments} reads, with $J_c$ from \eqref{eq:Jc},
\begin{equation}\label{dist:spec}
 m_{\wtype,c}(\rho)=
 (\wh\chi_\wtype\rho)(J_c)\,\mathscr V(\chi_\wtype\rho).
\end{equation}
For now the right hand side denotes $D_\wtype P_p(\eta_\wtype)\iotaP(j_c(\chi)V_\C(\chi))$
with $\chi=\chi_\wtype\rho$. We divide out $J_c$ in the algebra of bounded measures
for ordinary $\Phi$ and on finite quotients in general.

\subsection{Choice of auxiliary id\`eles}
For sufficiently large $r_1$ we have
\begin{equation}\label{dist:charts}
 \Gamma_0:=U_{r_1}\simeq\Zp^e,\qquad
 U_{r_1+l}=\Gamma_0^{p^l}\quad(l\geq0),\qquad e\geq d+1.
\end{equation}
Indeed the ray class sequence identifies $U_r$ with $1+p^r\cO_{L,p}$
modulo the closure of the global units congruent to $1$ modulo $\mathfrak f p^r$.
For $r\ge2$ logarithms identify the numerator with $p^r\cO_{L,p}$
of rank $2d$ and the denominator has rank at most $d-1$ by the
unit theorem. Hence $U_{r+l}=U_r^{p^l}$ is torsion-free for large $l$.
We choose $r_1\ge\max(r_0+1,2)$ satisfying \eqref{dist:charts} so that
$\omega_{\Pi,f}$ and all $\chi_{\wtype,f}$ are trivial on $1+p^{r_1}\cO_{L,p}$
and all $\wh\chi_\wtype^{\pm1}$ are analytic on cosets of $\Gamma_0$.

For $m=0,n$ put
\[
 A_{c,\wtype,m}=
 \iotaP\bigl(|c|_f^m\eta_{\wtype,f}(c)^{-1}\bigr).
\]
As $c_p=1$, we have
\begin{equation}\label{dist:twist}
 (\wh\chi_\wtype\rho)(J_c)
 =\prod_{m\in\{0,n\}}\bigl(1-A_{c,\wtype,m}\rho(c)^{-n}\bigr).
\end{equation}

\begin{lemma}\label{dist:aux}
There exist id\`eles $c_1,\ldots,c_e$ as in \eqref{eq:smooth} whose
classes form a $\Zp$-basis of $\Gamma_0$ and which satisfy
\[
 A_{c_i,\wtype,m}\in 1+p^2 \cO_{\Cp},\qquad
 \log A_{c_i,\wtype,m}\ne0
\]
for $1\le i\le e$, $\wtype\in\cB_\Phi$ and $m\in\{0,n\}$.
\end{lemma}

\begin{proof}
Let $F$ consist of the finite places excluded in \eqref{eq:smooth}
and those dividing the conductor of $\omega_{\Pi,f}$ or of some
$\chi_{\wtype,f}$. For $u\in\cO_L$ with $u_p\in1+p^{r_1}\cO_{L,p}$
and $u$ sufficiently close to $1$ elsewhere in $F$, we set $c=1$ on $F$ and $c=u$ elsewhere. Then $c$ and $u_p^{-1}$ represent
the same class in $\Gamma_0$, and
$|c|_f=\Nm_{L/\Q}(u)^{-1}$. For $\eta=\eta_\wtype$ the principal
id\`ele relation gives
\[
 A_{c,\wtype,m}=\prod_{\iota\in\Emb_L}
    \iota_p(u)^{\eta_\iota-m}\in1+p^2\cO_{\Cp}.
\]
Thus $\log A_{c,\wtype,m}$ is the value at $\log u_p$ of the form
$\sum_\iota(\eta_\iota-m)\iota_p$ on $L_p$, nonzero by independence
of the embeddings and $\eta_\phi\ge n$, $\eta_{\bar\phi}\le0$.

Each vector of a fixed basis of $\Gamma_0/\Gamma_0^p$ has a nonempty
open preimage under $1+p^{r_1}\cO_{L,p}\to\Gamma_0/\Gamma_0^p$,
$x\mapsto[x^{-1}]$. In logarithmic coordinates the union of the above
kernels has empty interior. The Chinese remainder theorem therefore gives
$u\in\cO_L$ satisfying the conditions at $F$ with $u_p$ in this preimage
and $\log u_p$ outside all the kernels. The resulting classes form a
$\Zp$-basis of $\Gamma_0$ by reduction modulo $p$.
Each $c$ satisfies $|c|_f<1$, since a unit $u$ would give the trivial class.
\end{proof}

For every $i,\wtype,\rho$ we have
\begin{equation}\label{dist:nonzero}
 (\wh\chi_\wtype\rho)(J_{c_i})\in\iotaP(\QQbar^\times).
\end{equation}
Indeed, a zero in \eqref{dist:twist} would make some $A_{c_i,\wtype,m}$
torsion. Dividing the algebraic value in Proposition~\ref{prop:comparison}
by $j_{c_i}(\chi)\in\QQbar^\times$ proves algebraicity in
Theorem~\ref{thm:main}. Thus $\mathscr V(\chi)$ in \eqref{dist:spec}
is given by \eqref{eq:target}.

\subsection{The ordinary case}
Let $\Phi$ be ordinary at $p$. Then $m_{\wtype,c}$ is bounded
by \eqref{eq:bound}. For a continuous character $\alpha:\cR\to\Cp^\times$ and
bounded measures $M,M'$ on $\cR$, we write
\[
 (\alpha M)(f)=M(\alpha f),\qquad
 (M*M')(f)=\int_{\cR}\int_{\cR}f(xy)\,\od M(x)\,\od M'(y)
 \quad(f\in C(\cR,\Cp)).
\]
For a compact open $V\subset\cR$ and lifts
$\tilde x$ of $x\in\cR_r$ independent of $\wtype$, we have
\[
 \int_V\wh\chi_\wtype^{-1}\,\od m_{\wtype,c}
 =
 \lim_{r\to\infty}
 \sum_{xU_r\subset V}\wh\chi_\wtype(\tilde x)^{-1}m_{\wtype,c,r}(x).
\]
By \eqref{eq:congr} and the ultrametric inequality, the sums for
different $\wtype$ differ by at most $Cp^{-r}$. Thus
\begin{equation}\label{dist:ordinary}
 \mathscr D_c=\wh\chi_\wtype^{-1}m_{\wtype,c}
\end{equation}
is independent of $\wtype$.  
For one $\wtype$, the values of a bounded measure on all
$\wh\chi_\wtype\rho$ determine its twist by $\wh\chi_\wtype$
by finite Fourier inversion, hence the measure.

For the id\`eles $c_1,c_2$ in Lemma~\ref{dist:aux},
\eqref{dist:spec} and \eqref{dist:ordinary} give
\begin{equation}\label{dist:cross}
 J_{c_2}*\mathscr D_{c_1}=J_{c_1}*\mathscr D_{c_2}
\end{equation}
in the convolution algebra of bounded measures.
Put $\Lambda(\cR)=\cO_{\Cp}[[\cR]]$.

\begin{lemma}\label{dist:regular}
Multiplication by $J_{c_1}$ on $\Lambda(\cR)$ and by $J_{c_2}$
on $\Lambda(\cR)/J_{c_1}\Lambda(\cR)$ is injective.
\end{lemma}

\begin{proof}
Restriction to cosets makes $\Lambda(\cR)$ finite free over
$\cO_{\Cp}[[\Gamma_0]]\simeq\cO_{\Cp}[[T_1,\ldots,T_e]]$,
with $1+T_i$ the Dirac measures of the basis in Lemma~\ref{dist:aux}.
Indeed, modulo $p^m$ the ideals generated by $(1+T_i)^{p^l}-1$
for $1\le i\le e$ are cofinal with powers of the augmentation ideal.
Each coefficient of fixed degree vanishes modulo $p^m$ for large $l$,
while $T_i^{p^l}$ is divisible by $p$ in the quotient. Taking the inverse
limit over $m$ gives the asserted isomorphism.

Up to a unit, $J_{c_i}$ in this power series ring equals
\[
 ((1+T_i)^n-A_{c_i})((1+T_i)^n-|c_i|_f^n A_{c_i}).
\]
Its roots are integral since $|c_i|_f$ and
$A_{c_i}=A_{c_i,\wtype,0}\wh\chi_\wtype(c_i)^n$ are $p$-adic units.
In this domain each factor $T_1-u$ of $J_{c_1}$ is a unit if
$|u|_p=1$. Otherwise evaluation at $u$ identifies the quotient
by $T_1-u$ with the domain $\cO_{\Cp}[[T_2,\ldots,T_e]]$,
since division of $F(T_1)-F(u)$ by $T_1-u$ converges coefficientwise.
As $J_{c_2}$ remains nonzero, $J_{c_1}\mid J_{c_2}F$ implies
$J_{c_1}\mid F$ by successive cancellation, even for repeated factors.
\end{proof}

Both maps in Lemma~\ref{dist:regular} remain injective after inverting $p$.
Reducing \eqref{dist:cross} modulo $J_{c_1}$ in $\Lambda(\cR)[1/p]$
therefore gives $J_{c_1}\mid\mathscr D_{c_1}$. Thus there is a unique
bounded measure $\mathscr D$ with $J_{c_1}*\mathscr D=\mathscr D_{c_1}$. By
\eqref{dist:spec}, \eqref{dist:nonzero} and \eqref{dist:ordinary}, 
\begin{equation}\label{dist:interpol}
 \mathscr D(\wh\chi_\wtype\rho)=\mathscr V(\chi_\wtype\rho).
\end{equation}
As observed above, \eqref{dist:interpol} determines $\mathscr D$
uniquely among bounded measures.

\subsection{Division on the finite quotients}
We fix $\wtype\in\cB_\Phi$. For $c$ as in Lemma~\ref{dist:aux} and $r\ge r_0$ put
\[
 g_r=[c]^{-n}\in\Cp[\cR_r],\qquad
 A_m=A_{c,\wtype,m}\qquad(m=0,n).
\]
We use the maximum coefficient norm on $\Cp[\cR_r]$ and identify
$m_{\wtype,c,r}$ with $\sum_x m_{\wtype,c,r}(x)[x]$.
By \eqref{dist:charts} the order of $g_r$ is
$d_r=p^{\max(0,r-r_1-v_p(n))}$. For $m=0,n$ we have
\[
 (1-A_mg_r)^{-1}=\frac{\sum_{j=0}^{d_r-1}A_m^j g_r^j}{1-A_m^{d_r}},
 \qquad
 v_p(1-A_m^{d_r})=v_p(d_r)+v_p(\log A_m).
\]
This holds even for $p=2$ since $A_m\in1+p^2\cO_{\Cp}$ and $\log A_m\ne0$.
Put
\begin{equation}\label{dist:quotients}
 m_{\wtype,r}=\bigl((1-A_0g_r)(1-A_ng_r)\bigr)^{-1}m_{\wtype,c,r}.
\end{equation}
By \eqref{dist:spec} and \eqref{dist:twist},
$\rho(m_{\wtype,r})=\mathscr V(\chi_\wtype\rho)$ for $\rho\in\wh{\cR_r}$.
Thus Fourier inversion gives independence of $c$ and compatibility in $r$.
Projection to $r<r_0$ completes the family. We write $m_\wtype$
for the resulting functional on locally constant functions, with
$m_\wtype(xU_r):=m_\wtype(\bfone_{xU_r})$ the coefficient of $[x]$.

We now assume that $\Phi$ is non-ordinary. Since $A_n=|c|_f^n A_0\ne A_0$,
partial fractions and the stronger bound in Proposition~\ref{prop:masses} give
$\|m_{\wtype,r}\|\ll p^{r(\delta_\wtype+1)-\lfloor r/2\rfloor}
\ll p^{r(\delta_\wtype+1/2)}$.
For $r>r_1+v_p(n)$ we have $d_{r-1}=d_r/p$. For $m=0,n$ the element
\[
 \frac{g_r^{d_{r-1}}-1}{1-A_mg_r}
 =\frac{A_m^{-d_{r-1}}-1}{1-A_mg_r}
   -A_m^{-d_{r-1}}\sum_{j=0}^{d_{r-1}-1}(A_mg_r)^j
\]
has norm at most $p$ since $|A_m^{-d_{r-1}}-1|_p=p|1-A_m^{d_r}|_p$.
Since $nd_{r-1}=(n/p^{v_p(n)})p^{r-1-r_1}$ with $n/p^{v_p(n)}\in\Zp^\times$,
the classes of $c^{-nd_{r-1}}$ as $c$ varies generate
$\ker(\cR_r\to\cR_{r-1})$ by \eqref{dist:charts}.
Hence partial fractions and translation invariance of the norm give
$\|([h]-1)m_{\wtype,r}\|\ll p^{r\delta_\wtype}$ for every $h$ in this kernel.

For $x\in\cR$ put $F_r(x)=p^{er}m_\wtype(xU_r)$. Summing over the
$p^e$ lifts of $xU_{r-1}$ and using compatibility, we obtain
\[
 |p^e m_\wtype(xU_r)-m_\wtype(xU_{r-1})|_p\ll p^{r\delta_\wtype},
 \qquad
 \|F_r-F_{r-1}\|_\infty\ll p^{r(\delta_\wtype-e)}.
\]
If $\delta_\wtype\ge e$, we sum from a fixed level up to $r$.
Otherwise $\delta_\wtype\le e-1$ by \eqref{jet:hg} and \eqref{jet:m},
so the initial bound gives $\|F_r\|_\infty\ll p^{-r/2}$ and we sum
from $r$ to infinity. In either case the ultrametric inequality gives
$\|F_r\|_\infty\ll p^{r(\delta_\wtype-e)}$.
Together with the ordinary case this yields
\begin{equation}\label{dist:bounds}
 m_\wtype(\rho)=\mathscr V(\chi_\wtype\rho),\qquad
 |m_\wtype(xU_r)|_p\ll p^{r\delta_\wtype}.
\end{equation}

\subsection{Extension to locally analytic functions}
We use \eqref{dist:charts} to identify each coset of $\Gamma_0$ with $\Zp^e$, and we call $a+p^l\Zp^e$ a ball of depth $l\ge0$.
If $f:\cR\to\Cp$ is given on each such ball by a restricted power
series in $(x-a)/p^l$, let $\|f\|_l$ be the maximum of the Gauss norms. The space
of locally $\Qp$-analytic functions on $\cR$ carries the
inductive limit topology of these Banach spaces.

For the use of local Taylor polynomials in the construction of
Banach bases, see Colmez \cite[Th\'eor\`eme~I.5.14]{Colmez}
and De Ieso \cite[Th\'eor\`eme~3.11]{DeIeso}.

\begin{lemma}\label{dist:ext}
Fix an integer $h_0\ge0$. Let $m$ be a finitely additive $\Cp$-valued
function on compact open subsets of $\cR$ with $|m(B)|_p\le Cp^{lh_0}$
for balls $B$ of depth $l$ and a constant $C$. Then it extends to a distribution $\mathscr D_m$ on $\cR$ such that
\[
 \mathscr D_m(\bfone_B)=m(B),\qquad
 |\mathscr D_m(f)|_p\le C' p^{lh_0}\|f\|_l
\]
with a constant $C'$ independent of $l$. 
\end{lemma}

\begin{proof}
We sum over cosets of $\Gamma_0$, identifying each with $\Zp^e$.
For a ball $B$ of depth $s$ let $a_B$ be its unique point in
$\{0,\ldots,p^s-1\}^e$ and $T_{a_B}f$ the Taylor polynomial of $f$
at $a_B$ of total degree at most $h_0$. On each coset we set
\[
 \mathscr D_m(f)=m(\Zp^e)f(0)+
 \sum_{s\ge0}\sum_{B'\subset B} m(B')
 \bigl(f(a_{B'})-(T_{a_B}f)(a_{B'})\bigr),
\]
where $B',B$ have depths $s+1,s$, respectively. If $f$ is constant on
balls of depth $l$, then $T_{a_B}f=f(a_B)$ and the terms with $s\ge l$
vanish. By finite additivity the sum telescopes to $\sum_B m(B)f(a_B)$
over balls of depth $l$, as required.

If $f$ is analytic on balls of depth $l$, recentring its restricted
power series at $a_B$ bounds the coefficient of $(x-a_B)^\alpha$
by $p^{l|\alpha|}\|f\|_l$.
Since $|a_{B'}-a_B|_p\le p^{-s}$, we obtain
\[
 |f(a_{B'})-(T_{a_B}f)(a_{B'})|_p
 \le \|f\|_l
 \begin{cases}
 p^{(l-s)h_0},&s<l,\\
 p^{-(s-l)(h_0+1)},&s\ge l,
 \end{cases}
\]
by bounding the two terms separately for $s<l$ and the Taylor
remainder for $s\ge l$. Since $|m(B')|_p\le Cp^{(s+1)h_0}$,
each summand is bounded by $Cp^{(l+1)h_0-\max(s-l,0)}\|f\|_l$.
This proves convergence and the bound with $C'=Cp^{h_0}$.
As Taylor coefficients are limits of difference quotients, the construction
preserves complete fields of definition.
\end{proof}

\subsection{Construction of the interpolating distribution}\label{dist:la}
For ordinary $\Phi$, \eqref{dist:interpol} is the interpolation
identity of Theorem~\ref{thm:main}. For non-ordinary $\Phi$ put
\[
 h_0=\delta_{\max},\qquad
 q=\#\cB_\Phi-1 .
\]
Lemma~\ref{dist:ext} extends each $m_\wtype$ to $\mathscr D_{m_\wtype}$
by \eqref{dist:bounds}, with the shift $r_1$ absorbed into the constant.

Since smooth characters have zero differential, the pullbacks of
$\od\log\wh\chi_\wtype$ along $L_p\to\Lie\cR$ induced by local units are
\[
 L_p\to\Cp,\qquad
 z\mapsto \sum_{\iota\in \Emb_L}k_\iota\iota_p(z).
\]
These forms are distinct by independence of embeddings. Outside the
finitely many kernels of their pairwise differences, any $z\in L_p$
maps to $v\in\Lie\cR$ with distinct $\lambda_\wtype=\od\log\wh\chi_\wtype(v)$.
For locally analytic $f:\cR\to\Cp$ we define
\[
 \partial_v f(x)=
 \left.\frac{\od}{\od t}f(x\exp(tv))\right|_{t=0},
\]
with $x\in\cR$ and $t\in\Qp$ near zero. To separate the types we put
\[
 P_\wtype(T)=
 \prod_{\wtype'\ne\wtype}
 \frac{T-\lambda_{\wtype'}}{\lambda_\wtype-\lambda_{\wtype'}},
 \qquad
 \mathscr D(f)=\sum_{\wtype\in\cB_\Phi}
 \mathscr D_{m_\wtype}\bigl(\wh\chi_\wtype^{-1}
               P_\wtype(\partial_v)f\bigr).
\]
Then $P_\wtype(\partial_v)(\wh\chi_{\wtype'}\rho)
=\delta_{\wtype,\wtype'}\wh\chi_{\wtype'}\rho$.
By \eqref{dist:bounds} we thus have
$\mathscr D(\wh\chi_\wtype\rho)=\mathscr V(\chi_\wtype\rho)$.

On balls of depth $l$, $\partial_v$ has operator norm at most
$C_vp^l$ and multiplication by $\wh\chi_\wtype^{-1}$ is uniformly
bounded by the choice of $\Gamma_0$. Hence
\[
 |\mathscr D(f)|_p\le C''p^{l(h_0+q)}\|f\|_l .
\]
On each coset the binomial polynomials of Section~\ref{intro:interpolation}
satisfy $\|\binom{x}{\bm m}\|_l\le1$
if $p^l\ge 1+|\bm m|$.  This follows by expanding at the
centre with Vandermonde's formula and using
\[
 \binom{z}{j}=(-1)^{j-1}\frac zj\prod_{i=1}^{j-1}(1-z/i),
 \qquad |z|_p\le p^{-l},\ 1\leq j\le p^l.
\]
Taking the least such $l$ gives
$|\mathscr D(\binom{x}{\bm m})|_p\ll(1+|\bm m|)^{h_0+q}$.
For any other open subgroup isomorphic to $\Zp^e$, the coordinates
on cosets of the intersection differ by an affine map over $\Qp$.
Thus for fixed sufficiently large $c_0$, each original ball of depth
$l+c_0$ lies in such a coset and maps into a ball of depth $l$.
The same estimate follows by replacing $l$ by $l+c_0$ in the norm bound.
This proves interpolation in Theorem~\ref{thm:main} with order at most
$h_0+\#\cB_\Phi-1$. For the field of
definition see Section~\ref{sec:field}.

\section{Fields of definition for the interpolation formula}\label{sec:field}

In this section, we compute the Galois action on the finite level classes and on the
ordinary measure. For non-ordinary $\Phi$ we characterize the fields
over which the interpolation formula can be realized.

We fix the periods and local factors in \eqref{eq:target} and use
the conventions of Section~\ref{intro:interpolation}.
For a complete subfield $\Qp\subset F\subset\Cp$, let $\overline F$
be its algebraic closure in $\Cp$. Restriction to $\overline{\Qp}$
and continuous extension identify $\Gal(\overline F/F)$ with $G_F$.
By Ax--Sen--Tate \cite[p.~417]{Ax70}, $\Cp^{G_F}=F$.

\subsection{Galois action on the finite level classes}

For $c=c_1$ of Lemma~\ref{dist:aux} we choose a finite extension $E/\Qp$
over which $B$ has good reduction, all $A_{g_l}[M]$ are split and the
$\cO_K$-action, a polarization and the differentials of Section~\ref{sec:levels}
are defined. We require $B_i$ and $\cP_\wtype$ to be defined over $E$
in the given $\QQbar$-structures and $E$ to contain all $\iota_p(L)$,
the values of $\iotaP f_{i,g_l}$ and $\wh\chi_\wtype$, and the scalars
$\iotaP\lambda_\Pi$ and $A_{c,\wtype,m}$ for all $\wtype\in\cB_\Phi$ and $m=0,n$.
Indeed, the image of the local units at $p$ has finite index in $\cR$,
and on them the avatars involve only local embeddings and finitely
many roots of unity. Thus $E$ can be chosen independently of $r$
and also contains the values of $\iotaP\chi_{\wtype,f}$.

Write $\epsilon_p:G_E\to\Zp^\times$ for the cyclotomic character.
By Betti comparison on torsion (Section~\ref{sec:levels}), $T_pB$
is free of rank one over $\cO_K\otimes\Zp$, with character
$r_B:G_E\to(\cO_K\otimes\Zp)^\times$. The Weil pairing gives
$\epsilon_p r_B^{-1}$ on $T_pB^\vee$ for the dual $\cO_K$-action.
For $v\mid p$ put $w=v|_K$ and let $r_{B,w}$ be the $w$-component.
For $\sigma\in G_E$ define $u(\sigma)\in\cO_{L,p}^\times$ and $t(\sigma)\in\cR$ by
\begin{equation}\label{field:u}
 u_v(\sigma)=r_{B,w}(\sigma)\epsilon_p(\sigma)^{-\bfone_S(v)}
 \quad(v\mid p),\qquad
 t(\sigma)=\text{the class of } u(\sigma)^n.
\end{equation}
Extend $u(\sigma)$ by $1$ away from $p$. For an algebraic Hecke
character $\alpha$ put $\alpha_{\rm alg}(u)=\prod_\iota\iota_p(u)^{\alpha_\iota}$
on $\cO_{L,p}^\times$. View $r_B$ as taking values in this group.
For $\eta=\eta_\wtype$ define
\[
 c_\wtype(\sigma)=\epsilon_p(\sigma)^{-\sum_{\phi\in\Phi}\eta_\phi}
                      \eta_{\rm alg}(r_B(\sigma)).
\]
By continuity we may enlarge $E$ so that
\[
 u(G_E)\subset 1+p^{r_0+2}\cO_{L,p},\qquad
 t(G_E)\subset\Gamma_0,
\]
with $\Gamma_0$ as in \eqref{dist:charts}.

Let $G_E$ act coefficientwise on group algebras
and measures. We use \eqref{dist:quotients} for every $\Phi$.
For ordinary $\Phi$, Fourier inversion identifies $m_{\wtype,r}$
with the pushforward of $\wh\chi_\wtype\mathscr D$ to $\cR_r$.

\begin{proposition}\label{field:action}
For $\sigma\in G_E$ and $\wtype\in\cB_\Phi$ one has
\begin{align}
 \sigma\bigl(\iotaP A_{\wtype,c,r}(x)\bigr)
  &=\iotaP A_{\wtype,c,r}(x t(\sigma)^{-1}),\label{field:cap}\\
 \sigma m_{\wtype,r}
  &=c_\wtype(\sigma)\,[t(\sigma)]\,m_{\wtype,r}.
                                                   \label{field:group}
\end{align}
In \eqref{field:cap} we take $r\geq r_0$ and $x\in\cR_r$ as in
Section~\ref{sec:cap}, and \eqref{field:group} holds for all $r\ge1$.
For every $\Phi$ we have
\[
\frac{\sigma(P_p(\eta_\wtype))}{P_p(\eta_\wtype)}=c_\wtype(\sigma).
\]
If $\Phi$ is ordinary, then
\begin{equation}\label{field:measure}
 \frac{\sigma(P_p(\eta_\wtype))}{P_p(\eta_\wtype)}
   =\eta_{\wtype,{\rm alg}}(u(\sigma)),\qquad
 \sigma\mathscr D=\omega_{\Pi,{\rm alg}}(u(\sigma))\,[t(\sigma)]*\mathscr D .
\end{equation}
\end{proposition}
\begin{proof}
For $z\in T$ and $P\in C_r(\Cp)$, the action
$(\sigma e_{z,r})(P)=\sigma(e_{z,r}(\sigma^{-1}P))$
contributes $\epsilon_p(\sigma)$ on roots of unity in
\eqref{jet:exponential}. The inverse action on the argument
contributes $r_{B,w}^{-1}$ for $v\in S$ and
$r_{B,w}/\epsilon_p$ otherwise. Thus
\[
 \sigma e_{z,r}=e_{u(\sigma)^{-1}\cdot z,r},
\]
since for $v\mid p$ outside $S$ a scalar acts on
$z_v\in\cO_v^{1\times n}$ by its inverse in \eqref{jet:mark}.

For $g=g_l v_0$ with $v_0\in K_{r_0,p}$ put $A=A_{g_l}$,
$v'_0=v_0(u(\sigma)^{-1}I_n)$ and $g'=g_l v'_0$.
The lattices, residue functions and groups $\Gamma_g(K_r)$ are unchanged.
By centrality, $\sigma e^{(v_0)}_{z,r}=e^{(v'_0)}_{z,r}$.
Since \eqref{jet:mother}, \eqref{jet:eval} and the trace of $B_r[1/p]$
are defined over $E$, \eqref{jet:proj} gives, for $F\in\mathscr L_A\otimes_R\Cp$,
\[
 \sigma\bigl(\pr^{(v_0)}_{z,r,\wtype}(F)\bigr)
   =\pr^{(v'_0)}_{z,r,\wtype}(\sigma F).
\]
For $z$ as in Section~\ref{cap:classes}, applying this identity to
$\mathscr K_A(f_{i,g_l})|_{\Gamma_g}$ and using that
$\operatorname{can}_\wtype$ is defined over $E$ gives
\[
 \sigma\bigl(\iotaP E_{i,\wtype,r,g}\bigr)=\iotaP E_{i,\wtype,r,g'} .
\]
On $Y_r$, right translation by $u(\sigma)^{-1}I_n\in K_{r_0}$ leaves
both composites $\tau_m\circ q$ unchanged by centrality and \eqref{eq:maps}.
Thus it preserves $q^*B_{i,r}$. It also preserves $s_\wtype$ by the choice of $r_0$.
It acts identically at infinity and sends $Y_r(x)$ onto $Y_r(x t(\sigma)^{-1})$.
This proves \eqref{field:cap} by \eqref{eq:cap}.

By Section~\ref{jet:ordinary}, $\sigma$ sends $D_U(l)$ to
$D_{U^\sigma}(\epsilon_p(\sigma)\,l\circ\sigma_T^{-1})$.
Since $\sigma$ fixes the differentials and embeddings, the characters
$r_B$ and $\epsilon_p r_B^{-1}$ on the Tate modules give
\[
 \frac{\sigma\Omega_{p,\phi}}{\Omega_{p,\phi}}
    =\frac{\phi_p(r_B(\sigma))}{\epsilon_p(\sigma)},\qquad
 \frac{\sigma\Omega^\vee_{p,\bar\phi}}{\Omega^\vee_{p,\bar\phi}}
    =\bar\phi_p(r_B(\sigma))^{-1}.
\]
Taking the product in \eqref{eq:pperiods} gives $c_\wtype(\sigma)$.
Now \eqref{field:group} follows from \eqref{field:cap} and
\eqref{eq:masses} since the inverse in \eqref{dist:quotients}
has coefficients in $E$. For $r<r_0$ use projection.

For ordinary $\Phi$, \eqref{field:u} gives
$c_\wtype(\sigma)=\eta_{\wtype,{\rm alg}}(u(\sigma))$.
Also $\wh\chi_\wtype(t(\sigma))=\chi_{\wtype,{\rm alg}}(u(\sigma))^n$.
Translation and twisting satisfy
\[
 [t(\sigma)]*(\wh\chi_\wtype\mathscr D)
 =\wh\chi_\wtype(t(\sigma))^{-1}\wh\chi_\wtype
        \cdot\bigl([t(\sigma)]*\mathscr D\bigr).
\]
As $\sigma$ fixes $\wh\chi_\wtype$ and
$\eta_\wtype=\omega_\Pi\chi_\wtype^n$, the limit of
\eqref{field:group} gives the second equality.
\end{proof}

\begin{lemma}\label{field:infinite}
The subgroup $H_p=t(G_E)$ of $\Gamma_0$ is infinite.
If $\Phi$ is ordinary it is procyclic and unramified, in the
sense that $t$ is trivial on inertia. For every $\Phi$, all
$P_p(\eta_\wtype)$ and all nonzero $\mathscr V(\chi)$
are transcendental over $\Qp$.
\end{lemma}
\begin{proof}
We show that $t$ and all the $c_\wtype$ have infinite image.
Consider the character
\[
 R_\Phi(u)=\prod_{\phi\in\Phi}
       \frac{\phi_p(u)}{\bar\phi_p(u)},
 \qquad u\in\cO_{L,p}^\times.
\]
It factors through $\Nm_{L_p/K_p}$, where $K_p=K\otimes_\Q\Qp$, and has finite image on the closure
of $\cO_L^\times$, since a unit of $K$ divided by its conjugate
is a root of unity by Kronecker's theorem.
By the ray class sequence this closure contains the kernel of
$\cO_{L,p}^\times\to\cR$. Thus finiteness of $t(G_E)$ would imply
finite image of $(R_\Phi\circ u)^n$, hence of $R_\Phi\circ u$.

For ordinary $\Phi$, the $w$-component of $B^\vee[p^\infty]$
is \'etale for $w$ of type $\Psi$, as is that of $B[p^\infty]$
for $w$ of conjugate type. Hence $u$ is unramified. Let
$\varphi\in G_E$ lift arithmetic Frobenius and $q_E$ be the residue
cardinality of $E$. For $\phi\in\Phi$ the numbers
\begin{equation}\label{field:weil}
 \phi_p(u(\varphi))^{-1},\qquad \bar\phi_p(u(\varphi))
\end{equation}
are Frobenius eigenvalues on these \'etale Tate modules.
Reduction identifies the \'etale torsion with that of the special
fiber, where Frobenius satisfies its characteristic polynomial by
Cayley--Hamilton and faithfulness of any prime-to-$p$ Tate module.
Thus \eqref{field:weil} gives algebraic numbers of absolute value
$q_E^{1/2}$ at every complex embedding by Weil's theorem
\cite[Chap.~II, Theorem~1.1]{MilAV}. Hence $R_\Phi(u(\varphi))$ has
absolute value $q_E^{-d}$ and $t(\varphi)$ generates $H_p$ topologically.
Likewise, by \eqref{field:measure}, $c_\wtype(\varphi)$ has absolute
value $q_E^{-\frac12\sum_{\phi\in\Phi}(\eta_\phi-\eta_{\bar\phi})}<1$
at every complex embedding, with $\eta=\eta_\wtype$.

For a non-ordinary $\Phi$ use the $K$-equivariant Hodge--Tate
decomposition \cite[Theorem~3, Corollary~2]{Tate67}
\[
 T_pB\otimes_{\Zp}\Cp\simeq
   ((\Lie B)\otimes_E\Cp(1))\oplus
   ((\Lie B^\vee)^*\otimes_E\Cp).
\]
A character of $G_E$ has weight $j$ if the corresponding twist of
$\Cp$ is isomorphic as a semilinear $G_E$-representation to
$\Cp(j)$, the twist by $\epsilon_p^j$.
For $\iota\in\Emb_L$ inducing $v\mid w$, the $\iota|_K$-line
occurs in the first summand exactly when $\iota\in\Phi$.
Hence $\iota_p\circ r_B$ has weight $\bfone_\Phi(\iota)$.
By \eqref{field:u} the weight of $R_\Phi\circ u$ is
\[
 d-\sum_{v\in S}\bigl(|\Phi_v|-|\bar\Phi_v|\bigr)
 =\sum_{\substack{v\mid p\\v\notin S}}|\Phi_v|
   +\sum_{v\in S}|\bar\Phi_v|>0 .
\]
Indeed, some $v$ meets both types. Since $G_{\Qp}$ acts transitively
on $\Emb_{L,v}$, choose $\tau\in G_{\Qp}$ with $\tau\Phi\ne\Phi$.
In the character $\tau\circ c_\wtype$ of $G_E$, $\tau$ acts only on
the values, replacing each $\iota_p$ by $(\tau\iota)_p$. Thus for $\eta=\eta_\wtype$
\[
 \operatorname{wt}(\tau\circ c_\wtype)
 =\sum_{\iota\in\tau^{-1}\Phi}\eta_\iota-\sum_{\phi\in\Phi}\eta_\phi
 \le -n\#(\Phi\setminus\tau^{-1}\Phi)<0
\]
by \eqref{eq:inftype}. A character of nonzero weight cannot become
trivial over a finite extension by \cite[Theorem~2]{Tate67}.

In either case the orbit of $P_p(\eta_\wtype)$ under $G_E$ is
infinite by Proposition~\ref{field:action}, proving transcendence.
By \eqref{eq:target}, $\mathscr V(\chi_\wtype\rho)$ is an algebraic
multiple of this period.
\end{proof}

\subsection{The ordinary measure}

Let $\Eur$ be the completion in $\Cp$ of the unramified
$\Zp$-extension $E_\infty/E$ in $\overline{\Qp}$.

\begin{theorem}\label{field:ord}
Suppose that $\Phi$ is ordinary. The measure $\mathscr D$ is
defined over $\Eur$. If $\mathscr D\ne0$, the closed field generated
over $E$ by the values $\mathscr D(\bfone_U)$ for compact open
$U\subset\cR$ is $\Eur$, and no nonzero scalar multiple
of $\mathscr D$ is defined over a finite extension of $\Qp$.
\end{theorem}
\begin{proof}
By the proof of Lemma~\ref{field:infinite} and the choice of $E$,
$u$ is unramified with pro-$p$ image.
Thus $u$ and $t$ factor through $\Gal(E_\infty/E)\simeq\Zp$.
Since $t$ has infinite image, $\ker t=G_{\Eur}$. By
\eqref{field:measure} this group fixes $\mathscr D$, so its values
on compact opens lie in $\Cp^{G_{\Eur}}=\Eur$.

Suppose $\mathscr D\ne0$. If $\sigma\in G_E$ preserves the line
$\Cp\mathscr D$, then \eqref{field:measure} gives
\[
 [t(\sigma)]*\mathscr D\in\Cp\mathscr D.
\]
As in Lemma~\ref{dist:regular}, $\cO_{\Cp}[[\cR]][1/p]$ is finite free
over the domain $\cO_{\Cp}[[\Gamma_0]][1/p]$. Since $t(\sigma)\in\Gamma_0$
and $\mathscr D\ne0$, this forces $[t(\sigma)]\in\Cp\cdot[1]$, hence $t(\sigma)=1$.
Thus the closed field generated by the values over $E$ has
stabilizer $G_{\Eur}$ and equals $\Eur$ by Ax--Sen--Tate.
Since this stabilizer of the line is not open in $G_E$, no nonzero
multiple of $\mathscr D$ is defined over a finite extension of $\Qp$.
\end{proof}

\begin{corollary}\label{field:cyc}
Let $\Phi$ be ordinary and let $q:\cR\twoheadrightarrow \cR'$ be a continuous
quotient killing $H_p$. Then for each $\wtype$ the measure
\[
P_p(\eta_\wtype)^{-1}q_*(\wh\chi_\wtype\mathscr D)
\]
is defined over $E$. This applies to the cyclotomic quotient
$\cR\twoheadrightarrow\Gal(L(\mu_{p^\infty})/L)$ given by reciprocity.
\end{corollary}
\begin{proof}
By \eqref{field:group}, the image of $P_p(\eta_\wtype)^{-1}m_{\wtype,r}$
in $\Cp[\cR'/q(U_r)]$ is fixed by $G_E$, hence lies in
$E[\cR'/q(U_r)]$ by Ax--Sen--Tate. For the last assertion, the
determinant of $T_pB$ over $\Zp$ is $\epsilon_p^{[K:\Q]/2}$
by the alternating form of the chosen polarization over $E$.
Hence for $\sigma\in G_E$
\[
 \Nm_{L_p/\Qp}(u(\sigma))=
 \epsilon_p(\sigma)^{d-\sum_{v\in S}d_v}=1 ,
\]
where the last equality uses ordinarity of $\Phi$. The action
of local units on the cyclotomic extension factors through
this norm.
\end{proof}

\subsection{The field of definition for a non-ordinary CM type}

Suppose $\Phi$ is non-ordinary. For $\sigma\in G_{\Qp}$
use $\wh{{}^{\sigma}\chi}=\sigma\circ\wh\chi$ as in
Section~\ref{intro:interpolation}, allowing conjugate types outside
$\cB_\Phi$. For a complete field $\Qp\subset E'\subset\Cp$ let
\[
 N(E')=\#\Bigl(\bigcup_{\sigma\in G_{E'}}{}^\sigma\cB_\Phi\Bigr)
\]
count the distinct infinity types. This number is finite since $G_{E'}$ permutes $\Emb_L$.

\begin{lemma}\label{field:descent}
Let $V:\cX_\Phi\to\Cp$. For $\wtype\in\cB_\Phi$ define
$m_{\wtype,r}^V=\sum_{x\in\cR_r}m_{\wtype,r}^V(x)[x]\in\Cp[\cR_r]$
by Fourier inversion
\[
 \rho(m_{\wtype,r}^V)=V(\chi_\wtype\rho),
 \qquad \rho\in\wh{\cR_r}.
\]
Assume the maximum coefficient norm satisfies
$\|m_{\wtype,r}^V\|\le C p^{rh_0}$ for some integer $h_0\ge0$.
A distribution over $E'$ with values $V(\chi)$ at $\wh\chi$
for all $\chi\in\cX_\Phi$ exists if and only if
\begin{equation}\label{field:partial}
 \sigma V(\chi)=V({}^{\sigma}\chi)
 \quad\text{whenever }\sigma\in G_{E'},\
            \chi,{}^{\sigma}\chi\in\cX_\Phi.
\end{equation}
When this holds the distribution may be taken of order at most
$h_0+N(E')-1$.
\end{lemma}

\begin{proof}
Necessity follows from $G_{E'}$-equivariance on locally analytic
functions. Indeed, on balls of any fixed depth, piecewise
polynomials are dense in the analytic norm and are finite
$\Cp$-linear combinations of $\Qp$-valued functions.

Conversely, \eqref{field:partial} makes $V({}^{\sigma}\chi)=\sigma V(\chi)$
well defined on $G_{E'}\cdot\cX_\Phi$. For each new type $\wtype'$
choose $\chi_{\wtype'}={}^{\sigma}\chi_\wtype$ with $\sigma\in G_{E'}$,
retaining the original representatives. All characters of a given
type in this set are the finite twists of its representative.
For $\rho\in\wh{\cR_r}$,
\[
 ({}^{\sigma}\rho)(\sigma m_{\wtype,r}^V)
 =\sigma V(\chi_\wtype\rho)
 =V(\chi_{\wtype'}{}^{\sigma}\rho).
\]
Thus $m_{\wtype',r}^V=\sigma m_{\wtype,r}^V$ by Fourier inversion,
with the same bound since $\sigma$ is isometric.

Take a finite Galois extension $E''/E'$ in $\Cp$ containing
the values of the finitely many chosen avatars. The same argument for $\sigma\in G_{E''}$
gives $\sigma m_{\wtype',r}^V=m_{\wtype',r}^V$, so the coefficients
lie in $\Cp^{G_{E''}}=E''$.

The $m_{\wtype,r}^V$ are compatible by Fourier inversion. Apply
Lemma~\ref{dist:ext} and Section~\ref{dist:la} to the enlarged set.
The derivatives of the characters $\wh\chi_\wtype$ lie in $E''$, so the interpolation polynomials
have coefficients in $E''$ and degree at most $N(E')-1$.
This gives a distribution $\mathscr T$ over $E''$ of order at most
$h_0+N(E')-1$.

For $\sigma\in G_{E'}$ put $(\sigma\mathscr T)(f)=\sigma(\mathscr T(\sigma^{-1}f))$.
As above $G_{E''}$ fixes $\mathscr T$, and extension of automorphisms
gives $G_{E'}/G_{E''}=\Gal(E''/E')$. Each conjugate satisfies the same
order bound and, for $\chi$ in the enlarged set,
\[
 (\sigma\mathscr T)(\wh\chi)=\sigma V({}^{\sigma^{-1}}\chi)=V(\chi).
\]
Averaging over $\Gal(E''/E')$ preserves these values and the order
bound. On $E'$-valued functions the average is
$[E'':E']^{-1}\Tr_{E''/E'}\circ\mathscr T$, as required.
\end{proof}

We use $E_{\cB}$ and $E_\chi$ as in
Section~\ref{intro:interpolation}. For $\chi\in\cX_\Phi$
and $y\in E_\chi$ put
\begin{equation}\label{field:traces}
 M(\chi,y)=
 \sum_{\sigma\in G_{E_{\cB}}/G_{E_\chi}}
            \sigma(y)\mathscr V({}^{\sigma}\chi).
\end{equation}
Thus $E_{\mathscr V}$ is the closure in $\Cp$ of
\begin{equation}\label{field:int}
 E_{\cB}\bigl(M(\chi,y):
       \chi\in\cX_\Phi,\ y\in E_\chi\bigr).
\end{equation}

\begin{theorem}\label{field:intrinsic}
Among complete subfields of $\Cp$ containing $E_{\cB}$, the smallest
field admitting a distribution interpolating \eqref{eq:target} is
$E_{\mathscr V}$. Over this field one may take the order to be at most
$\#\cB_\Phi-1+\delta_{\max}$.

For any complete $\Qp\subset E'\subset\Cp$, an interpolating distribution
over $E'$ exists if and only if \eqref{field:partial} holds with $V=\mathscr V$.
\end{theorem}
\begin{proof}
The last assertion follows from \eqref{dist:bounds} and
Lemma~\ref{field:descent} with $h_0$ as in Section~\ref{dist:la}.
For $E'\supset E_{\cB}$ any interpolating distribution
defined over $E'$ takes the value $M(\chi,y)$ on the
$E_{\cB}$-valued locally analytic function
\[
 x\mapsto\Tr_{E_\chi/E_{\cB}}(y\wh\chi(x)).
\]
Hence $E'\supset E_{\mathscr V}$.

Conversely, let $\sigma_0\in G_{E_{\mathscr V}}$. Apply $\sigma_0$
to \eqref{field:traces} and reindex by
$\sigma\mapsto\sigma_0\sigma$. Since $\sigma_0 M(\chi,y)=M(\chi,y)$,
\[
 \sum_{\sigma\in G_{E_{\cB}}/G_{E_\chi}}
 \sigma(y)\bigl(\sigma_0\mathscr V({}^{\sigma_0^{-1}\sigma}\chi)
              -\mathscr V({}^{\sigma}\chi)\bigr)=0,
 \qquad y\in E_\chi.
\]
The embeddings of $E_\chi$ over $E_{\cB}$ are linearly
independent. The coefficient indexed by the coset of $\sigma_0$
gives $\sigma_0\mathscr V(\chi)=\mathscr V({}^{\sigma_0}\chi)$,
as required in \eqref{field:partial}. Now $N(E_{\mathscr V})=\#\cB_\Phi$,
so Lemma~\ref{field:descent} gives the stated bound.
\end{proof}

\section{Periods and descent to the rationality field}
\label{sec:rationality}

In this section, we compare CM periods with Deligne periods to prove
Theorem~\ref{thm:coefficients}. For ordinary $\Phi$ we normalize the
measure using a generator of the twisted Yager module. For non-ordinary
$\Phi$ we normalize the interpolation values individually.

We retain the notation of Section~\ref{intro:interpolation}, in particular
$E_\Pi=\Q(\Pi)_{\mathfrak p}$ and $G_\Pi=\Gal(\overline{\Qp}/E_\Pi)$.
We evaluate avatars on finite id\`eles without a conductor bound.

For $\sigma\in\Gal(\QQbar/\Q)$ write
$\epsilon_{\rm cyc}(\sigma)=(\epsilon_\ell(\sigma))_\ell\in\wh\Z^\times$
for its action on roots of unity. For an algebraic-valued local character $\alpha_v$ put
$ {}^\sigma\alpha_v=\sigma\circ\alpha_v$. For an algebraic Hecke character $\chi$
of type $\wtype$, $ {}^\sigma\chi$ has finite part $\sigma\circ\chi_f$
and exponents $k_{\sigma^{-1}\iota}$ at $\iota$.
If $\sigma\Phi=\Phi$, let $\varepsilon_\Phi(\sigma)$ be the sign
of the induced permutation of $\Phi$.

For $\sigma\in G_{\Qp}$ we use the same letter for its continuous
extension to $\Cp$ and its restriction $\iotaP^{-1}\sigma\iotaP$
to $\QQbar$. Let $\tilde{\sigma}\in\Aut(\C)$ be any extension of
this restriction. Thus $t_{\tilde{\sigma},\ell}$ in Section~\ref{sec:periods} equals
$\epsilon_\ell(\sigma)$, which for $\ell\ne p$ equals $p^{\deg\sigma}$,
where $\deg$ sends arithmetic Frobenius to $1$.
Since $(\sigma\iota)_p=\sigma\circ\iota_p$, each $\Emb_{L,v}$ for
$v\mid p$ is stable. Hence
$G_{\Pi,\Phi}:=\{\sigma\in G_\Pi:\sigma\Phi=\Phi\}$ equals $G_\Pi$
for ordinary $\Phi$. Over $\Cp$ we suppress $\iotaP$ on algebraic
local factors and differentials.

By \cite{Cl90, JLS26}, $(\Sigma_f,\Sigma'_f)$ has finite
$\Aut(\C)$-orbit with stabilizer $\Aut(\C/\Q(\Pi))$.
For $\sigma\in G_\Pi$, every $\tilde{\sigma}$ fixes $\Q(\Pi)$, so
\[
 {}^{\tilde{\sigma}}\Sigma\simeq\Sigma,\qquad
 {}^{\tilde{\sigma}}\Sigma'\simeq\Sigma',\qquad
 {}^{\sigma}\mu=\mu,\quad {}^{\sigma}\nu=\nu.
\]
For all $\sigma\in G_{\Qp}$ we have
$ {}^{\tilde{\sigma}}\chi={}^\sigma\chi$ independently of the extension, and
\begin{equation}\label{field:avatar}
 \wh{{}^{\sigma}\chi}=\sigma\wh\chi.
\end{equation}
The group $G_{\Pi,\Phi}$ preserves $\cX_\Phi$ since it preserves
conductors and permutes the embeddings in \eqref{eq:inftype}
and \eqref{eq:bal}.

For any algebraic Hecke character $\chi$ we have
\begin{equation}\label{field:characterfield}
 E_\Pi(\wh\chi)=\Q(\Pi,\chi)_{\mathfrak p},
\end{equation}
where the left side adjoins the values of $\wh\chi$. Both fields
are finite over $E_\Pi$ by Section~\ref{sec:field}, enlarging
$\mathfrak f$ to accommodate $\chi$. Either $\chi_f$ or $\wh\chi$
determines $\wtype$. Indeed, $\chi_f(a)=\prod_\iota\iota(a)^{-k_\iota}$
on the Zariski dense subgroup $L^\times$ of $\Res_{L/\Q}\Gm$,
whereas on the local units $\wh\chi$ has logarithmic differential
$\sum_\iota k_\iota\iota_p$ and the embeddings are linearly independent.
Thus $\chi_f$ and $\wh\chi$ have the same stabilizer in $G_\Pi$
by \eqref{field:avatar}, proving \eqref{field:characterfield}.

\subsection{Comparison of CM periods}\label{sec:reflex}

For any $\Phi$ and any algebraic Hecke character $\eta$ satisfying
\eqref{eq:inftype} put
\[
 \alpha=\sum_{\phi\in\Phi}\eta_\phi\,\phi,\qquad
 \beta=-\sum_{\phi\in \Phi}\eta_{\bar\phi}\,\bar\phi,\qquad
 |\alpha|=\sum_{\phi\in\Phi}\eta_\phi=D+a.
\]
In the convention of \cite[\S1.2]{Kuf} the character is $\eta_f$,
with $\eta_f(x)=x^{\beta-\alpha}$ on $L^\times$ and
$x^\alpha=\prod_{\phi\in\Phi}\phi(x)^{\eta_\phi}$. Both $\alpha,\beta$
are induced from $K$ \cite[Remark~1.2 and Definition~1.3]{Kuf}.
The reflex field $E_\Phi$ of $(K,\Psi)$ is the fixed field of
the stabilizer of $\Phi$ in $\Gal(\QQbar/\Q)$. Over $\QQbar$ the reflex norm is
\[
 r_\Phi:\Res_{E_\Phi/\Q}\Gm\longrightarrow\Res_{L/\Q}\Gm,\qquad
 \bigl(r_\Phi((z_\xi)_\xi)\bigr)_\iota
 =\prod_{\xi\in\Emb_{E_\Phi}:\,\iota\in\xi\Phi}z_\xi
 \quad(\iota\in\Emb_L).
\]
The set $\xi\Phi$ is independent of the lift of $\xi$ by definition of $E_\Phi$.
Galois equivariance gives descent to $\Q$.

For \cite[(7.23)]{JLLS} choose a CM coefficient field $T_\eta$
containing the normal closure of $K$ and the values of $\eta_f$.
These values generate a number field by ray class finiteness.
For each finite id\`ele $y$, write $y^r=xu$ with $r>0$, $x\in L^\times$
and $u$ a unit id\`ele in $\ker\eta_f$. By purity
\[
 |\coeffemb(\eta_f(y))|^{2r}
   =\Nm_{L/\Q}(x)^{-w_\eta}=|y|_f^{rw_\eta}
\]
for every embedding $\coeffemb$ of the value field.
Thus $\overline{\coeffemb(\eta_f(y))}=|y|_f^{w_\eta}/\coeffemb(\eta_f(y))$.
Since the finite id\`ele norm $|y|_f$ is rational, complex conjugation
is central on the normal closure. Adjoining the normal closure of
$K$ gives a CM field.

We use the category of CM motives in \cite[\S3]{Kuf}, generated by
Artin motives and the cohomology of potentially CM abelian varieties
under sums, tensor products, duals and direct summands, with absolute
Hodge cycles as correspondences. For rank one the Betti spaces are
lines over the coefficient field, identified after scalar extension
with the finite adelic realization. We use geometric reciprocity,
sending uniformizers to geometric Frobenius on unramified extensions.
The rank one motive of $\eta_f$ over $L$ with coefficients in $T_\eta$
is characterized by the action of the Artin symbol of $y$ on this
realization as $\eta_f(y)y^{\alpha-\beta}$, with powers given by
morphisms of tori \cite[Definition~3.2 and Theorem~3.3]{Kuf}.

Restriction to $\Q$ sums the Betti spaces over $\Emb_L$ and views
de Rham cohomology over $\Q$. The Deligne period
$c^+\in(T_\eta\otimes_\Q\C)^\times/T_\eta^\times$ is the determinant
in $T_\eta$-bases of the complex comparison from the $+1$-eigenspace
of complex conjugation on Betti cohomology to de Rham cohomology
modulo $\mathrm{Fil}^0$.
We take representatives $(c^+({}^\coeffemb\eta))_{\coeffemb:T_\eta\hookrightarrow\C}$
as in \cite[Lemma~7.4]{JLLS}. Here $ {}^\coeffemb\eta$ has finite part
$\coeffemb\circ\eta_f$ and type $\coeffemb\alpha-\coeffemb\beta$,
independent of the lift of $\coeffemb$ to $\QQbar$ since $\alpha,\beta$
come from $K$ and $T_\eta$ contains its normal closure.
For conjugates with positive exponents on precisely $\Phi$ we use
\eqref{heat:period} and \eqref{eq:pperiods}.

Put $B_0=\cO_L\otimes_{\cO_K}B$. By \eqref{eq:serre} the rational
homology groups of $B_0,B_0^\vee$ identify with $L$, with pairing
$(x,u)\mapsto 2\pi\mathrm i\Tr_{L/\Q}(xu)$. Let
$\gamma\in H^1(B_0(\C),\Q)$ and $\gamma^\vee\in H^1(B_0^\vee(\C),\Q)$
be the $L$-bases given by $\Tr_{L/\Q}$ in these coordinates.
Their $\iota$-components are $x\mapsto\iota(x)$.
We use the differentials $\omega_\phi,\omega^\vee_{\bar\phi}$ of
\eqref{eq:periods} for one copy of $L$.

For $\sigma\in\Gal(\QQbar/E_\Phi)$ choose an $L$-linear
quasi-isogeny $b_\sigma:B_0\to B_0^\sigma$ over $\QQbar$ and put
$b'_\sigma=(b_\sigma^\vee)^{-1}:B_0^\vee\to (B_0^\vee)^\sigma$.
Indeed, $\sigma\Phi=\Phi$ makes any $L$-linear isomorphism of rational
homology a Hodge isomorphism, hence a quasi-isogeny over $\C$.
It descends to $\QQbar$ since extension to $\C$ preserves the Hom groups.

We use subscripts $f$ and $f,p$ for finite adelic classes under Betti
comparison and their $p$-components. Define $\ell_\sigma\in\A_f^\times$ by
\[
 b_\sigma^* \sigma_{\rm et}(\gamma_f)=\ell_\sigma\gamma_f .
\]
Here $\sigma_{\rm et}$ transports cohomology from $B_0$ to $B_0^\sigma$
linearly over $\A_f$ for the transported $L$-action.
Define $a_{\sigma,\phi},a^\vee_{\sigma,\bar\phi}\in\QQbar^\times$ by
\[
b_\sigma^*\sigma\omega_\phi=a_{\sigma,\phi}\omega_{\sigma\phi},\quad 
(b'_\sigma)^*\sigma\omega^\vee_{\bar\phi}=a^\vee_{\sigma,\bar\phi}\omega^\vee_{\sigma\bar\phi},\quad
        \phi\in \Phi,
\]
and set
\[
 a_\sigma(\alpha,\beta)=
 \prod_{\phi\in\Phi}a_{\sigma,\phi}^{\eta_\phi}
(a^\vee_{\sigma,\bar\phi})^{-\eta_{\bar\phi}}.
\]

\begin{proposition}\label{field:reflex}
For every $\Phi$ one has
\[
 A_\infty(\eta):=P_\infty(\eta)c^+(\eta)\in\QQbar^\times.
\]
For $\sigma\in\Gal(\QQbar/E_\Phi)$ we have
\begin{equation} \label{reflex:trans}
\sigma\bigl(A_\infty(\eta)\bigr)\,a_\sigma(\alpha,\beta)
 =
 \varepsilon_\Phi(\sigma)({}^{\sigma}\eta_f)(\ell_\sigma)^{-1}
 A_\infty({}^{\sigma}\eta).
\end{equation}

Put $\mathcal P_p^+(\eta)=P_p(\eta)\iotaP A_\infty(\eta)$.
If $\Phi$ is ordinary at $p$, then for every $\sigma\in G_{\Qp}$
one has
\begin{equation}\label{reflex:action}
\begin{aligned}
 \sigma\mathcal P_p^+(\eta)
 ={}&\varepsilon_\Phi(\sigma)
       \wh{{}^{\sigma}\eta}(P_S^{-1})^{\deg\sigma}
       \prod_{v\in S}({}^{\sigma}\eta_v)(\epsilon_p(\sigma))
       \mathcal P_p^+({}^{\sigma}\eta).
\end{aligned}
\end{equation}
\end{proposition}

\begin{proof}
For $\coeffemb:T_\eta\hookrightarrow\QQbar$ let $e_\coeffemb$ be the
idempotent projecting onto the $\coeffemb$-component of
$T_\eta\otimes_\Q\QQbar=\prod_{\coeffemb}\QQbar$.
For $v$ in a $T_\eta$-space $V$ write
$v_\coeffemb=e_\coeffemb(v\otimes1)\in V\otimes_\Q\QQbar$,
with $1$ indexing the inclusion.

By reciprocity view $\varepsilon_\Phi$ as a character of the finite
id\`eles of $E_\Phi$. Let $M$ be the rank one CM motive over $E_\Phi$
with coefficients in $T_\eta$ attached to
\[
 \Xi=(\eta_f\circ r_\Phi)^{-1}
          \|\cdot\|_{E_\Phi}^{-b}\varepsilon_\Phi ,
\]
where the norm is the product of the finite absolute values.
By Blasius' period relation \cite[Proposition~5.4, Theorem~5.5]{Kuf}
there are a Betti basis $a_M$ at $E_\Phi\subset\C$ and a generator
$\varpi_M$ of the $T_\eta$-line $\mathrm{Fil}^{|\alpha|+b}$
in the de Rham realization of the restriction to $\Q$ such that
\begin{equation}\label{reflex:blasius}
 I_\infty(\varpi_{M,\coeffemb})
   =(2\pi\mathrm i)^b c^+({}^\coeffemb\eta)\,a_{M,\coeffemb}
\qquad(\coeffemb:T_\eta\hookrightarrow\C,\quad
                \coeffemb|_{E_\Phi}=\id).
\end{equation}
Here $I_\infty$ is the de Rham--Betti comparison. We take the summand
cut out by the idempotent of $E_\Phi\otimes_\Q\QQbar$ for the given
inclusion of the base field, with $e_\coeffemb$ acting on the coefficients.
By \cite[Lemma~7.4]{JLLS} we absorb a common factor in $T_\eta^\times$
into $\varpi_M$.

Over a sufficiently large finite Galois extension $F_0/\Q$
containing $T_\eta$, the normal closure of $L$ and a field of definition
of $B_0$, its action and differentials, we have a $T_\eta$-linear isomorphism
\begin{equation}\label{reflex:comparison}
 j:M_{F_0}\xrightarrow{\ \sim\ }N,\qquad
 N=h^1(B_0)^\alpha_{T_\eta}
       \otimes_{T_\eta} h^1(B_0^\vee)^\beta_{T_\eta}.
\end{equation}
In a split realization the $\coeffemb$-component of the first factor is
\[
 \bigotimes_{\iota\in \Emb_L}
   \Sym^{(\coeffemb\alpha)(\iota)} H^1(B_0)_\iota ,
\]
where $H^1(B_0)_\iota$ is the $L$-eigenline, and similarly for
$\coeffemb\beta$ and $B_0^\vee$. The projectors of \cite[\S4.2]{Kuf}
apply since $\alpha,\beta$ are induced from $K$.
By trace duality the Poincar\'e pairing on homology induces an $L$-bilinear
pairing $h^1(B_0)\otimes_L h^1(B_0^\vee)\to L(-1)$ whose trace is the
dual pairing over $\Q$. Let $\psi_{0,f}$ be the finite part of the
Hecke character of $h^1(B_0)$ over $F_0$. The corresponding finite part for $N$ is
$\psi_{0,f}^{\alpha-\beta}\|\cdot\|_{F_0}^{-b}$
\cite[\S3.7 and Proposition~4.6]{Kuf}.
By \cite[(5.3)--(5.5)]{Kuf} this differs from
$\Xi\circ\Nm_{F_0/E_\Phi}$ by a finite order character.
Enlarging $F_0$ to kill it by norm pullback gives \eqref{reflex:comparison} by
\cite[Theorem~3.3 and Proposition~3.4]{Kuf}.

Normalize $j$ over $T_\eta$ to send $a_M$ to the Betti basis of $N$
formed from $\gamma,\gamma^\vee$ with multiplicities
$\coeffemb\alpha,\coeffemb\beta$ in each component \cite[(4.11)]{Kuf}.
For $\coeffemb|_{E_\Phi}=\id$ put
\[
 \omega(\coeffemb\alpha,\coeffemb\beta)=
 \bigotimes_{\phi\in\Phi}\omega_\phi^{(\coeffemb\alpha)(\phi)}
 \otimes
 \bigotimes_{\iota\in\bar\Phi}(\omega^\vee_\iota)^{(\coeffemb\beta)(\iota)} .
\]
By \eqref{eq:periods} its Betti coordinate is
$\Omega^{\coeffemb\alpha}(\Omega^\vee)^{\coeffemb\beta}$
\cite[Proposition~4.8]{Kuf}. Hence \eqref{reflex:blasius} gives,
on the summand for $E_\Phi\subset\QQbar$,
\begin{equation}\label{reflex:deRham}
 j_{\mathrm{dR}}(\varpi_{M,\coeffemb})=
 A_\infty({}^\coeffemb\eta)\,\omega(\coeffemb\alpha,\coeffemb\beta).
\end{equation}
The two vectors compared are nonzero and defined over $\QQbar$,
so $A_\infty({}^\coeffemb\eta)\in\QQbar^\times$.

Fix $\sigma\in\Gal(\QQbar/E_\Phi)$. The pullbacks by $b_\sigma,b'_\sigma$
preserve the pairing into $L(-1)$, on which $\sigma_{\rm et}$ acts by
$\epsilon_{\rm cyc}(\sigma)^{-1}$. Hence, as in \cite[Proposition~5.7]{Kuf},
\[
 (b'_\sigma)^* \sigma_{\rm et}(\gamma_f^\vee)
    =\epsilon_{\rm cyc}(\sigma)^{-1}\ell_\sigma^{-1}\gamma_f^\vee .
\]
For a finite id\`ele $y_\sigma$ of $E_\Phi$ with Artin symbol
$\sigma^{\rm ab}\in\Gal(E_\Phi^{\rm ab}/E_\Phi)$, the main theorem of
complex multiplication \cite[Proposition~2.3(ii), Theorem~2.4 and Remark~2.5]{Kuf}
applied with the Betti basis of $B_0^\sigma$ carried to $\gamma$
by $b_\sigma^*$ gives
\begin{equation}\label{reflex:coset}
 \ell_\sigma\in L^\times r_\Phi(y_\sigma)^{-1}.
\end{equation}

We write $b_\sigma^*:N^\sigma\to N$ for the map induced by
$b_\sigma^*,(b'_\sigma)^*$ on the respective factors of \eqref{reflex:comparison}.
Since $\sigma$ fixes $E_\Phi$, $j^{-1}b_\sigma^*j^\sigma$ is a $T_\eta$-linear
endomorphism of $M_{\QQbar}$, hence a scalar by faithfulness of
Betti realization and the rank one property.
On finite adelic realizations,
\[
 \begin{aligned}
 b_\sigma^*\sigma_{\rm et}(j_f a_{M,f})
  &=\ell_\sigma^{\alpha-\beta}\epsilon_{\rm cyc}(\sigma)^{-b}j_f a_{M,f},\\
 \sigma_{\rm et}(a_{M,f})
  &=\varepsilon_\Phi(\sigma)\eta_f(\ell_\sigma)
     \ell_\sigma^{\alpha-\beta}\epsilon_{\rm cyc}(\sigma)^{-b}a_{M,f}
 \end{aligned}
\]
by the chosen Betti bases, \cite[(5.4) and Proposition~5.4]{Kuf}
and \eqref{reflex:coset}, since $\eta_f(u)u^{\alpha-\beta}=1$
for $u\in L^\times$. Dividing and using
$j^\sigma_f\sigma_{\rm et}=\sigma_{\rm et}j_f$ gives
\begin{equation}\label{reflex:scalar}
 j^{-1}b_\sigma^*j^\sigma=\varepsilon_\Phi(\sigma)\eta_f(\ell_\sigma)^{-1}.
\end{equation}

Apply $b_\sigma^*\sigma$ to \eqref{reflex:deRham} at $\coeffemb=1$.
Since $(1\otimes\sigma)e_1=e_{\sigma|_{T_\eta}}$, the scalar in
\eqref{reflex:scalar} acts through $\sigma|_{T_\eta}$ on the resulting
component. Comparing with \eqref{reflex:deRham} gives \eqref{reflex:trans}.

For $\sigma\in G_{\Qp}$ with $\sigma\Phi=\Phi$ put $z=\epsilon_p(\sigma)$.
Over a finite extension of $\Qp$ defining the data and giving good reduction,
$b_\sigma,b'_\sigma$ extend after clearing denominators
\cite[\S1.2, Proposition~8]{BLR}. In the rational Betti coordinates of
Section~\ref{jet:ordinary} with $\Lambda=\cO_L$, both $\gamma_{f,p}$
and $\gamma_{f,p}^\vee$ represent $\Tr_{L_p/\Qp}$.
After pullback by $b_\sigma$ and $b'_\sigma$, their \'etale conjugates
correspond under trace duality to $\ell_{\sigma,p}$ and
$z^{-1}\ell_{\sigma,p}^{-1}$, respectively. Since
$\sigma_{\rm et}l=l\circ\sigma_T^{-1}$, the transformation law for $D_U$
contributes a further factor $z$ in both cases.
Taking the $\sigma\phi$- and $\sigma\bar\phi$-components gives
\[
 \frac{\sigma\Omega_{p,\phi}}{\Omega_{p,\sigma\phi}}
    =\frac{\iotaP a_{\sigma,\phi}}{z(\sigma\phi)_p(\ell_{\sigma,p})},
\qquad
 \frac{\sigma\Omega^\vee_{p,\bar\phi}}{\Omega^\vee_{p,\sigma\bar\phi}}
    =\iotaP(a^\vee_{\sigma,\bar\phi})\,(\sigma\bar\phi)_p(\ell_{\sigma,p}),
       \qquad\phi\in\Phi.
\]
Thus \eqref{eq:pperiods} gives
\[
 \frac{\sigma P_p(\eta)}{P_p({}^{\sigma}\eta)}
 =\iotaP a_\sigma(\alpha,\beta)\,z^{-|\alpha|}
 \prod_{\iota\in\Emb_L}(\sigma\iota)_p(\ell_{\sigma,p})^{-\eta_\iota}.
\]
Combining this with \eqref{reflex:trans}
via $\iotaP$ and using the definition of the avatar gives
\begin{equation}\label{reflex:adelic}
 \frac{\sigma\mathcal P_p^+(\eta)}{\mathcal P_p^+({}^{\sigma}\eta)}
 =\varepsilon_\Phi(\sigma)\,
    \wh{{}^{\sigma}\eta}(\ell_\sigma^{-1})z^{-|\alpha|}.
\end{equation}
Since $\wh{{}^{\sigma}\eta}$ is trivial on $L^\times$, \eqref{reflex:coset} allows us
to replace $\ell_\sigma^{-1}$ by $r_\Phi(y_\sigma)$, independently of $b_\sigma$.

Suppose now that $\Phi$ is ordinary. Then $G_{\Qp}$ fixes $E_\Phi$,
so the completion of $E_\Phi$ at $\iotaP$ is $\Qp$.
For $x\in\Qp^\times$ viewed as an id\`ele supported at this place,
the cocharacter formula gives $r_\Phi(x)$ with entry $x$ on $S$
and $1$ elsewhere.
If $\deg\sigma\in\Z$, we take $y_\sigma$ in \eqref{reflex:coset} with entry
$p^{-\deg\sigma}z$ at this place and $1$ elsewhere. Indeed geometric reciprocity
sends $p$ to inverse arithmetic Frobenius on the residue field and
$z$ to the action by $z$ on $p$-power roots of unity. Hence
\[
 \wh{{}^{\sigma}\eta}(\ell_\sigma^{-1})
  =\wh{{}^{\sigma}\eta}(P_S^{-1})^{\deg\sigma}
       z^{|\alpha|}\prod_{v\in S}({}^{\sigma}\eta_v)(z).
\]
This proves \eqref{reflex:action} on the dense Weil group
$\deg^{-1}(\Z)$. Both sides are continuous since $\eta$ has finite
orbit and its avatar has compact image.
\end{proof}

\subsection{The finite factors}

In this subsection $\sigma\in G_\Pi$, $\chi\in\cX_\Phi$ and $S$ is
kept fixed under conjugation. For $z\in\Zp^\times$ we define
$\lambda(z)$ in terms of \eqref{loc:lambda} by
\begin{equation}\label{field:lambda}
 \lambda(z)=\prod_{v\mid p}\lambda_v(z)
 =\prod_{v\mid p}\prod_{i+j\le n}
       (\kappa_{v,i}\kappa'_{v,j})(z).
\end{equation}

\begin{lemma}\label{field:local}
For $v\mid p$ all products $\kappa_{v,i}\kappa'_{v,j}$ are fixed
by $\sigma$. In particular $\lambda$ is a finite character with
values in $E_\Pi$. With $z=\epsilon_p(\sigma)$ we have
\begin{equation}\label{field:localequivariance}
 \sigma\Eul_{v,S}(0,\chi_v)
 = \lambda_v(z)^{-1}
     \omega_{\Pi,v}(z)^{-\epsilon_v}
     ({}^{\sigma}\chi_v)(z)^{-\#I(v)}\cdot\Eul_{v,S}(0,{}^{\sigma}\chi_v).
\end{equation}
\end{lemma}

\begin{proof}
Let
\[
 \xi_{\sigma,v}(x)=
 \left(\frac{\sigma(q_v^{1/2})}{q_v^{1/2}}\right)^{\ord_v(x)},
 \qquad x\in L_v^\times.
\]
The modulus exponent $i-(n+1)/2$ in normalized induction from
$\bar B_n$ makes $\tilde{\sigma}$ replace $\kappa_{v,i}$ by
$ {}^{\sigma}\kappa_{v,i}\xi_{\sigma,v}^{\,n-1}$. By \eqref{eq:ord},
\[
 v_p\left(\frac{\kappa_{v,i+1}(p)}{\kappa_{v,i}(p)}\right)
 =\sum_{\iota\in \Emb_{L,v}}(\mu_i^\iota-\mu_{i+1}^\iota+1)>0.
\]
Since $\sigma$ preserves valuations and $\tilde{\sigma}$ fixes $\Pi_v$,
uniqueness of cuspidal support in this order gives
$ {}^{\sigma}\kappa_{v,i}=\kappa_{v,i}\xi_{\sigma,v}^{\,n-1}$ and
similarly for $\kappa'_{v,j}$. The products are fixed as $\xi_{\sigma,v}^2=1$.

Let $\tilde{\sigma}$ act on $\C(X)$ by acting on the coefficients and fixing $X=q_v^{-s}$. By standard arguments as in \cite{Cl90,JLLS},
\begin{equation}\label{field:localeuler}
 \tilde{\sigma}\LSval(s,\Pi_v\times\chi_v)
 =\LSval(s,\Pi_v\times{}^{\sigma}\chi_v).
\end{equation}
For an algebraic-valued character $\alpha$ of $L_v^\times$ we use
the standard identity in $\QQbar(X)$
\[
 \sigma\bigl(c_v\gamma(s,\alpha,\psi_v)\bigr)
 =({}^{\sigma}\alpha)(z)\,c_v\gamma(s,{}^{\sigma}\alpha,\psi_v).
\]
Take $\alpha=\kappa_{v,i}\kappa'_{v,j}\chi_v$.
The pairs with $i+j=n+1$ give $\#I(v)=\binom n2+n\epsilon_v$ and
\[
 \prod_{(i,j)\in I(v)}(\kappa_{v,i}\kappa'_{v,j})(z)
 =\lambda_v(z)\omega_{\Pi,v}(z)^{\epsilon_v}.
\]
Together with \eqref{field:localeuler} this gives the transformation
of \eqref{eq:localfactor} in $\QQbar(X)$. Specialization at $X=1$
after cancellation is valid by Proposition~\ref{loc:formula}.
\end{proof}

For a smooth character $\alpha_v$ of $L_v^\times$ at $v\mid\ell$ put
\[
 \mathcal G(\alpha_v)=
 \int_{\cO_v^\times}\alpha_v(y_vx)^{-1}\psi_v(y_vx)\,\od^\times x,
 \qquad y_v\mathfrak c(\alpha_v)=\mathfrak D_v^{-1},
\]
where $y_v\in L_v^\times$ and $\mathfrak c(\alpha_v)$ is the conductor ideal.
Put $\mathcal G(\chi)=\prod_{v\nmid\infty}\mathcal G(\chi_v)$
as in \cite[(7.14)--(7.15)]{JLLS}. For algebraic-valued $\alpha_v$,
substitution of $\epsilon_\ell(\sigma)^{-1}x$ for $x$ in the
conjugate integral gives
\begin{equation}\label{field:gaussaction}
 \sigma\mathcal G(\alpha_v)=
 ({}^{\sigma}\alpha_v)(\epsilon_\ell(\sigma))\mathcal G({}^{\sigma}\alpha_v).
\end{equation}
Since $pP^{-1}$ has entry $1$ above $p$ and $p$ elsewhere,
$\epsilon_\ell(\sigma)=p^{\deg\sigma}$ for $\ell\ne p$ gives
\begin{equation}\label{field:tamegauss}
 \prod_{\ell\ne p}\prod_{v\mid\ell}
 ({}^{\sigma}\chi_v)(\epsilon_\ell(\sigma))
 =\wh{{}^{\sigma}\chi}(P^{-1})^{\deg\sigma}.
\end{equation}
On $G_\Pi\cdot\cX_\Phi$ put
\[
 B(\chi)=\iotaP\left(
 \mathcal G(\chi)^{{\binom n2}}\prod_{v\mid p}\Eul_{v,S}(0,\chi_v)\right).
\]
Combining \eqref{field:gaussaction}--\eqref{field:tamegauss} with
Lemma~\ref{field:local} and $\#I(v)=\binom n2+n\epsilon_v$ gives,
for $z=\epsilon_p(\sigma)$,
\begin{equation}\label{field:finiteaction}
 \sigma B(\chi)=\lambda(z)^{-1}
 \wh{{}^{\sigma}\chi}(P^{-1})^{{\binom n2} \deg\sigma}
 \prod_{v\in S}({}^{\sigma}\eta_v)(z)^{-1}\,B({}^{\sigma}\chi).
\end{equation}

If $\lambda$ has conductor $p^c$ with $c>0$, use $\zeta_{p^c}$
from \eqref{jet:exponential} to define
\begin{equation}\label{gauss}
 \gaussp(\lambda)=\sum_{x\in(\Z/p^c\Z)^\times}
                  \lambda(x)\zeta_{p^c}^{\,x},
 \qquad \gaussp(1)=1.
\end{equation}
Primitivity gives nonvanishing, and $\lambda$ is $E_\Pi$-valued, so
\begin{equation}\label{field:elementarygauss}
\sigma\gaussp(\lambda)=\lambda(\epsilon_p(\sigma))^{-1}\gaussp(\lambda),
 \qquad \sigma\in G_\Pi.
\end{equation}

\subsection{Comparison of the periods}
We use the orders in Section~\ref{intro:balanced}.
For a $\Q$-basis $(x_i)_i$ of $K^+$ put
\[
\delta_0=\det\bigl(\iota(x_i)\bigr)_{\iota\in\Emb_{K^+},\,i}.
\]
Similarly, choose a $K$-basis $(y_j)_j$ of $L$, and for $\xi\in \Emb_K$ put 
\[
\delta(L/K,\xi)=\det\bigl(\iota(y_j)\bigr)_{\iota,j},
\]
where the rows run over the extensions $\iota\in\Emb_L$ of $\xi$
in the fixed order. Put
\begin{equation} \label{deltaPhi}
\delta_\Phi
=\delta_0^{[L:K]}\prod_{\xi\in\Psi}\delta(L/K,\xi).
\end{equation}
For $\sigma\in\Gal(\QQbar/E_\Phi)$ the power of $\delta_0$ gives
the sign of permuting the blocks indexed by $\Psi$, and the relative
determinants give the signs within them. Thus
\begin{equation}\label{field:deltasign}
\sigma\delta_\Phi=\varepsilon_\Phi(\sigma)\delta_\Phi.
\end{equation}

We use the family of Whittaker periods in
\eqref{eq:varpi} and the periods $c^+$ of
Proposition~\ref{field:reflex}. For $\chi\in\cX_\Phi$ put
\[
 J(\chi)=\frac{\LSval(0,\Pi\times\chi)}
 {\Omega(\Pi)\Omega_\infty(\Pi,\chi)\mathcal G(\chi)^{{\binom n2}}
             c^+(\eta)\LSval(0,\eta_\infty)},
\]
where
\[
\Omega_\infty(\Pi,\chi)=\delta_\Phi^{n-1}
 \prod_{\phi\in\Phi,\, i+j\le n}
       \mathrm i^{\,\xi_{ij}^\phi+\xi_{ij}^{\bar\phi}-1}.
\]
For $\sigma\in G_{\Pi,\Phi}$, $\tilde{\sigma}$
fixes $\Pi$ and $\sigma$ preserves $\cX_\Phi$. Thus \cite[Theorem~1.2]{JLLS} gives
\begin{equation}\label{field:JLLS}
 J(\chi)\in\Q(\Pi,\chi),\qquad
 \sigma\bigl(\iotaP J(\chi)\bigr)=\iotaP J({}^{\sigma}\chi),
 \quad \sigma\in G_{\Pi,\Phi}.
\end{equation}
By Corollary~\ref{loc:archratio} we have
\[
 \Omega_\infty(\Pi,\chi)
  D_\wtype Z_{\infty,\wtype}
 =(-1)^{s_\nu}\delta_\Phi^{n-1}.
\]
Substitution in \eqref{eq:target} gives
\begin{equation}\label{field:periodcomparison}
 \mathscr V(\chi)=(-1)^{a+b+d-1+\binom d2+s_\nu}   \prod_{\phi\in\Phi}\Gamma(\eta_\phi)\cdot
       \iotaP (\delta_\Phi^{n-1}J(\chi))B(\chi)\mathcal P_p^+(\eta).
\end{equation}

\subsection{An ordinary CM type}

Throughout this subsection $\Phi$ is ordinary and $\chi\in\cX_\Phi$.
Recall from Section~\ref{intro:interpolation} that $T_\Phi$ is the class of
$P^{-\binom n2}P_S^{-n}$, $H_T=\overline{\langle T_\Phi\rangle}$
and $w_\Pi=\wh\omega_\Pi(P_S^{-1})\in\cO_{E_\Pi}^\times$.
Indeed $\wh\omega_\Pi$ is fixed by $G_\Pi$ and factors through a
compact ray class group after enlarging the tame modulus.

\begin{proposition}\label{field:globalequivariance}
For every $\sigma\in G_\Pi$ put
$u_{\Pi,\sigma}=\varepsilon_\Phi(\sigma)^n\lambda(\epsilon_p(\sigma))^{-1}w_\Pi^{\deg\sigma}$.
Then
\begin{align}
 \sigma\mathscr V(\chi)&=
 u_{\Pi,\sigma}\,\wh{{}^{\sigma}\chi}(T_\Phi^{\deg\sigma})\,\mathscr V({}^{\sigma}\chi),
 \label{field:globalvalue}\\
 \sigma\mathscr D&=u_{\Pi,\sigma}[T_\Phi^{\deg\sigma}]*\mathscr D.
 \label{field:globalmeasure}
\end{align}
\end{proposition}

\begin{proof}
In \eqref{field:periodcomparison} the factors
$({}^{\sigma}\eta_v)(\epsilon_p(\sigma))$ for $v\in S$ cancel
between \eqref{reflex:action} and \eqref{field:finiteaction}.
The signs in \eqref{reflex:action} and \eqref{field:deltasign}
give $\varepsilon_\Phi(\sigma)^n$. Since $\eta=\omega_\Pi\chi^n$,
\[
 \wh{{}^{\sigma}\eta}(P_S^{-1})^{\deg\sigma}
 \wh{{}^{\sigma}\chi}(P^{-1})^{{\binom n2} \deg\sigma}
 =w_\Pi^{\deg\sigma}\wh{{}^{\sigma}\chi}(T_\Phi^{\deg\sigma}).
\]
This gives \eqref{field:globalvalue} by \eqref{field:JLLS}, even at
zeros of the Euler factors. By \eqref{field:avatar} the measures
in \eqref{field:globalmeasure} thus agree on $\wh{{}^\sigma\chi}$.
For any one type the finite twists span a dense subspace of
$C(\cR,\Cp)$ by finite Fourier inversion and invertibility of the twist.
\end{proof}

Since $C_{\Pi,\Phi}$ differs from $\gaussp(\lambda)\iotaP(\delta_\Phi^n)$
by a power of $p$, \eqref{field:elementarygauss} and \eqref{field:deltasign}
give, for $\sigma\in G_\Pi$,
\[
 \frac{\sigma C_{\Pi,\Phi}}{C_{\Pi,\Phi}}=
 \varepsilon_\Phi(\sigma)^n\lambda(\epsilon_p(\sigma))^{-1}.
\]
Hence $C_{\Pi,\Phi}^{-1}\mathscr D$ transforms through the unramified
quotient. We use Yager's construction \cite[\S2]{Yag82} as in
\cite[\S3.2]{LZ14}, allowing ramified coefficients and torsion.
For the unramified $\Zp$-extension see also
\cite[Lemma~6.4]{BV19} and \cite[Lemma~A.6]{LeZ24}.

\begin{lemma}\label{field:yagerlemma}
For a finite extension $E_0/\Qp$, a procyclic profinite group $U$ and
$A_0\in\cO_{E_0}[[U]]^\times$, the module $\mathscr S_{E_0}(U,A_0)$
of Section~\ref{intro:interpolation} is free of rank one over
$\cO_{E_0}[[U]]$. Its generators are precisely its elements
invertible in $\cO_{\breve E_0}[[U]]$.
If $A_0=[\tau]$ for a topological generator $\tau$ of $U$,
one can choose a generator of augmentation $1$.
\end{lemma}

\begin{proof}
Let $\varpi$ be a uniformizer of $E_0$ and $k$ its residue field.
We write $\varphi_0=\varphi_{E_0}$ and $H_V=U/V$ for open subgroups $V\subset U$.
We solve $\varphi_0(Z)=A_0Z$ in $(\cO_{\breve E_0}/\varpi^j)[H_V]^\times$.
For $j=1$ this follows from Lang's theorem \cite[Corollary to Theorem~1]{Lang}
for the group $R'\mapsto R'[H_V]^\times$ over $k$, since $\varphi_0$
raises coefficients to the $\#k$-th power. The group is smooth and
geometrically connected, being the open subset of $\mathbb A_k^{\#H_V}$
where the determinant of multiplication is nonzero.
For any lift $\widetilde Z$ of a solution modulo $\varpi^j$ to level
$j+1$ we have
\[
 \frac{\varphi_0(\widetilde Z)}{A_0\widetilde Z}
       =1+\varpi^j B,\qquad B\in\bar k[H_V].
\]
The equation $\varphi_0(X)-X=-B$ has a solution coefficientwise over
$\bar k$, so $\widetilde Z(1+\varpi^j X)$ solves the original equation
modulo $\varpi^{j+1}$.

The unit solutions at each level form a torsor under
$((\cO_{E_0}/\varpi^j)[H_V])^\times$, since their ratios are
$\varphi_0$-fixed and Teichm\"uller expansion identifies the fixed ring.
These nonempty finite sets have nonempty inverse limit by compactness,
using a common refinement for any finite set of levels.
For a resulting unit $Z_0$, division by $Z_0$ identifies the module
with $\cO_{E_0}[[U]]$ by the same fixed ring calculation.
If $A_0=[\tau]$, divide $Z_0$ by its $\varphi_0$-fixed augmentation
in $\cO_{E_0}^\times$.
\end{proof}

Let $\varphi_\Pi=\varphi_{E_\Pi}$ and recall that $f_\Pi$ is the residue
degree of $E_\Pi$. The twisted Yager module $\mathscr S_{\Pi,\Phi}$
consists of the $\cY\in\cO_{\breve E_\Pi}[[H_T]]$ satisfying
\begin{equation}\label{field:frobenius}
 \varphi_\Pi(\cY)=w_\Pi^{f_\Pi}[T_\Phi^{f_\Pi}]\cY .
\end{equation}
We view measures on $H_T$ as measures on $\cR$ by inclusion.
Put $\Lambda_{E_\Pi}(\cR)=\cO_{E_\Pi}[[\cR]][1/p]$ and let
$\mathscr M_{\Pi,\Phi}$ be the $\Lambda_{E_\Pi}(\cR)$-module
of bounded $\Cp$-valued measures $M$ on $\cR$ satisfying
\[
 \sigma M=w_\Pi^{\deg\sigma}[T_\Phi^{\deg\sigma}]*M,
 \qquad \sigma\in G_\Pi.
\]
By \eqref{field:globalmeasure},
$C_{\Pi,\Phi}^{-1}\mathscr D\in\mathscr M_{\Pi,\Phi}$.

\begin{theorem}\label{field:rationality}
For every generator $\cY$ of $\mathscr S_{\Pi,\Phi}$ one has
\[
 \mathscr M_{\Pi,\Phi}=\cY*\Lambda_{E_\Pi}(\cR).
\]
One may choose $\cY=y_\Pi\cY_\Phi$ as in
Theorem~\ref{thm:coefficients}. For any choice of generator, put
\[
 \mathscr A(\chi)=\frac{\mathscr V(\chi)}
                         {C_{\Pi,\Phi}\cY(\wh\chi)}.
\]
For $\sigma\in G_\Pi$ and $\chi\in\cX_\Phi$ one has
\[
 \sigma\mathscr A(\chi)=\mathscr A({}^{\sigma}\chi),\qquad
 \mathscr A(\chi)\in\Q(\Pi,\chi)_{\mathfrak p}.
\]
The unique bounded measure with these moments is
\begin{equation}\label{field:normalizedmeasure}
 \mathscr L_{\Pi,\Phi}
 =C_{\Pi,\Phi}^{-1}\cY^{-1}*\mathscr D
 \in\cO_{E_\Pi}[[\cR]][1/p].
\end{equation}
Its principal ideal in this algebra is independent of $\cY$.
\end{theorem}

\begin{proof}
Apply Lemma~\ref{field:yagerlemma} over $\Qp$ to $(H_T,[T_\Phi])$
and over $E_\Pi$ to the trivial group with $A_0=w_\Pi^{f_\Pi}$.
This gives $\cY_\Phi$ of augmentation one, depending only on $T_\Phi$,
and a unit $y_\Pi$ with $\varphi_\Pi(y_\Pi)=w_\Pi^{f_\Pi}y_\Pi$.
Since $\varphi_\Pi$ restricts to $\varphi_{\Qp}^{f_\Pi}$ on $\breve{\Qp}$,
their product satisfies \eqref{field:frobenius} and generates
$\mathscr S_{\Pi,\Phi}$ by invertibility.

For $\sigma\in G_\Pi$, $\deg\sigma\in f_\Pi\wh\Z$ and
$\sigma|_{\breve E_\Pi}=\varphi_\Pi^{\deg\sigma/f_\Pi}$.
Iterating \eqref{field:frobenius} for any generator $\cY$ on each
finite quotient of $H_T$ gives by continuity
\[
 \sigma\cY=w_\Pi^{\deg\sigma}[T_\Phi^{\deg\sigma}]\cY.
\]
Thus a bounded measure $M$ belongs to $\mathscr M_{\Pi,\Phi}$ precisely when $\cY^{-1}*M$ is
$G_\Pi$-invariant. By Ax--Sen--Tate its values on compact opens
then lie in $\Cp^{G_\Pi}=E_\Pi$, with a common denominator by boundedness.
This proves the module identity and \eqref{field:normalizedmeasure}.

For a continuous character $\xi:\cR\to\Cp^\times$ the image is compact,
so integrality of $\cY^{\pm1}$ gives $\cY(\xi)\in\cO_{\Cp}^\times$.
Evaluating \eqref{field:normalizedmeasure} at $\wh\chi$ gives
$\mathscr A(\chi)$ with $v_p(\beta_\Phi(\chi))=-v_p(C_{\Pi,\Phi})\in[0,1)$.
Equivariance and the asserted field of values follow from
\eqref{field:avatar} and \eqref{field:characterfield} since the
measure is defined over $E_\Pi$. Uniqueness follows by finite
Fourier inversion after twisting by $\wh\chi_\wtype$.
Replacing $\cY$ by $u\cY$ for $u\in\cO_{E_\Pi}[[H_T]]^\times$
multiplies the measure by $u^{-1}$ and preserves its ideal.
\end{proof}

\begin{remark}
Rescaling $\mathscr D$ by a nonzero constant preserves the obstruction
to descent in Theorem~\ref{field:ord} and all ratios of nonzero moments.
For $\cY=y_\Pi\cY_\Phi$ we have
$\mathscr V(\chi)=(C_{\Pi,\Phi}y_\Pi)\cY_\Phi(\wh\chi)\mathscr A(\chi)$.
Convolution by $\cY^{-1}$ can change these ratios since one may multiply
$\cY_\Phi$ by any unit of $\Zp[[H_T]]$ of augmentation one.
\end{remark}

\begin{corollary}\label{field:quotientrationality}
Let $q:\cR\twoheadrightarrow \cR'$ be a continuous quotient
killing $H_T$. For $\chi\in\cX_\Phi$ the measure
\[
 \frac{q_*(\wh\chi\,\mathscr D)}{C_{\Pi,\Phi}\cY(\wh\chi)}
\]
is defined over $\Q(\Pi,\chi)_{\mathfrak p}$. In particular,
if $\mathscr V(\chi)\ne0$ and $\rho$ is a finite 
character of $\cR'$ inflated to $\cR$, then
\[
 \frac{\mathscr V(\chi\rho)}{\mathscr V(\chi)}
       \in\Q(\Pi,\chi)_{\mathfrak p}(\rho).
\]
\end{corollary}

\begin{proof}
Since $q_*(\wh\chi\,\cY)=\cY(\wh\chi)[1]$, the quotient
equals $q_*(\wh\chi\,\mathscr L_{\Pi,\Phi})$. Apply
\eqref{field:characterfield} and evaluate at $\rho$ and $\bfone$.
The cyclotomic quotient kills each $P_v$ since its local norm
$p^{d_v}$ acts trivially on $p$-power roots of unity
by local reciprocity.
\end{proof}

\subsection{A normalization for non-ordinary CM types}
\label{sec:non-ordinarynormalization}

Let $\Phi$ be non-ordinary and $\chi\in\cX_\Phi$.
Put $E_{\Pi,\Phi}=E_\Pi\cdot\iotaP E_\Phi$, so
$G_{\Pi,\Phi}=\Gal(\overline{\Qp}/E_{\Pi,\Phi})$.
For $\sigma\in G_\Pi$ the positive exponents of $ {}^\sigma\eta$ are
indexed by $\sigma\Phi$. Thus by \eqref{eq:inftype} and the observation
after \eqref{field:avatar},
\begin{equation}\label{field:orbit}
 {}^{\sigma}\chi\in\cX_\Phi\quad\Longleftrightarrow\quad
 \sigma\in G_{\Pi,\Phi}.
\end{equation}
Thus $G_{\Pi,\Phi}$ stabilizes $\cB_\Phi$ and
$E_{\cB}\subset E_{\Pi,\Phi}$. Moreover
\[
 N(E_\Pi)=[E_{\Pi,\Phi}:E_\Pi]\,\#\cB_\Phi .
\]
Indeed $\sigma\cB_\Phi\cap\cB_\Phi\ne\varnothing$ implies
$ {}^\sigma\chi\in\cX_\Phi$ for some $\chi\in\cX_\Phi$, since
conjugation preserves conductors. Thus distinct cosets give disjoint
sets of types by \eqref{field:orbit}.

\begin{remark}
For a complete subfield $E'\subset\Cp$ containing $E_\Pi$, the
values \eqref{eq:target} admit interpolation over $E'$ if and only if
$E_{\mathscr V}\subset E'E_{\Pi,\Phi}$. Indeed \eqref{field:orbit}
restricts the test in \eqref{field:partial} to
$G_{E'}\cap G_{\Pi,\Phi}=G_{E'E_{\Pi,\Phi}}$, so we can apply
Theorem~\ref{field:intrinsic} over $E'E_{\Pi,\Phi}$.
\end{remark}

Put
\begin{equation}\label{field:gaussstar}
 B^*(\chi)=\gaussp(\lambda)\,
 \iotaP\left(
 \bigg(\prod_{v\nmid p\infty}\mathcal G(\chi_v)\bigg)^{{\binom n2}}
       \prod_{v\in S}\mathcal G(\eta_v)^{-1}\right).
\end{equation}
By \eqref{field:gaussaction}, \eqref{field:tamegauss} and
\eqref{field:elementarygauss}, $B^*(\chi)$ is nonzero and satisfies
\eqref{field:finiteaction} for $\sigma\in G_{\Pi,\Phi}$ even when $B(\chi)=0$.

We use the representatives $c^+(\eta)$ fixed in
Section~\ref{sec:reflex} to define
\begin{align}
 R_\Phi^*(\chi)
   &=\iotaP(\delta_\Phi^{n-1})\mathcal P_p^+(\eta)B^*(\chi),
       \label{field:starperiod}\\
 m_\Phi(\chi)
   &=\left\lceil v_p(R_\Phi^*(\chi))\right\rceil,
 \qquad \beta_\Phi(\chi)=\frac{p^{m_\Phi(\chi)}}{R_\Phi^*(\chi)}.
 \label{field:starcorrection}
\end{align}
Thus $R_\Phi^*(\chi)$ is nonzero and $\beta_\Phi(\chi)$ is
independent of the Rankin--Selberg L-values.

\begin{theorem}\label{field:renorm}
Suppose that $\Phi$ is non-ordinary. There exists a finite order
distribution $\mathscr L_{\Pi,\Phi}$ defined over $E_\Pi$
satisfying, for every $\chi\in\cX_\Phi$,
\begin{equation}\label{field:renormalizedvalues}
 \mathscr L_{\Pi,\Phi}(\wh\chi)=\mathscr A(\chi)
 :=\beta_\Phi(\chi)\mathscr V(\chi)
 \in\Q(\Pi,\chi)_{\mathfrak p}.
\end{equation}
One may take its order to be at most
$\delta_{\max}+N(E_\Pi)+e-1$, where
$e=\rank_{\Zp}\Gamma_0$. Moreover,
\[
 0\le v_p(\beta_\Phi(\chi))<1,
 \qquad\chi\in\cX_\Phi.
\]
\end{theorem}

\begin{proof}
The valuation bound is immediate from \eqref{field:starcorrection}.
For $\sigma\in G_{\Pi,\Phi}$, the multipliers in \eqref{reflex:adelic},
\eqref{field:finiteaction} for $B^*$ and \eqref{field:deltasign}
are units, since the avatars have compact image and the local
characters have finite image on units. Thus
\[
 v_p(R_\Phi^*({}^\sigma\chi))=v_p(\sigma R_\Phi^*(\chi))
    =v_p(R_\Phi^*(\chi)),\qquad
 m_\Phi({}^\sigma\chi)=m_\Phi(\chi).
\]
Combining \eqref{field:periodcomparison} and \eqref{field:starperiod} gives
\begin{equation}\label{field:staridentity}
 \mathscr A(\chi)=
 p^{m_\Phi(\chi)}(-1)^{a+b+d-1+\binom d2+s_\nu}   \prod_{\phi\in\Phi}\Gamma(\eta_\phi)\cdot\iotaP J(\chi)\,
             \frac{B(\chi)}{B^*(\chi)}.
\end{equation}
The multiplier in \eqref{field:finiteaction} cancels in $B/B^*$.
Thus \eqref{field:JLLS} gives
$\sigma\mathscr A(\chi)=\mathscr A({}^{\sigma}\chi)$ for
$\sigma\in G_{\Pi,\Phi}$. By \eqref{field:orbit} this is precisely
\eqref{field:partial} for $E'=E_\Pi$. In particular the stabilizer
of $\wh\chi$ in $G_\Pi$ fixes the algebraic value $\mathscr A(\chi)$,
so \eqref{field:characterfield} gives the asserted field of values.

For $\rho\in\wh{\cR_r}$, the valuation bound and \eqref{dist:bounds} give
\[
 |\mathscr A(\chi_\wtype\rho)|_p
 \le |\mathscr V(\chi_\wtype\rho)|_p
 =|\rho(m_{\wtype,r})|_p
 \le \max_{x\in\cR_r}|m_\wtype(xU_r)|_p
 \ll p^{r\delta_\wtype}.
\]
Since $\#\cR_r=\#\cR_{r_1}\,p^{e(r-r_1)}$ for $r\ge r_1$
by \eqref{dist:charts}, finite Fourier inversion gives
\[
 \left|m_{\wtype,r}^{\mathscr A}(x)\right|_p
 =\left|\frac{1}{\#\cR_r}\sum_{\rho\in\wh{\cR_r}}
        \rho(x)^{-1}\mathscr A(\chi_\wtype\rho)\right|_p
 \ll p^{r(\delta_\wtype+e)}.
\]
Lemma~\ref{field:descent} with $h_0=\delta_{\max}+e$ gives the
required distribution and order bound.
\end{proof}

\begin{remark}\label{field:normalizationchoices}
For non-ordinary $\Phi$, reversing the sign of $c^+(\eta)$
on an $\Aut(\C)$-orbit reverses that of the corresponding
$\beta_\Phi(\chi)$ since $m_\Phi(\chi)$ is unchanged.

For any $\Phi$, neither interpolation formula determines a unique
distribution of finite order. Put $\cB'=G_\Pi\cdot\cB_\Phi$ and
choose $\chi_\wtype$ for $\wtype\in\cB'$ as in Lemma~\ref{field:descent}.
For $0\ne v\in\Lie(\cR)$ over $\Qp$ and locally analytic $f:\cR\to\Cp$, put
\[
 \mathscr U(f)=
 \left(
 \prod_{\wtype\in\cB'}
 \bigl(\partial_v-\od\log\wh\chi_\wtype(v)\bigr)f
 \right)(1).
\]
Since finite twists have zero logarithmic derivative, $G_\Pi$
permutes these differential operators. Thus $\mathscr U$ is defined over $E_\Pi$
and kills every $\wh\chi$ for $\chi\in\cX_\Phi$.
Its order is at most $m=\#\cB'$ by Section~\ref{dist:la}, and
$\mathscr U(f)=m!\ne0$ if $f=(\ell\circ\log)^m$ near $1$ for
$\ell\in\Hom_{\Qp}(\Lie\cR,\Qp)$ with $\ell(v)=1$. For ordinary $\Phi$ uniqueness holds
among bounded measures. For non-ordinary $\Phi$, adding an $E_\Pi$-multiple
of $\mathscr U$ preserves \eqref{field:renormalizedvalues} and the
order bound $m+\delta_{\max}+e-1$ in Theorem~\ref{field:renorm}.
\end{remark}

\section{Anticyclotomic twists and Fourier--Jacobi periods}\label{sec:fj}

Throughout this section $\Phi$ is ordinary. We deduce a nonvanishing
result for twists along $\Zp$-quotients of $\cR$ and apply it over CM
fields to Fourier--Jacobi periods on unitary groups.

\subsection{Nonvanishing of twists}
Fix a generator
$\cY$ of $\mathscr S_{\Pi,\Phi}$ and the corresponding measure
$\mathscr L_{\Pi,\Phi}$ of Theorem~\ref{field:rationality}.

\begin{proposition}\label{prop:twists}
Suppose $\chi\in\cX_\Phi$ satisfies
\begin{equation}\label{eq:seed}
 \LSval(0,\Pi\times\chi)\prod_{v\mid p}
 \Eul_{v,S}(0,\chi_{v})\ne0 .
\end{equation}
Then for every continuous surjective homomorphism $\ell:\cR\to\Zp$,
\[
 \LSval\bigl(0,\Pi\times(\chi\cdot(\theta\circ\ell))\bigr)\ne0
\]
for all but finitely many finite characters $\theta$ of
$\Zp$. The number of distinct orders of the exceptional
characters is bounded independently of $\ell$.
\end{proposition}

\begin{proof}
By Theorem~\ref{field:rationality} and \eqref{field:characterfield},
$\mathfrak m=\wh\chi\,\mathscr L_{\Pi,\Phi}$ is a bounded measure over
$E=\Q(\Pi,\chi)_{\mathfrak p}$. Put $M=\sup_U|\mathfrak m(U)|_p$
with $\mathfrak m(U)=\mathfrak m(\bfone_U)$ for compact open $U\subset\cR$.
The series
\[
 A_\ell(T)=\int_{\cR}(1+T)^{\ell(x)}\,\od\mathfrak m(x)
 =\sum_{i\ge0}\left(\int_{\cR}\binom{\ell(x)}i\,\od\mathfrak m(x)\right)T^i
\]
has coefficients bounded by $M$ since $\binom{\ell(x)}i\in\Zp$,
and $A_\ell(0)=\mathfrak m(\cR)\ne0$ by
\eqref{eq:rationalintro} and \eqref{eq:seed}.
For $\zeta\in\QQbar$ of $p$-power order put
$\chi_\zeta=\chi\cdot(\theta_\zeta\circ\ell)$ with
$\theta_\zeta:\Zp\to\QQbar^\times$ the finite character sending $1$ to $\zeta$.
Uniform convergence on closed discs of radius less than one gives
$A_\ell(\iotaP(\zeta)-1)=\mathscr A(\chi_\zeta)$ by \eqref{eq:rationalintro}.
Since the periods and $\beta_\Phi(\chi_\zeta)$ are nonzero, \eqref{eq:target} gives
\begin{equation}\label{eq:torsionzero}
 A_\ell(\iotaP(\zeta)-1)=0
 \quad\Longleftrightarrow\quad
 \LSval(0,\Pi\times\chi_\zeta)
       \prod_{v\mid p}\Eul_{v,S}(0,\chi_{\zeta,v})=0 .
\end{equation}

For any finite set $B$ of distinct zeros of $A_\ell$ in $\{z\in\Cp:|z|_p<1\}$,
\begin{equation}\label{eq:zeroestimate}
 \sum_{\beta\in B}v_p(\beta)
 \le \frac{1}{\log p}\log\!\left(\frac{M}{|\mathfrak m(\cR)|_p}\right).
\end{equation}
Indeed division of $\sum a_iT^i$ by $T-\beta$ at a zero $\beta$
preserves the bound $M$ since the new coefficient of $T^i$ is
$\sum_{j\ge0}a_{i+j+1}\beta^j$. Successive division for $\beta\in B$
and evaluation at zero give $|A_\ell(0)|_p\le M\prod_{\beta\in B}|\beta|_p$,
proving \eqref{eq:zeroestimate}.

A zero $\iotaP(\zeta)-1$ with $\zeta$ of order $p^m$, $m\ge1$,
has at least $\varphi(p^m)/[E:\Qp]$ conjugates over $E$, each
a zero of valuation $1/\varphi(p^m)$ by the Eisenstein criterion.
Distinct orders give disjoint orbits. Thus \eqref{eq:torsionzero}
and \eqref{eq:zeroestimate} bound the number of exceptional orders
by $[E:\Qp]\log(M/|\mathfrak m(\cR)|_p)/\log p$, independently of $\ell$.
Each order occurs only finitely often.
\end{proof}

\subsection{The central point}
Y.~Liu \cite{Liu26} constructed anticyclotomic $p$-adic
$\LSval$-functions for Rankin--Selberg products of consecutive
ranks, using Bessel periods in the case of root number $+1$.
For equal ranks we obtain anticyclotomic measures by twisting
and pushing forward the measures of Theorems~\ref{thm:main}
and~\ref{field:rationality}.

Let $L=K$, $F=K^+$ and $\Gal(L/F)=\{1,c\}$. Assume the hypotheses of
Theorem~\ref{thm:main} with $\mu=\nu=0$, in particular that $\Sigma'$ is cuspidal.
Suppose $\Sigma$ is an isobaric sum of distinct conjugate-self-dual cuspidal
representations, $\Sigma'$ is conjugate-self-dual, and at each archimedean place $v$ both $\Sigma_v$ and $\Sigma'_v$ are isomorphic to the normalized induction
\[
 \arg^{1-n}\times \arg^{3-n}\times\cdots\times \arg^{n-1},
 \qquad \arg(z)=z/|z|.
\]
Thus $\Sigma$ and $\Sigma'$ are relevant \cite[Definition~1.2]{Liu21}.

Let $\xi$ be a Hecke character of $L$ whose restriction to $\A_F^\times$
is the quadratic character $\epsilon_{L/F}$ and whose archimedean components
are $\xi_v(z)=z/|z|$ in the coordinates given by $\Phi$.
Thus $\xi$ is conjugate symplectic of weight one
\cite[Definitions~4.1 and~4.3, Remark~4.2]{Liu21}. Put
\[
 \chi_0=\xi\,|\cdot|_\A^{1/2}.
\]
Assume that the prime-to-$p$ conductor of $\xi$ divides $\mathfrak f$.
At the place $v$ induced by $\phi\in\Phi$ we have
\[
 \chi_{0,v}(z)=\frac{z}{|z|}(z\bar z)^{1/2}=z,\qquad
 (k_\phi,k_{\bar\phi})=(1,0).
\]
Consequently $\eta_\phi=n$, $a_\phi=b_{\bar\phi}=0$,
and $F_\eta^\vee=F_{\chi_0}$ by \eqref{eq:coeff}. This proves
\eqref{eq:bal} for $\chi_0$.

Let $\cR^{(p)}$ be the quotient of $\cR$ by the image of
$\prod_{v\nmid p\infty}\cO_v^\times$.
Write $q:\cR\twoheadrightarrow\Gamma^-$ for the projection onto the maximal
torsion-free pro-$p$ quotient of $\cR^{(p)}$ trivial on $\A_{F,f}^\times$,
and also for its composite with $\A_f^\times\to\cR$. Then
\[
 q(x^c)=q(x)^{-1}\quad(x\in\A_f^\times),\qquad \Gamma^-\simeq\Zp^{[F:\Q]} .
\]
Indeed $xx^c\in\A_{F,f}^\times$. The ray class exact sequence gives
\[
 \Lie \cR^{(p)}\simeq
 L_p/\langle\log_p\cO_L^\times\rangle_{\Qp}.
\]
Since $\cO_L^\times/\cO_F^\times$ is finite, the denominator lies in
$F\otimes_\Q\Qp$. The image of $\A_{F,f}^\times$ is fixed by $c$,
and $\log_p((\cO_F\otimes_\Z\Zp)^\times)$ maps to a spanning set of
$(\Lie\cR^{(p)})^{c=1}$ over $\Qp$. The minus part thus has
dimension $[F:\Q]$, giving the assertion since $\cR^{(p)}$ has an
open finitely generated $\Zp$-submodule.

For a finite character $\rho$ of $\Gamma^-$, viewed via $q$ as a Hecke
character, $\xi\rho$ still has weight one and restricts to $\epsilon_{L/F}$.
Thus $(\xi\rho)(x)(\xi\rho)(x^c)=\epsilon_{L/F}(xx^c)=1$ for $x\in\A^\times$.
In particular $\xi\rho$ is unitary, since its absolute value is a power
of the adelic norm. Put
\[
\LSval_\rho=\LSval\bigl(\tfrac12,\Pi\times\xi\rho\bigr),
 \qquad
 E_p(\rho)=\prod_{v\mid p}
       \Eul_{v,S}(0,\chi_{0,v}\rho_v).
\]
Since
$\LSval_\rho=\LSval(0,\Pi\times\chi_0\rho)$, we obtain
\begin{equation}\label{eq:anticyc}
 \int_{\Gamma^-}\rho\,\od\bigl(q_*(\wh\chi_0\,\mathscr D)\bigr)
 =\mathscr V(\chi_0\rho),\qquad
 \mathscr V(\chi_0\rho)\ne0\quad\Longleftrightarrow\quad
 \LSval_\rho E_p(\rho)\ne0 .
\end{equation}

By Theorem~\ref{field:rationality} and \eqref{field:characterfield},
$q_*(\wh\chi_0\,\mathscr L_{\Pi,\Phi})$ is defined over
$E=\Q(\Pi,\chi_0)_{\mathfrak p}$ and takes the value $\mathscr A(\chi_0\rho)$
at $\rho$, with the same nonvanishing criterion.
Replacing $\cY$ by $u\cY$ for $u\in\cO_{E_\Pi}[[H_T]]^\times$
multiplies it by $q_*(\wh\chi_0\,u^{-1})\in\cO_E[[\Gamma^-]]^\times$,
since twisting and pushforward are multiplicative.

\subsection{Fourier--Jacobi periods}
Y.~Liu \cite{Liu14} proposed a relative trace formula for
Fourier--Jacobi periods on unitary groups. Xue \cite{Xue14,Xue16}
used it to treat the equal rank case of the Gan--Gross--Prasad
conjecture under local hypotheses. We use the theorem of
Boisseau, Lu and Xue \cite[Theorem~1.1]{BLX}.

Assume further that for each cuspidal constituent $\pi$ of $\Sigma$
or $\Sigma'$, the Asai L-function $\LSval(s,\pi,\As^{(-1)^{n+1}})$
has a pole at $s=1$.
Thus $\Pi$ is a discrete Hermitian Arthur parameter in the sense of
\cite[\S\S1.1.3, 3.4.1]{BLX}.

Fix a nontrivial character $\psi_F$ of $F\backslash\A_F$.
For a nondegenerate skew-Hermitian space $W$ of dimension $n$
over $L/F$, put $[U(W)]=U(W)(F)\backslash U(W)(\A_F)$.
At almost all places $v$ of $F$ split in $L$, weak base change sends the local
component $\tau_v$ on $U(W)(F_v)\simeq\GL_n(F_v)$ to
$(\tau_v,\tau_v^\vee)$, after ordering the places above $v$ \cite[\S\S1.1.3, 3.6.2]{BLX}.

For a finite character $\rho$ of $\Gamma^-$, we take $(\xi\rho)^{-1}$
as the character in \cite[Theorem~1.1]{BLX}. Its complex conjugate is $\xi\rho$.
Choose a polarization $W=Y\oplus Y^\vee$ over $F$ for the trace
of the skew-Hermitian form. Let $\omega^\vee_{\xi\rho}$ be the Weil
representation on $\cS(Y^\vee(\A_F))$ for $\psi_F^{-1}$ and the
splitting over $U(W)$ given by $\xi\rho$ \cite[\S1.1.1]{BLX}.
For $g\in U(W)(\A_F)$ and $\varphi\in\cS(Y^\vee(\A_F))$ put
\[
 \theta^\vee_{\xi\rho}(g,\varphi)
 =\sum_{y\in Y^\vee(F)}
      (\omega^\vee_{\xi\rho}(g)\varphi)(y).
\]
With $\od g$ the Tamagawa measure, the period of a cusp form $f$
on $U(W)\times U(W)$ is
\begin{equation}\label{eq:fjperiod}
 \int_{[U(W)]}f(g,g)\,\theta^\vee_{\xi\rho}(g,\varphi)\,\od g .
\end{equation}

\begin{corollary}\label{cor:fj}
Let $\rho_0$ be a finite character of $\Gamma^-$ such
that $\LSval_{\rho_0}E_p(\rho_0)\ne0$. Fix a continuous surjective
homomorphism $\ell:\Gamma^-\to\Zp$ and put
$\rho=\rho_0\cdot(\theta\circ\ell)$ for each finite 
character $\theta$ of $\Zp$. For all but finitely many $\theta$,
we have $\LSval_\rho E_p(\rho)\ne0$ and there exist a space $W$
as above and a cuspidal automorphic
representation of $U(W)\times U(W)$ with weak base change
$\Pi$ for which \eqref{eq:fjperiod} is nonzero for some
$f$ and $\varphi$.
\end{corollary}

\begin{proof}
Apply Proposition~\ref{prop:twists} and \eqref{eq:torsionzero}
to $\chi_0\rho_0$ and $\ell\circ q$, using \eqref{eq:anticyc}.
The assertion on periods follows from \cite[Theorem~1.1]{BLX}
with the character $(\xi\rho)^{-1}$.
\end{proof}

Conversely, by \cite[Theorem~1.1]{BLX} the hypothesis on $\rho_0$
holds if $E_p(\rho_0)\ne0$ and one such period with theta series
$\theta^\vee_{\xi\rho_0}$ is nonzero. Both $W$ and the representation
may depend on $\rho$. For $F=\Q$ we may take $\ell$ to be an isomorphism,
so the conclusion holds for all but finitely many finite characters of $\Gamma^-$.


\begin{thebibliography}{JLLS26}

\bibitem[ACR25]{ACR25}
R.~Alonso, F.~Castella and \'O.~Rivero, The diagonal cycle
Euler system for $\GL_2\times\GL_2$,
\textit{J. Inst. Math. Jussieu} \textbf{24} (2025), 1591--1653.

\bibitem[AI21]{AI21}
F.~Andreatta and A.~Iovita, Triple product $p$-adic $L$-functions
associated to finite slope $p$-adic families of modular forms,
with an appendix by E.~Urban, \textit{Duke Math. J.}
\textbf{170} (2021), 1989--2083.

\bibitem[Ax70]{Ax70}
J.~Ax, Zeros of polynomials over local fields---The Galois action,
\textit{J. Algebra} \textbf{15} (1970), 417--428.

\bibitem[BS76]{BS76}
C.~B\u anic\u a and O.~St\u an\u a\c sil\u a,
\textit{Algebraic Methods in the Global Theory of Complex Spaces},
Editura Academiei, Bucharest, and Wiley, London, 1976.

\bibitem[BV19]{BV19}
R.~Bellovin and O.~Venjakob, Wach modules, regulator maps,
and $\varepsilon$-isomorphisms in families,
\textit{Int. Math. Res. Not. IMRN} (2019), no.~16, 5127--5204.

\bibitem[BDP13]{BDP13}
M.~Bertolini, H.~Darmon and K.~Prasanna, Generalized Heegner
cycles and $p$-adic Rankin $L$-series, \textit{Duke Math. J.}
\textbf{162} (2013), 1033--1148.

\bibitem[BDR15]{BDR15}
M.~Bertolini, H.~Darmon and V.~Rotger, Beilinson--Flach elements
and Euler systems I. Syntomic regulators and $p$-adic Rankin
$L$-series, \textit{J. Algebraic Geom.} \textbf{24} (2015), 355--378.

\bibitem[Bla86]{Bl86}
D.~Blasius.
On the critical values of Hecke $L$-series,
\textit{Ann. of Math.} (2) {\bf 124} (1986), no. 1, 23--63.

\bibitem[BLX]{BLX}
P.~Boisseau, W.~Lu and H.~Xue, The global Gan--Gross--Prasad
conjecture for Fourier--Jacobi periods on unitary groups III.
Proof of the main theorems,
\href{https://arxiv.org/abs/2601.01738}{arXiv:2601.01738}.

\bibitem[BS73]{BS}
A.~Borel and J.-P.~Serre, Corners and arithmetic groups,
\textit{Comment. Math. Helv.} \textbf{48} (1973), 436--491.

\bibitem[BLR90]{BLR}
S.~Bosch, W.~L\"utkebohmert and M.~Raynaud, \textit{N\'eron Models},
Ergeb. Math. Grenzgeb. (3) \textbf{21}, Springer-Verlag, Berlin, 1990.

\bibitem[BLLV19]{BLLV19}
K.~B\"uy\"ukboduk, A.~Lei, D.~Loeffler and G.~Venkat,
Iwasawa theory for Rankin--Selberg products of $p$-non-ordinary
eigenforms, \textit{Algebra Number Theory}
\textbf{13} (2019), 901--941.

\bibitem[Cas89]{Casselman}
W.~Casselman, Introduction to the Schwartz space of
$\Gamma\backslash G$, \textit{Canad. J. Math.} \textbf{41}
(1989), 285--320.


\bibitem[CH20]{CH20}
S.-Y.~Chen and M.-L.~Hsieh, On primitive $p$-adic Rankin--Selberg
$L$-functions, in \textit{Development of Iwasawa Theory---the
Centennial of K.~Iwasawa's Birth}, Adv. Stud. Pure Math.
\textbf{86}, Math. Soc. Japan, Tokyo, 2020, 195--242.

\bibitem[Cl90]{Cl90}
L. Clozel, Motifs et formes automorphes: applications du
principe de fonctorialit\'{e}, in: \textit{Automorphic
forms, Shimura varieties, and L-functions}, Vol. I (Ann Arbor, MI,
1988), 77--159, Perspect. Math., {\bf 10}, Academic Press, Boston, MA,
1990.

\bibitem[Co89a]{Co89a}
J. Coates, On  $p$-adic  $L$-functions,
\textit{Ast\'erisque} No. {\bf 177}--{\bf 178} (1989), Exp. No. 701, 33--59.

\bibitem[Co89b]{Co89b}
J. Coates,  On  $p$-adic  $L$-functions attached to motives over  $\Q$. II,
\textit{Bol. Soc. Brasil. Mat. (N.S.)} {\bf 20} (1989), no. 1, 101--112.

\bibitem[CPR89]{CPR89}
J. Coates and B. Perrin-Riou, On $p$-adic $L$-functions attached to motives over $\Q$, in: \textit{Algebraic number theory}, 23--54,
Adv. Stud. Pure Math., {\bf 17}, Academic Press, Inc., Boston, MA, 1989.

\bibitem[CPS04]{JS}
J.~W.~Cogdell and I.~I.~Piatetski-Shapiro, Remarks on Rankin--Selberg
convolutions, in \textit{Contributions to Automorphic Forms,
Geometry, and Number Theory}, Johns Hopkins Univ. Press,
Baltimore, 2004, 255--278.

\bibitem[Col10]{Colmez}
P.~Colmez, Fonctions d'une variable $p$-adique,
\textit{Ast\'erisque} \textbf{330} (2010), 13--59.

\bibitem[DI13]{DeIeso}
M.~De Ieso, Espaces de fonctions de classe $C^r$ sur $\cO_F$,
\textit{Indag. Math. (N.S.)} \textbf{24} (2013), 530--556.

\bibitem[De12]{Delorme}
P. Delorme, Th\'eor\`eme de Paley–Wiener pour les fonctions de Whittaker sur un groupe r\'eductif p-adique, \textit{J. Inst. Math. Jussieu} {\bf 11} (2012), 501--568.

\bibitem[Dis23]{Dis23}
D.~Disegni, $p$-adic $L$-functions via local--global interpolation: the case of $\GL_2\times\mathrm{GU}(1)$, 
\textit{Canad. J. Math.} \textbf{75} (2023), 965--1017.

\bibitem[DZ26]{DZ24}
D. Disegni and W. Zhang, Gan--Gross--Prasad cycles and derivatives of $p$-adic $L$-functions,
\href{https://arxiv.org/abs/2410.08401v3}{arXiv:2410.08401v3}, to appear in \textit{Ann. of  Math}.

\bibitem[Du26]{Du}
Z.~Du, Algebraic Eisenstein classes for $\GL_n$ with applications
to the Bianchi case,
\href{https://arxiv.org/abs/2610.08375}{arXiv:2610.08375}.

\bibitem[GPRJ25]{GPRJ25}
A.~Graham, V.~Pilloni and J.~Rodrigues Jacinto, $p$-adic
interpolation of Gauss--Manin connections on nearly overconvergent
modular forms and $p$-adic $L$-functions,
\textit{Compos. Math.} \textbf{161} (2025), 2380--2441.

\bibitem[Gre03]{Gre03}
L.~Greni\'e, Critical values of automorphic $L$-functions for
$\GL(r)\times\GL(r)$, \textit{Manuscripta Math.}
\textbf{110} (2003), 283--311.

\bibitem[HL26]{HL}
Z.~Hao and D.~Loeffler, $p$-adic Rankin--Selberg $L$-functions
in universal deformation families and functional equations,
\textit{Forum Math.} \textbf{38} (2026), 841--862.

\bibitem[Hi85]{Hi85}
H.~Hida, A $p$-adic measure attached to the zeta functions
associated with two elliptic modular forms. I,
\textit{Invent. Math.} \textbf{79} (1985), 159--195.

\bibitem[Hi88]{Hi88}
H.~Hida, A $p$-adic measure attached to the zeta functions
associated with two elliptic modular forms. II,
\textit{Ann. Inst. Fourier (Grenoble)} \textbf{38} (1988),
no.~3, 1--83.

\bibitem[Hi91]{Hi91}
H.~Hida, On $p$-adic $L$-functions of $\GL(2)\times\GL(2)$
over totally real fields, \textit{Ann. Inst. Fourier (Grenoble)}
\textbf{41} (1991), 311--391.

\bibitem[Hi94]{Hi94}
H.~Hida, On the critical values of $L$-functions of $\GL(2)$
and $\GL(2)\times\GL(2)$, \textit{Duke Math. J.}
\textbf{74} (1994), 431--529.

\bibitem[Hi96]{Hi96}
H.~Hida, On the search of genuine $p$-adic modular $L$-functions
for $\GL(n)$. With a correction to ``On $p$-adic $L$-functions
of $\GL(2)\times\GL(2)$ over totally real fields'',
\textit{M\'em. Soc. Math. Fr.} (N.S.) \textbf{67} (1996).

\bibitem[Hi16]{Hi16}
H.~Hida, Arithmetic of adjoint $L$-values,
in \textit{$p$-Adic Aspects of Modular Forms},
World Scientific, 2016, 185--236.

\bibitem[Hsi21]{Hsi21}
M.-L.~Hsieh, Hida families and $p$-adic triple product $L$-functions,
\textit{Amer. J. Math.} \textbf{143} (2021), 411--532.


\bibitem[JPSS83]{JPSS}
H.~Jacquet, I.~I.~Piatetski-Shapiro and J.~Shalika,
Rankin--Selberg convolutions, \textit{Amer. J. Math.}
\textbf{105} (1983), 367--464.


\bibitem[JLLS26]{JLLS}
Y.~Jin, J.-S.~Li, D.~Liu and B.~Sun, Period relations for
Rankin--Selberg convolutions for $\GL(n)\times\GL(n)$,
\href{https://arxiv.org/abs/2506.20942v5}{arXiv:2506.20942v5}.

\bibitem[JLS25]{JLS}
Y.~Jin, D.~Liu and B.~Sun, Archimedean period relations for Rankin--Selberg convolutions, \textit{Adv. Math.} \textbf{478}, 110393, 2025, with corrections in
\href{https://arxiv.org/abs/2412.18805v3}{arXiv:2412.18805v3}.

\bibitem[JLS26]{JLS26}
Y.~Jin, D.~Liu and B.~Sun, Betti--Whittaker periods of the contragredient representations for $\GL(n)$,
\href{https://arxiv.org/abs/2606.23171v2}{arXiv:2606.23171v2}.

\bibitem[Kat78]{Kat78}
N.~M.~Katz, $p$-adic $L$-functions for CM fields,
\textit{Invent. Math.} \textbf{49} (1978), 199--297.

\bibitem[KLZ17]{KLZ17}
G.~Kings, D.~Loeffler and S.~L.~Zerbes, Rankin--Eisenstein
classes and explicit reciprocity laws, \textit{Camb. J. Math.}
\textbf{5} (2017), 1--122, with a correction in
\href{https://arxiv.org/abs/1503.02888v6}{arXiv:1503.02888v6}.

\bibitem[KLZ20]{KLZ20}
G.~Kings, D.~Loeffler and S.~L.~Zerbes, Rankin--Eisenstein
classes for modular forms, \textit{Amer. J. Math.}
\textbf{142} (2020), 79--138.

\bibitem[KS25]{KS}
G.~Kings and J.~Sprang, Eisenstein--Kronecker classes,
integrality of critical values of Hecke $L$-functions and $p$-adic
interpolation, \textit{Ann. of Math.} (2) \textbf{202} (2025), 1--109.

\bibitem[KS26]{KSII}
G.~Kings and J.~Sprang, $p$-adic $L$-functions for Hecke
characters of totally imaginary fields,
\href{https://arxiv.org/abs/2603.15446}{arXiv:2603.15446}.

\bibitem[Kuf24]{Kuf}
H.-U.~Kufner, Deligne's conjecture on the critical values of Hecke
$L$-functions,
\href{https://arxiv.org/abs/2406.06148v1}{arXiv:2406.06148v1}.


\bibitem[Lan56]{Lang}
S.~Lang, Algebraic groups over finite fields, \textit{Amer. J. Math.}
\textbf{78} (1956), 555--563.

\bibitem[Lau96]{Laumon}
G.~Laumon, Transformation de Fourier g\'en\'eralis\'ee,
\href{https://arxiv.org/abs/alg-geom/9603004}{arXiv:alg-geom/9603004}.

\bibitem[LLZ14]{LLZ14}
A.~Lei, D.~Loeffler and S.~L.~Zerbes, Euler systems for
Rankin--Selberg convolutions of modular forms,
\textit{Ann. of Math.} (2) \textbf{180} (2014), 653--771.

\bibitem[LeZ24]{LeZ24}
A.~Lei and L.~Zhao, On the BDP Iwasawa main conjecture for
modular forms, \textit{Manuscripta Math.} \textbf{173}
(2024), 867--888.

\bibitem[LLSS23]{LLSS}
J.-S.~Li, D.~Liu, F.~Su and B.~Sun, Rankin--Selberg convolutions
for $\GL(n)\times\GL(n)$ and $\GL(n)\times\GL(n-1)$ for
principal series representations,
\textit{Sci. China Math.} \textbf{66} (2023), 2203--2218.

\bibitem[LLS24]{LLS}
J.-S. Li, D. Liu, and B. Sun,
Period relations for Rankin-Selberg convolutions for $\GL(n)\times \GL(n-1)$,
\textit{Compos. Math.} {\bf 160} (2024), 1871--1915.

\bibitem[Liu14]{Liu14}
Y.~Liu, Relative trace formulae toward Bessel and Fourier--Jacobi
periods on unitary groups, \textit{Manuscripta Math.}
\textbf{145} (2014), 1--69.

\bibitem[Liu21]{Liu21}
Y.~Liu, Fourier--Jacobi cycles and arithmetic relative trace
formula, with an appendix by C.~Li and Y.~Zhu,
\textit{Camb. J. Math.} \textbf{9} (2021), 1--147.

\bibitem[Liu26]{Liu26}
Y.~Liu, Anticyclotomic $p$-adic $L$-functions for Rankin--Selberg
product, in \textit{Elliptic Curves and Modular Forms in
Arithmetic Geometry}, Springer Proc. Math. Stat. \textbf{527},
Springer, 2026, 283--319.

\bibitem[LS25]{LiuSun}
D.~Liu and B.~Sun, Relative completed cohomologies and
modular symbols,
\href{https://arxiv.org/abs/1709.05762v3}{arXiv:1709.05762v3}.

\bibitem[Loe18]{Loe18}
D.~Loeffler, A note on $p$-adic Rankin--Selberg $L$-functions,
\textit{Canad. Math. Bull.} \textbf{61} (2018), 608--621.

\bibitem[Loe23]{Loe23}
D.~Loeffler, $p$-adic $L$-functions in universal deformation
families, \textit{Ann. Math. Qu\'ebec} \textbf{47} (2023),
117--137.

\bibitem[LZ14]{LZ14}
D.~Loeffler and S.~L.~Zerbes, Iwasawa theory and $p$-adic
$L$-functions over $\Zp^2$-extensions,
\textit{Int. J. Number Theory} \textbf{10} (2014), 2045--2095.

\bibitem[LZ16]{LZ16}
D.~Loeffler and S.~L.~Zerbes, Rankin--Eisenstein classes in
Coleman families, \textit{Res. Math. Sci.} \textbf{3} (2016),
Art.~29.

\bibitem[MS12]{MS}
S.~D.~Miller and W.~Schmid, On the rapid decay of cuspidal
automorphic forms, \textit{Adv. Math.} \textbf{231} (2012), 940--964.

\bibitem[MM74]{MM}
B.~Mazur and W.~Messing, \textit{Universal Extensions and One
Dimensional Crystalline Cohomology}, Lecture Notes in Math.
\textbf{370}, Springer-Verlag, Berlin, 1974.

\bibitem[Mil08]{MilAV}
J.~S.~Milne, \href{https://www.jmilne.org/math/CourseNotes/AV.pdf}
{\textit{Abelian Varieties}}, course notes, version 2.0, 2008.

\bibitem[Pan82]{Pan82}
A.~A.~Panchishkin, Le prolongement $p$-adique analytique des
fonctions $L$ de Rankin. I, \textit{C. R. Acad. Sci. Paris
S\'er. I Math.} \textbf{295} (1982), 51--53.

\bibitem[Pan89]{Pan89}
A.~A.~Panchishkin, Convolutions of Hilbert modular forms and
their non-Archimedean analogues, \textit{Math. USSR-Sb.}
\textbf{64} (1989), 571--584.

\bibitem[PR88]{PR88}
B.~Perrin-Riou, Fonctions $L$ $p$-adiques associ\'ees \`a
une forme modulaire et \`a un corps quadratique imaginaire,
\textit{J. London Math. Soc.} (2) \textbf{38} (1988), 1--32.

\bibitem[Rag25]{Rag25}
A.~Raghuram, Eisenstein cohomology for $\GL_N$ and the special
values of Rankin--Selberg $L$-functions over a totally imaginary
number field, \textit{Forum Math. Sigma} \textbf{13} (2025),
e86, 1--68.

\bibitem[SGA3]{SGA3}
M.~Demazure and A.~Grothendieck (eds.), \textit{Sch\'emas en
groupes, I. Propri\'et\'es g\'en\'erales des sch\'emas en groupes},
SGA~3, Lecture Notes in Math. \textbf{151}, Springer-Verlag,
Berlin, 1970.

\bibitem[ST68]{ST}
J.-P.~Serre and J.~Tate, Good reduction of abelian varieties,
\textit{Ann. of Math.} (2) \textbf{88} (1968), 492--517.

\bibitem[Sh76]{Sh76}
G.~Shimura, The special values of the zeta functions associated
with cusp forms, \textit{Comm. Pure Appl. Math.}
\textbf{29} (1976), 783--804.

\bibitem[Sh78]{Sh78}
G.~Shimura, The special values of the zeta functions associated
with Hilbert modular forms, \textit{Duke Math. J.}
\textbf{45} (1978), 637--679.

\bibitem[Spr20]{Spr20}
J.~Sprang, The algebraic de Rham realization of the
elliptic polylogarithm via the Poincar\'e bundle,
\textit{Algebra Number Theory} \textbf{14} (2020),
545--585.

\bibitem[SU14]{SU14}
C.~Skinner and E.~Urban, The Iwasawa main conjectures for $\GL_2$,
\textit{Invent. Math.} \textbf{195} (2014), 1--277.

\bibitem[Sta]{Stacks}
The Stacks Project Authors, \textit{The Stacks Project},
\href{https://stacks.math.columbia.edu/tag/047I}{Tag 047I},
\href{https://stacks.math.columbia.edu/tag/0BW6}{Tag 0BW6},
\href{https://stacks.math.columbia.edu/tag/0BWF}{Tag 0BWF} and
\href{https://stacks.math.columbia.edu/tag/0BWG}{Tag 0BWG}.

\bibitem[Tat67]{Tate67}
J.~Tate, $p$-divisible groups, in \textit{Proceedings of a
Conference on Local Fields} (Driebergen, 1966), Springer,
Berlin, 1967, 158--183.

\bibitem[Tat79]{Tate79}
J. Tate, Number theoretic background, in: \textit{Automorphic forms, representations and L-functions} (Proc. Sympos. Pure Math., Oregon State Univ., Corvallis, Ore., 1977), Part 2, pp. 3--26,
Proc. Sympos. Pure Math., XXXIII, Amer. Math. Soc., Providence, R.I., 1979.

\bibitem[Wan20]{Wan20}
X.~Wan, Iwasawa main conjecture for Rankin--Selberg $p$-adic
$L$-functions, \textit{Algebra Number Theory}
\textbf{14} (2020), 383--483.

\bibitem[Xue14]{Xue14}
H.~Xue, The Gan--Gross--Prasad conjecture for
$\mathrm U(n)\times\mathrm U(n)$,
\textit{Adv. Math.} \textbf{262} (2014), 1130--1191.

\bibitem[Xue16]{Xue16}
H.~Xue, Fourier--Jacobi periods and the central value of
Rankin--Selberg $L$-functions, \textit{Israel J. Math.}
\textbf{212} (2016), 547--633.

\bibitem[Yag82]{Yag82}
R.~I.~Yager, On two-variable $p$-adic $L$-functions,
\textit{Ann. of Math.} (2) \textbf{115} (1982), 411--449.

\bibitem[Zel80]{Zelevinsky}
A.~V.~Zelevinsky, Induced representations of reductive $p$-adic
groups. II. On irreducible representations of $\GL(n)$,
\textit{Ann. Sci. \'Ecole Norm. Sup.} (4) \textbf{13} (1980),
165--210.

\end{thebibliography}
\end{document}